\documentclass[11pt]{amsart}
\usepackage{amscd,amssymb}
\usepackage{amsfonts}
\usepackage{amsmath}
\usepackage{graphicx} 
\usepackage{color}
\usepackage{hyperref}
\usepackage{xypic}
\usepackage{csquotes}

\newcommand{\bB}{B}
\newcommand{\bL}{L}
\newcommand{\bD}{D}
\newcommand{\mbf}{\mathbf}
\newcommand{\mrm}{\mathrm}
\newcommand{\mbb}{\mathbb}

\newcommand{\mc}{\mathcal}
\newcommand{\msf}{\mathsf}
\newcommand{\Uq}{U_q(\mathfrak{sl}_2)}
\newcommand{\wUq}{\widetilde{U_q(\mathfrak{sl}_2)}}
\newcommand{\D}{\Delta}
\newcommand{\ot}{\otimes}
\newcommand{\ld}{\lambda}
\newcommand{\gm}{\gamma}
\newcommand{\eps}{\varepsilon}

\newcommand\q[1]{\left[ #1 \right]_q}

\newcommand\wt[1]{\widetilde{ #1 }}

\newcommand\wh[1]{\widehat{ #1 }}

\newcommand{\dB}{\widehat{B}^{(d)}}

\newcommand{\rev}{\overrightarrow{\operatorname{ev}}}
\newcommand{\lev}{\overleftarrow{\operatorname{ev}}}
\newcommand{\rcoev}{\overrightarrow{\operatorname{coev}}}
\newcommand{\lcoev}{\overleftarrow{\operatorname{coev}}}
\newcommand{\Zp}{\mathbb{Z}_{\geq 0}}

\newcommand\p[2]{\prod\limits_{j=0}^{#1}\q{#2}}

\newtheorem{theorem}{Theorem}[section]
\newtheorem{corollary}[theorem]{Corollary}
\newtheorem{proposition}[theorem]{Proposition} 
\newtheorem{lemma}[theorem]{Lemma}
\newtheorem{definition}[theorem]{Definition}

\title[Polarized modules and quantum invariants of $3$-manifolds]{Polarized modules and quantum invariants of $3$-manifolds}
\author{Dmitry Solovyev}
\address{D.S.: Beijing Institute of Mathematical Sciences and Applications (BIMSA), Beijing, China}
\email{dimsol42@gmail.com}

\begin{document}
\begin{abstract}
Inspired by Deligne's interpolation of representation
categories, we introduce \mbox{\emph{polarized modules}} over
$U_q(\mathfrak{sl}_2)$ whose highest and lowest weight
Verma branches have a common completion. Their ribbon
category provides a functorial construction of link
invariants, which we extend by surgery at generic $q$
to arbitrary closed oriented $3$-manifolds. Our construction extends Habiro's unified invariant beyond integral homology spheres and sheds light on the representation-theoretic origin of the conjectural
surgery formula relating Gukov--Manolescu knot series
to Gukov--Pei--Putrov--Vafa homological blocks.
\end{abstract}
\maketitle
\tableofcontents

\section{Introduction}
\subsection{Main results}
In this paper we construct a ribbon category of
\emph{polarized modules} and use it to define quantum
invariants of framed links and closed oriented 3-manifolds.
We begin by explaining the idea behind these representations.

Consider a finite-dimensional irreducible $\Uq$-module $V_j$.
Its highest and lowest weight vectors are related in two
ways. On the one hand, either can be obtained from the other
by successive applications of $E$ or $F$. On the other hand,
their weight spaces are interchanged by the $q$-analog of
the Weyl element $w$~\cite{KR}. In~\cite{Sol} we proposed a Weyl-symmetric \enquote{analytic continuation} of $V_j$ to complex spin
$\lambda$ by considering a pair of highest and lowest weight
Verma modules $M^+_\lambda$ and $M^-_{-\lambda}$ interchanged
by $w$. While $w$ still interchanges the two Verma modules,
the operators $E$ and $F$ preserve each of them.
The idea behind polarized modules is to introduce a
topology in which the subspace generated from either
extremal vector by the action of $E$ and $F$ alone
is dense in the entire representation.

The present construction is inspired by Deligne's
interpolation of the categories $\mathrm{Rep}(S_n)$ to
complex rank~\cite{Del,Et}. Recall that for transcendental
$z$ the category $\underline{\mathrm{Rep}}(S_z)$ admits
a realization inside an ultraproduct of the categories
$\mathrm{Rep}(S_n)$, generated by the family of permutation
representations $(\mathbb{C}^n)_{n\geq1}$%
~\cite[Theorem~2.5]{FHL}. In particular, while $n$ grows,
the tensor degree required to describe any given object
remains bounded. Similarly, in the spirit of a \enquote{large-spin limit},
we consider families in $\prod_j V_j$ whose nonzero
components are weight vectors of uniformly bounded
\emph{depth} as $j$ grows. We measure the depth of a nonzero component by counting
how many times we must apply $F$ to the highest weight
vector or $E$ to the lowest weight vector to obtain
that component up to a scalar.

These two choices of starting point give rise to the
upper and lower branches $\msf{P}^+_\varepsilon(x)$ and $\msf{P}^-_\varepsilon(x)$
of a polarized module $\msf{P}_\varepsilon(x)$, where
$x(j)=q^{2j}$ records the spin and $\varepsilon=\pm1$
specifies the action of $w$. Each branch is given by families
$u_k^\pm=(u_k^\pm(j))_j$ of fixed depth $k\geq0$.
Explicitly, the component $u_k^\pm(j)\in V_j$ has
weight $\pm(j-k)$ if $k\leq 2j$ and vanishes otherwise.

\begin{figure}[htbp]
    \centering
    \includegraphics[width=380pt]{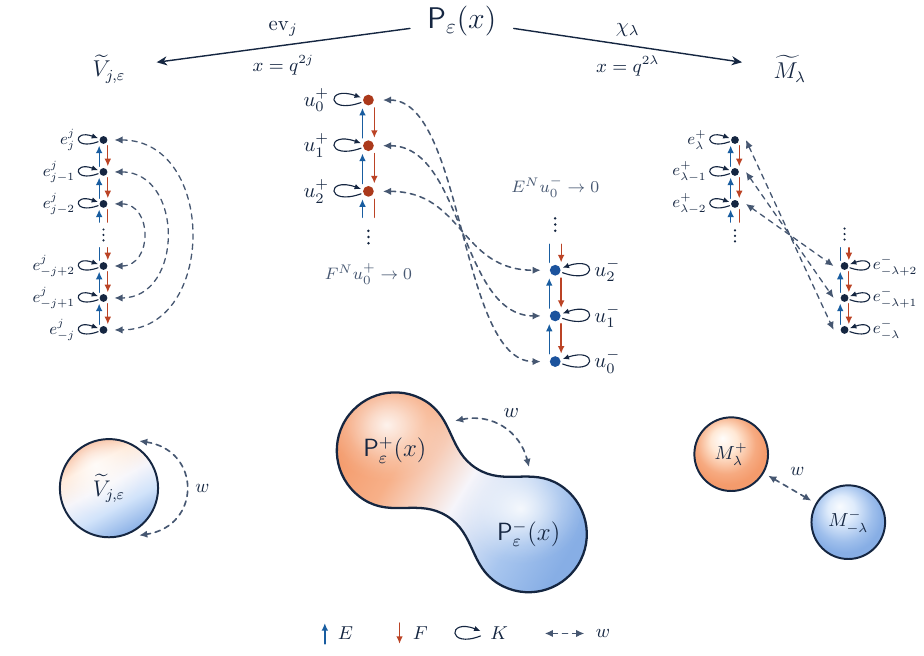}
    \caption{A polarized module $\msf{P}_\varepsilon(x)$ and its two
specializations. Dashed arrows denote the action of the quantum Weyl element $w$. The Verma branches $\msf{P}^\pm_\varepsilon(x)$
share a common outline since completing either one gives
the entire module $\msf{P}_\varepsilon(x)$. The separate outlines of $M^+_\ld$ and $M^-_{-\ld}$ reflect the independence of the two Verma branches under the discontinuous specialization $\chi_\ld$.}
    \label{fig:polarized-interpolation}
\end{figure}

The essential ingredient is the choice of topology. Two vectors are close if their components agree at all spins $j$ below a sufficiently large bound. Since either branch projects surjectively onto any finite product of the representations $\wt{V}_{j,\varepsilon}$,
their completions coincide,
\[
    \overline{\msf{P}^+_\varepsilon(x)}
    =\overline{\msf{P}^-_\varepsilon(x)}
    =\msf{P}_\varepsilon(x).
\]
Thus every vector of either branch can be approximated
by vectors from the other. In particular, at each spin $j$, the components $u_0^+(j)$ and $u_0^-(j)$ are the highest and lowest weight vectors of $V_j$, respectively, separated by $2j$ steps in the
weight diagram. Although this distance grows without bound,
$u_0^-$ lies in the completion of the upper branch.
Indeed, setting all components of $u_0^-$ with $j>N$
to zero gives a vector of the upper branch, and these
vectors converge to $u_0^-$ as $N\to\infty$. Figure~\ref{fig:polarized-interpolation} illustrates
the structure of a polarized module and its two
specializations.

The same observation applies to tensor products. Indeed,
the completion of
$\msf{P}^\sigma_\varepsilon(x)\otimes
\msf{P}^\tau_\eta(y)$ is independent of the choice of
branches $\sigma,\tau\in\{+,-\}$. By
Theorem~\ref{thm:polarized-completed-product}, this
common completion admits the decomposition
\[
    \msf{P}_\varepsilon(x)\widehat{\otimes}
    \msf{P}_\eta(y)
    \simeq
    \prod_{k\geq0}
    \msf{P}_{\varepsilon\eta(-1)^k}(xyq^{-2k}).
\]
The $(+,+)$ and $(-,-)$ presentations describe each
summand starting from its highest and lowest weights,
respectively, while the two mixed presentations amount
to reindexing the same irreducible summands at each pair
of spins (see Section~\ref{fourpres}).

Passing from polarized modules to invariants of links and
$3$-manifolds involves two kinds of infinite summation.
Closing a ribbon requires summing over the weights of a
polarized module, while surgery requires summing over
the colors themselves. The completion described above
gives meaning to the former, allowing us to carry out
the Reshetikhin--Turaev construction with the color
variables left free. We realize the latter algebraically
by means of a Kirby functional at generic $q$.

Our main results are as follows.

\begin{itemize}

\item We endow the category of polarized modules
$\mc{P}(x_1,\ldots,x_d)$ with a ribbon structure
(Theorem~\ref{thm:ribbon_category}). The completion is
essential already for the definition of a cup, whose
coevaluation tensor cannot be expressed as a finite sum
of simple tensors. In particular, the infinite-dimensional
polarized modules admit a well-defined quantum dimension
\[
    \dim_q\msf{P}_\varepsilon(x)
    = \frac{qx-q^{-1}x^{-1}}{q-q^{-1}}.
\]

\item We develop a graphical calculus for polarized modules,
giving explicit expressions for the crossings, extrema,
half-twists and trivalent vertices in different endpoint
presentations. This allows us to construct an invariant
$Z_{\mc{P}}(L)$ of framed links with independent color
variables, recovering the colored Jones polynomials under
finite-spin specializations
(see Proposition~\ref{prop:pol_finite}).

\item For every knot $K$ of framing zero, we prove that
$Z_{\mc{P}}(K)$ and the rational Melvin--Morton--Rozansky
expansion determine one another. Moreover, we establish
conditions under which the entire invariant can be
reconstructed from a two-variable $q$-series, even when
its termwise specialization at finite colors is divergent
(see Theorems~\ref{thm:pol_reconstruction}
and~\ref{thm:polarized_GM_general}).

\item To perform surgery at generic $q$, we introduce a
notion of summation over polarized arguments. Already for
the zero-framed unknot this requires assigning a meaning
to the divergent sum
\[
    \sum_{j\in\frac12\mathbb{Z}_{\geq0}}[2j+1]_q^2.
\]
Motivated by the fusion rules of polarized modules,
we construct an algebra of such sums and a Kirby
functional. This gives an invariant $\tau_{\mc{P}}(M,L)$
of arbitrary closed oriented $3$-manifolds equipped with
colored framed links, without specializing $q$ at a root
of unity or imposing any restrictions on $H_1(M;\mathbb{Z})$
(see Theorem~\ref{thm:polarized_surgery}).

\item The invariant $\tau_{\mc{P}}(M,L)$ recovers the
Witten--Reshetikhin--Turaev invariants at all levels
(see Proposition~\ref{prop:tau_wrt}). Furthermore, we construct
an embedding $\iota$ of the Habiro ring into the target
ring $\mc{S}_0$ of $\tau_{\mc{P}}$ such that for every
integral homology sphere $M$,
\[
    \tau_{\mc{P}}(M)=\iota(J_M),
\]
where $J_M$ is Habiro's unified invariant~\cite{Habiro08}
(Theorem~\ref{thm:tau_habiro}). The larger target ring
is essential already for $\mathbb{RP}^3$. Indeed, we show
that
\[
    \tau_{\mc{P}}(\mathbb{RP}^3)\neq0,\qquad
    \mc{S}_0\,\tau_{\mc{P}}(\mathbb{RP}^3)
    \cap\operatorname{Im}\iota=\{0\}.
\]

\end{itemize}

\subsection{So what?}
\subsubsection{\textbf{A target-category for the Reshetikhin-Turaev functor}}
In~\cite[Conjecture~7.3 and Section~7.4, arXiv version]{Sol}
we proposed two reduced tensor products in a quotient category
to accommodate tensor products of highest and lowest weight
Verma modules. For polarized modules $\msf{P}_\varepsilon(x)$ and
$\msf{P}_\eta(y)$, the apparently distinct fusion rules
involving
\[
    xyq^{-2k},\qquad xy^{-1}q^{2k_1},\qquad x^{-1}yq^{2k_2}
\]
admit a common interpretation in terms of the four
endpoint presentations of a single completed tensor
product (see Section~\ref{fourpres}). The ribbon structure
established in Theorem~\ref{thm:ribbon_category} allows us
to apply the Reshetikhin--Turaev functor~\cite{RT1} to
infinite-dimensional polarized modules and compute
$Z_{\mc{P}}(L)$ from any diagram of an arbitrary framed
link $L$, without assuming the conjectural decomposition
of mixed tensor products into dense modules.

\smallskip
\noindent
\subsubsection{\textbf{The resummation problem for Gukov-Manolescu series}}
Work~\cite[Conjecture~1.5]{GM} conjectures
that a two-variable knot invariant can be recovered by Borel
resummation of the Melvin--Morton--Rozansky expansion of the
colored Jones polynomial. Our construction separates this problem into two parts:
\begin{itemize}
\item First, constructing a functorial invariant with a free color variable.
\item Second, realizing this invariant as a particular two-variable $q$-series.
\end{itemize}
The first
problem is solved by $Z_{\mc{P}}(K)$ for every framed knot
$K$. For the second, assuming that $K$ has framing zero,
we ask whether the expansion at $U=0$ admits a representation
of the form
\[
    (\iota_0Y_K)(U,\hbar)
    =\sum_{m\geq m_0}a_{K,m}(e^\hbar)U^m,
    \qquad a_{K,m}(Q)\in\mbb{Z}[Q^{\pm1}],
\]
as in~\eqref{eq:pol_lift}.

Whenever such a representation exists,
Theorem~\ref{thm:pol_reconstruction} establishes that the
antisymmetrization of the corresponding $q$-series and
$Z_{\mc{P}}(K)$ determine one another. For $3_1$ and $4_1$
this antisymmetrization coincides with $F_K$
(Proposition~\ref{prop:pol_GM}), even though for $4_1$
the termwise specialization $U=q^N$ diverges for every
$N\geq1$.

For closures of homogeneous braids, such a representation
is given by the inverted state sum proposed in~\cite[Theorem~1]{Park21}. For the coefficient ring, see~\cite[Corollary~5.3]{ParkFlow}. However, as shown
in Appendix~\ref{app:mmr_obstruction}, the powers of $U$
need not admit a common lower bound even for knots with
trivial Alexander polynomial. This obstruction leaves open
the possibility of more general resummation procedures
as proposed in~\cite[Conjecture~1.5]{GM}.

\smallskip
\noindent
\subsubsection{\textbf{Quantum \(A\)-polynomials and the \(3d\)-\(3d\) correspondence}}
Let $J_{K,N}(Q)$ denote the colored Jones polynomial of a
knot $K$ of framing zero, colored by the $N$-dimensional
irreducible representation and normalized by
$J_{\bigcirc,N}=1$. Consider the sequence of finite-spin
evaluations of $Z_{\mc{P}}(K)$ given by
\[
    Y_N=(q-q^{-1})
    \left.Z_{\mc{P}}(K)\right|_{x=q^{N-1}}
    =(q^N-q^{-N})J_{K,N}(Q),\qquad Q=q^2.
\]
Work~\cite[Conjecture~1.6]{GM} conjectures
that the quantum $A$-polynomial of $K$ annihilates the
corresponding knot series. Propositions~\ref{prop:pol_ann}
and~\ref{prop:pol_GM} establish a stronger statement for
$3_1$, $4_1$ and, more generally, for every knot satisfying
the first equality in~\eqref{eq:pol_GM}.

Namely, the entire
annihilator ideal is preserved,
\[
    \operatorname{Ann}_{\mathrm{ev}}\bigl((Y_N)_{N\geq1}\bigr)
    =\operatorname{Ann}\bigl(F_K(U^2,Q)\bigr).
\]
Thus every recurrence relation satisfied by $Y_N$ for all
sufficiently large $N$ gives a $q$-difference equation for
$F_K$, and conversely, even when the termwise specialization
$U=q^N$ diverges. In the $3d$--$3d$ correspondence such
equations are interpreted as Ward identities for line
operators~\cite[Section~7]{DGG}.

\smallskip
\noindent
\subsubsection{\textbf{The representation-theoretic origin of the surgery formula}}
Gukov, Mari\~no and Putrov~\cite[Section~5.3]{GMP}
proposed recovering homological blocks by a Laplace
transform of a two-variable knot series. Gukov and
Manolescu~\cite[Theorem~1.2 and Conjecture~1.7]{GM}
proved such a formula for negative definite plumbings
and conjectured it for knots in $S^3$ whenever the
transform is defined. Our construction explains
the appearance of this transform directly from the
representation theory of $\wUq$.

By Proposition~\ref{prop:surgery_slide}, the finite
difference arising from tensor products with $V_{1/2}$ accounts
for invariance under handle slides. The resulting Kirby
functional weights each surgery color by its quantum
dimension, giving rise to the factor
\[
    U-U^{-1}=(q-q^{-1})\dim_q V_j,
    \qquad U=q^{2j+1},
\]
multiplying the knot series in the surgery formula. The Laplace transform itself arises from the quadratic dependence of the ribbon twist on the spin. Indeed, for surgery coefficients $p=\pm1$, completing
the square in the framing contribution yields precisely
the Laplace transform of~\cite{BBLlaplace},
\[
    \mc{L}_p(X^a)=Q^{-pa^2},
    \qquad X=U^2,\quad a\in\mbb{Z},
\]
as established in Lemma~\ref{lem:tau_moment}. Applying the same Laplace transform to the
series of the trefoil and its mirror, we recover the
homological blocks of $\Sigma(2,3,7)$ and $\Sigma(2,3,5)$,
respectively, thereby verifying~\cite[Conjecture~1.7]{GM}
in these two cases (Proposition~\ref{prop:tau_gppv}).

These results provide a step towards the non-perturbative
completion of homological blocks in the form of a surgery
TQFT.

\smallskip
\noindent
\subsubsection{\textbf{Recovering information lost under Dehn surgery}}
Although the surgery formula involves summation over the
color of a knot $K$, Proposition~\ref{prop:tau_marked}
shows that this operation is invertible provided we keep
the color of a meridian $C$ free. Namely, for a fixed
surgery coefficient $p=\pm1$, the invariants
\[
    Z_{\mc{P}}(K)
    \qquad\text{and}\qquad
    \tau_{\mc{P}}(S^3_p(K),C;x)
\]
determine one another. The same argument applies to an
arbitrary framed surgery link with a fixed linking matrix
and a marked meridian of each component.

Thus Wilson line observables in a closed $3$-manifold
allow us to recover the entire colored Jones family of
the original surgery link.

This observation also has a consequence for the dynamics
of knot complements. If $K$ is the closure of a homogeneous
braid, combining the above result with
Theorem~\ref{thm:pol_reconstruction} and~\cite[Theorem~B]{ParkFlow}, we conclude that the invariant
of the pair $(S^3_p(K),C)$ determines the genus and Hopf
invariant of $K$, as well as the count of Morse flow loops
in its complement.

\smallskip
\noindent
\subsubsection{\textbf{Homological blocks with line defects and logarithmic VOAs}}
By~\eqref{eq:polarized_hopf}, setting $x=q^{a-1}$ in
\eqref{eq:tau_marked} inserts the character
$\chi_a(U)=(U^a-U^{-a})/(U-U^{-1})$, $U=qy$, in the
surgery sum. The same characters occur in homological blocks with line
defects~\cite{CCKPS,ParkSkeins}. For certain Seifert manifolds
these blocks are related to characters of logarithmic vertex
algebras~\cite{ChengVOA}. Adding a parallel meridian colored
by $V_{1/2}$ replaces $\chi_a$ by
$\chi_2\chi_a=\chi_{a-1}+\chi_{a+1}$ for $a\geq2$.
This operation may correspond to fusion with a fixed
module over the vertex algebra.

\smallskip
\noindent
\subsubsection{\textbf{Skein modules and the detection of flat connections}}
For $\Sigma(2,3,5)$ and $\Sigma(2,3,7)$ the trace of a
single curve, the image of a trefoil meridian under surgery,
distinguishes all $\mathrm{SL}_2(\mathbb C)$-characters.
By Proposition~\ref{prop:meridian_basis} the same curve
colored in dimensions $1,2,5$ and $1,2,3,7$, respectively,
gives a basis of the generic skein module. For both
manifolds the map to
$q$-series discussed in~\cite[Theorem~C]{ParkSkeins} is injective over $\mathbb Q(Q^{1/4})$.

\subsection{Organization of the paper}
\leavevmode\par

\smallskip
\noindent
\textbf{Section~\ref{sec:chevalley}} introduces the Chevalley
extension of $\Uq$ by the quantum Weyl element $w$.

\smallskip
\noindent
\textbf{Section~\ref{sec2}} constructs polarized modules
$\msf{P}_\eps(x)$ interpolating between finite-dimensional
representations of $\wUq$ and representations induced from
Verma modules, and introduces their completion.

\smallskip
\noindent
\textbf{Section~\ref{sec:mixed}} establishes the tensor product
decomposition theorem for polarized modules and describes
its four endpoint presentations.

\smallskip
\noindent
\textbf{Section~\ref{sec:polarized_links}} establishes the
ribbon structure on the category of polarized modules and
constructs the link invariant $Z_{\mc{P}}$.

\smallskip
\noindent
\textbf{Section~\ref{sec:polarized_manifolds}} introduces
summation over polarized arguments and promotes $Z_{\mc{P}}$
to an invariant $\tau_{\mc{P}}$ of arbitrary closed oriented
$3$-manifolds with colored framed links.

\medskip
In the last two sections we explore the properties of the
resulting invariants and their relations to other quantum
invariants. For explicit computations of $Z_{\mc{P}}$ and
$\tau_{\mc{P}}$ see Sections~\ref{sec:polarized_functional}
and~\ref{sec:tau_examples}, respectively.
Appendix~\ref{app:pol_proofs} establishes the reconstruction
results for $Z_{\mc{P}}$, compares it with the
Gukov--Manolescu series and discusses obstructions to
resummation. Appendix~\ref{app:polarized_kirby} proves
invariance under Kirby moves.
Appendix~\ref{app:tau} studies the relation of
$\tau_{\mc{P}}$ to the Witten--Reshetikhin--Turaev
invariants, Habiro's unified invariant and the
Gukov--Pei--Putrov--Vafa series. Finally, in
Appendix~\ref{sec:trefoil_meridian} we consider homological
blocks with a marked meridian and establish injectivity
of $q$-series map discussed in \cite{ParkSkeins} for the skein modules of
$\Sigma(2,3,5)$ and $\Sigma(2,3,7)$.

\subsection{Acknowledgments}
I am grateful to Semeon Arthamonov, Mikhail Khovanov and Nicolai Reshetikhin for their encouragement and support. I am also grateful to Daniil Kalinov and Anton Sheykin for being my friends. Our conversations rarely involve mathematics, yet a brief mention by Daniil of ultrafilters and Deligne categories seven years ago sparked the insight that resolved this project.

This work was supported by the Beijing Natural Science Foundation (IS26067).

\subsection{AI Declaration}
The core ideas, mathematical framework, and text of this paper were developed and written by the author. Multiple AI tools were used to bridge gaps in proofs, improving mathematical consistency, polishing the text, drawing pictures and adding references. Sections \ref{sec:pol_reconstruction} and \ref{sec:tau_properties}, and related proofs presented in Appendices \ref{app:pol_proofs} and \ref{app:tau} were guided by AI and written by the author.

\section{The Chevalley extension of $\Uq$}\label{sec:chevalley}
In this section, we introduce the quantum Weyl element and briefly list its properties. We define the Chevalley extended $\Uq$. For the proper exposition to the subject we refer to \cite{KR,ST,DCRS}.
\subsection{Hopf algebra $\Uq$}\label{hopfalg}
Consider the quantized universal enveloping algebra $\Uq$, where $q\in\mathbb C^\times$ is not a root of unity. It is generated by elements $E$, $F$, $K^{\pm 1}$ subject to the following relations
\begin{equation}\label{comrel}
KE=q^2 EK,\quad KF=q^{-2}FK,\quad KK^{-1}=K^{-1}K=1,
\end{equation}
\begin{equation*}
[E,F]=\frac{K-K^{-1}}{q-q^{-1}}.
\end{equation*}
This is a Hopf algebra with coproduct $\D$, counit $\epsilon$ and antipode $S$ given by
$$
\D E= E\ot K+ 1\ot E,\quad \D F= F\ot 1 +K^{-1}\ot F,\quad \D K^{\pm1}=K^{\pm 1}\ot K^{\pm 1},
$$
$$
\epsilon(E)=0,\quad \epsilon(F)=0,\quad \epsilon(K^{\pm 1})=1,
$$
$$
S(E)=-EK^{-1},\quad S(F)=-KF,\quad S(K^{\pm 1})=K^{\mp 1}.
$$

We fix $\log q$, with $q^a=\exp(a\log q)$ and $(-1)^a=\exp(\pi i a)$. We retain the lifted weights $He_a=2ae_a$ for a weight vector $e_a$, and $K=q^H$. Here $[H,E]=2E$, $[H,F]=-2F$, $[H,K]=0$, $\Delta(H)=H\otimes 1+1\otimes H$, $\epsilon(H)=0$ and $S(H)=-H$.

In what follows, we use the completion of $\Uq$ with respect to its
finite-dimensional type~$1$ representations, as
in~\cite[Section~3.1]{ST}.
When considering Verma modules and polarized modules
before completion, we restrict to the subalgebra
generated by $E,F,K^{\pm1},H$ and, in the case of
the Chevalley extension, also by $w^{\pm1}$.




\subsection{The universal $\mc{R}$-matrix}
The universal $\mathcal R$-matrix satisfies
\[
\mathcal R\Delta(A)=\Delta^{\mathrm{op}}(A)\mathcal R
\]
and the properties
\begin{equation}\label{Rid1}
    (\Delta\otimes\mrm{Id}_{\Uq})\mathcal{R}=\mathcal{R}_{13}\mathcal{R}_{23},
\end{equation}
\begin{equation}\label{Rid2}
    (\mrm{Id}_{\Uq}\otimes \Delta)\mathcal{R}=\mathcal{R}_{13}\mathcal{R}_{12},
\end{equation}
\begin{equation}\label{antipodeR}
    (S\otimes \mrm{Id}_{\Uq})\mathcal{R}=\mathcal{R}^{-1}=(\mrm{Id}_{\Uq}\ot S^{-1})\mathcal{R},
\end{equation}
where indices indicate the placements in the completed triple tensor
product. These coproduct identities, together with the quasitriangular
identity above, imply the Yang--Baxter identity
\begin{equation*}
    \mathcal{R}_{12}\mathcal{R}_{13}\mathcal{R}_{23}=\mathcal{R}_{23}\mathcal{R}_{13}\mathcal{R}_{12}.
\end{equation*}
The universal $\mathcal{R}$-matrix is given by
\begin{equation}\label{rmatr}
    \mathcal{R}=\mrm{exp}\left(\frac{h}{4}H\otimes H\right)\sum\limits_{n\geq 0}\frac{(q-q^{-1})^n}{\q{n}!}q^{\frac{n(n-1)}{2}}E^n\otimes F^n,
\end{equation}
where $h=2\log q$. The definition of the quantum number $\q{n}$ is provided in Appendix~\ref{qnumb}.

\subsection{The Chevalley involution}
The algebra anti-involution $\rho$ is given by
\begin{equation}\label{rhodef1}
\rho(E)=FK,\quad\rho(F)=K^{-1}E,\quad\rho(K^{\pm 1})=K^{\pm 1},\quad\rho(H)=H,
\end{equation}
\begin{equation}\label{rhodef2}
    \rho(AB)=\rho(B)\rho(A),\quad\forall A,B\in\Uq.
\end{equation}
It is straightforward to check that
$$
\Delta(\rho(A))=(\rho\ot \rho)\Delta A,\quad\forall A\in\Uq,
$$
so this is an automorphism of the coalgebra structure.
\begin{lemma}
Anti-involution $\rho:\Uq\to \Uq^{\mrm{op}}$ satisfies
\begin{equation}\label{lemrho}
    (\rho\otimes\rho)\mathcal{R}=\mathcal{R}_{21}.
\end{equation}
\end{lemma}
\begin{proof}
    This identity can be proven by a straightforward computation, using formulae \eqref{rhodef1} and \eqref{rhodef2}, commutation relations \eqref{comrel} and formula for the universal $\mathcal{R}$-matrix \eqref{rmatr}.
\end{proof}

Now consider $\theta=S \circ \rho$, which acts on generators as
\begin{equation}\label{theta}
    \theta(E)=-F,\quad \theta(F)=-E,\quad \theta(K^{\pm 1})=K^{\mp 1},\quad\theta(H)=-H.
\end{equation}
This involution is also known as {\it the Chevalley involution}. It is easy to see that this is an algebra automorphism and coalgebra anti-automorphism. Using \eqref{antipodeR} and \eqref{lemrho} we obtain
\begin{equation*}
    (\theta \otimes \theta)\mathcal{R}=\mathcal{R}_{21}.
\end{equation*}

\subsection{The $q$-analog of the Weyl element}
We adjoin an invertible element $w$ such that
\begin{equation*}
    \theta(A)=w A w^{-1},\quad\forall A\in\Uq.
\end{equation*}
This element is called {\it the quantum Weyl element}. For any $A\in\Uq$ we have
\begin{equation*}
    (\theta \otimes \theta)\Delta A=\Delta^{\mrm{op}}(\theta(A))=\mathcal{R}\Delta(\theta(A)) \mathcal{R}^{-1},
\end{equation*}
which is satisfied by the following relation
\begin{equation*}
    \Delta w=\mathcal{R}^{-1}(w \ot w).
\end{equation*}
We also impose $wH=-Hw$ and $w^2=v$, where $v$ is called
\textit{the ribbon element}. It is an invertible central element satisfying
$$
v^2=u S(u),\quad S(v)=v,\quad \epsilon(v)=1,\quad \Delta(v)=(\mathcal R_{21}\mathcal R)^{-1}(v\otimes v),
$$
where $u$ is the Drinfeld element (for its definition see \eqref{drinf} and Appendix~\ref{apthhopf}). For our conventions, the standard ribbon element is
$$
v=K^{-1}u.
$$

\subsection{Algebra $\widetilde{\Uq}$}
We extend $\Uq$ by adjoining the quantum Weyl element $w$, making the Chevalley involution $\theta$ an inner automorphism. For the $\hbar$-adic version of this extension and the formula $S(w)=Kw$, see~\cite[Lecture~5, Sections~3.1--3.2]{Resh22}.

\begin{definition}
    The algebra $\widetilde{\Uq}$ is generated by $\Uq$ and $w^{\pm 1}$, where for $\theta$ given by \eqref{theta} the generator $w$ satisfies
    \begin{equation*}
    \theta(A)=w A w^{-1},\quad\forall A\in\Uq,
    \end{equation*}
    \[
    wH=-Hw,\qquad w^2=v,
    \]
    \begin{equation}\label{defw}
    \Delta w=\mathcal{R}^{-1}(w\ot w)=(w\ot w)(\mathcal{R}_{21})^{-1}
\end{equation}
    This algebra is called the Chevalley extended quantum $\mathfrak{sl}_2$.
\end{definition}

In the Chevalley extension, $t=w^{-1}$ satisfies
$R=(t^{-1}\otimes t^{-1})\Delta(t)$ and $t^{-2}=v$.
For the standard ribbon element $v$, no such half-ribbon
element exists in the usual completion of $\Uq$~\cite[Definition~4.1 and Theorem~5.17]{ST}.

\begin{theorem}\label{thhopf}
In $\wUq$ the following holds
\begin{equation*}
    \epsilon(w)=1,\quad S(w)=u w^{-1},
\end{equation*}
where $u$ is the Drinfeld element \eqref{drinf}.
\end{theorem}
For the proof, see Appendix~\ref{apthhopf}.

\begin{corollary}
The algebra $\widetilde{\Uq}$ is a Hopf algebra.
\end{corollary}
Since
$$
\Delta(w^2)=(\mathcal R_{21}\mathcal R)^{-1}(w^2\otimes w^2),
$$
the relation $w^2=v$ is compatible with the Hopf algebra structure. Consequently, we simply write $S(w)=Kw$.

\section{Representations of $\wUq$}\label{sec2}
In this section, we construct representations of $\wUq$ for generic values of $q$, which are the analogs of irreducible finite-dimensional representations and irreducible Verma modules. Inspired by \cite{Del,Et}, we define polarized modules as interpolation of these representations.

\subsection{Irreducible finite-dimensional representations of $\wUq$}\label{fdrep}
For a given $\ld\in\frac{1}{2}\mbb{Z}_{\geq 0}$ the representation map $\pi_{V_\ld}$ realizing irreducible finite-dimensional representation $V_\ld$ of $\Uq$ is given by
\begin{equation}\label{fd}
\begin{cases}
\pi_{V_\ld}(K)e^\ld_a=q^{2a} e^\ld_a\\
\pi_{V_\ld}(E)e^\ld_a=\q{\ld-a} e^\ld_{a+1} \\
\pi_{V_\ld}(F)e^\ld_a=\q{\ld+a} e^\ld_{a-1}
\end{cases},
\end{equation}
where $\{ e^\ld_a \}_a$ are the weight vectors of $V_\ld$, $a=-\ld,\ldots,\ld$, and $e^\ld_{\ld+1}=e^\ld_{-\ld-1}=0$.

We extend this representation to $\wUq$. The relations $wK^{\pm 1}w^{-1}=K^{\mp 1}$ and $wEw^{-1}=-F$ imply
$$
\pi_{\wt{V}_\ld}(w)e^\ld_a=(-1)^{\ld-a}\gm_{\ld} e^\ld_{-a},\quad \gm_{\ld}\in\mbb{C}^\times.
$$
Set $c_\ld:=\ld(\ld+1)$. Since the ribbon element acts on $V_\ld$ as $q^{-2c_\ld}$, the relation $w^2=v$ gives
$$
(-1)^{2\ld}\gm^2_\ld=q^{-2c_\ld}.
$$
Consequently, there are precisely two inequivalent extensions, denoted as $\wt{V}_{\ld,\varepsilon}$, with
\begin{equation}\label{fdw}
\pi_{\wt{V}_{\ld,\varepsilon}}(w)e^\ld_a=\varepsilon (-1)^a q^{-c_\ld}e^\ld_{-a},\quad \varepsilon\in\{1,-1\}.
\end{equation}
Note, that $\wt V_{1/2,+}\otimes\wt V_{1/2,+}\simeq \wt{V}_{1,+}\oplus \wt{V}_{0,-}$, henceforth we need to consider a family of representations for both signs.

\subsection{Irreducible infinite-dimensional representations of $\wUq$ induced from Verma modules $M^\pm_\ld$}\label{infdimreps}
In what follows, we suppress explicit notation for representation maps, assuming the action is clear from the basis vectors on which $\wUq$ acts. Consider the highest weight Verma module $M_\lambda^+$ and the lowest weight Verma module $M_{-\lambda}^-$, with respective bases
$$
    \{e_{\lambda-k}^+\}_{k\ge 0},
    \qquad
    \{e_{-\lambda+k}^-\}_{k\ge 0}.
$$
The $\Uq$-action is given by
\begin{equation}\label{normverma}
    \begin{cases}
        Ke_a^\pm=q^{2a}e_a^\pm,\\
        Ee_a^\pm=[\lambda-a]_q e_{a+1}^\pm,\\
        Fe_a^\pm=[\lambda+a]_q e_{a-1}^\pm,
    \end{cases}
\end{equation}
where $a=\lambda-k$ in $M_\lambda^+$ and $a=-\lambda+k$ in $M_{-\lambda}^-$, with basis vectors outside the respective ranges interpreted as zero. It will be convenient for us to work with
contragredient Verma modules. In what follows, we refer to them
simply as Verma modules.

We construct a representation $\wt{M}_\lambda$ of $\wUq$ on $M_\lambda^+\oplus M_{-\lambda}^-.$
The relations $wK=K^{-1}w$, $wE=-Fw$, and $wF=-Ew$ give
$$
    \begin{cases}
        we_{\lambda-k}^+
        =(-1)^k\gamma_\lambda^+e_{-\lambda+k}^-,\\
        we_{-\lambda+k}^-
        =(-1)^k\gamma_\lambda^-e_{\lambda-k}^+,
    \end{cases}
    \qquad
    \gamma_\lambda^\pm\in\mathbb C^\times.
$$
The ribbon element acts on $M_\lambda^+$ as $q^{-2c_\ld}$, and
$\theta(v)=v$ gives the same action on the lowest weight Verma module $M_{-\lambda}^-$. Hence $w^2=v$ implies
\begin{equation}\label{gg}
    \gamma_\lambda^+\gamma_\lambda^-=q^{-2c_\lambda}.
\end{equation}
Rescaling the basis of $M_{-\lambda}^-$, we may therefore choose
$$
    \gamma_\lambda^+=\varepsilon(-1)^\ld q^{-c_\ld},\quad\gamma_\lambda^-=\varepsilon(-1)^{-\ld}q^{-c_\lambda},\quad \varepsilon\in\{+1,-1\}.
$$
Thus
\begin{equation}\label{wverma}
w e_{a}^\pm=\varepsilon(-1)^a q^{-c_\lambda}e_{-a}^\mp.
\end{equation}

We fix \(\gamma_\lambda^\pm\) to be consistent with the choice made for finite-dimensional representations in \eqref{fdw}. Any choice of these constants satisfying \eqref{gg} yields an isomorphic representation. In particular, changing $\varepsilon$ is implemented by the map acting as the identity on \(M_\lambda^+\) and as minus the identity on \(M_{-\lambda}^-\). Consequently, for fixed \(\lambda\), this construction gives a single representation up to isomorphism, so $\varepsilon$ can be omitted. The $\wUq$-module $\widetilde M_\lambda$ is irreducible if and only if $\Uq$-modules $M^+_\ld$ and $M^-_{-\ld}$ are irreducible. The restriction of $\widetilde M_\lambda$ to $\Uq$ decomposes as a direct sum of these two non-isomorphic modules
$$
    \left.\widetilde M_\lambda\right|_{U_q(\mathfrak{sl}_2)}
    \simeq M_\lambda^+\oplus M_{-\lambda}^-,
$$
where $w$ interchanges these summands. Furthermore, the Casimir element
\begin{equation}\label{cas}
C=\frac{qK+q^{-1}K^{-1}-2}{(q-q^{-1})^2}+FE
\end{equation}
acts on the weight vectors $\{e^+_{\ld-k} \}\cup \{e^-_{-\ld+k} \}$ by the scalar $\q{\ld+\frac{1}{2}}^2$. 

Normalization \eqref{normverma} also applies when $\lambda\in\frac{1}{2}\Zp$. In this case, the Verma modules are reducible but indecomposable, and the following short exact sequences hold:
\[
0\longrightarrow V_\ld \longrightarrow M^+_\ld
\longrightarrow M^+_{-\ld-1} \longrightarrow0,
\qquad
0\longrightarrow V_\ld \longrightarrow M^-_{-\ld}
\longrightarrow M^-_{\ld+1}\longrightarrow0.
\]

\subsection{Polarized modules \(\msf{P}_\varepsilon(x)\)}
\label{interp}
\begin{figure}[h]
\begin{center}
	{\includegraphics[width=450pt]{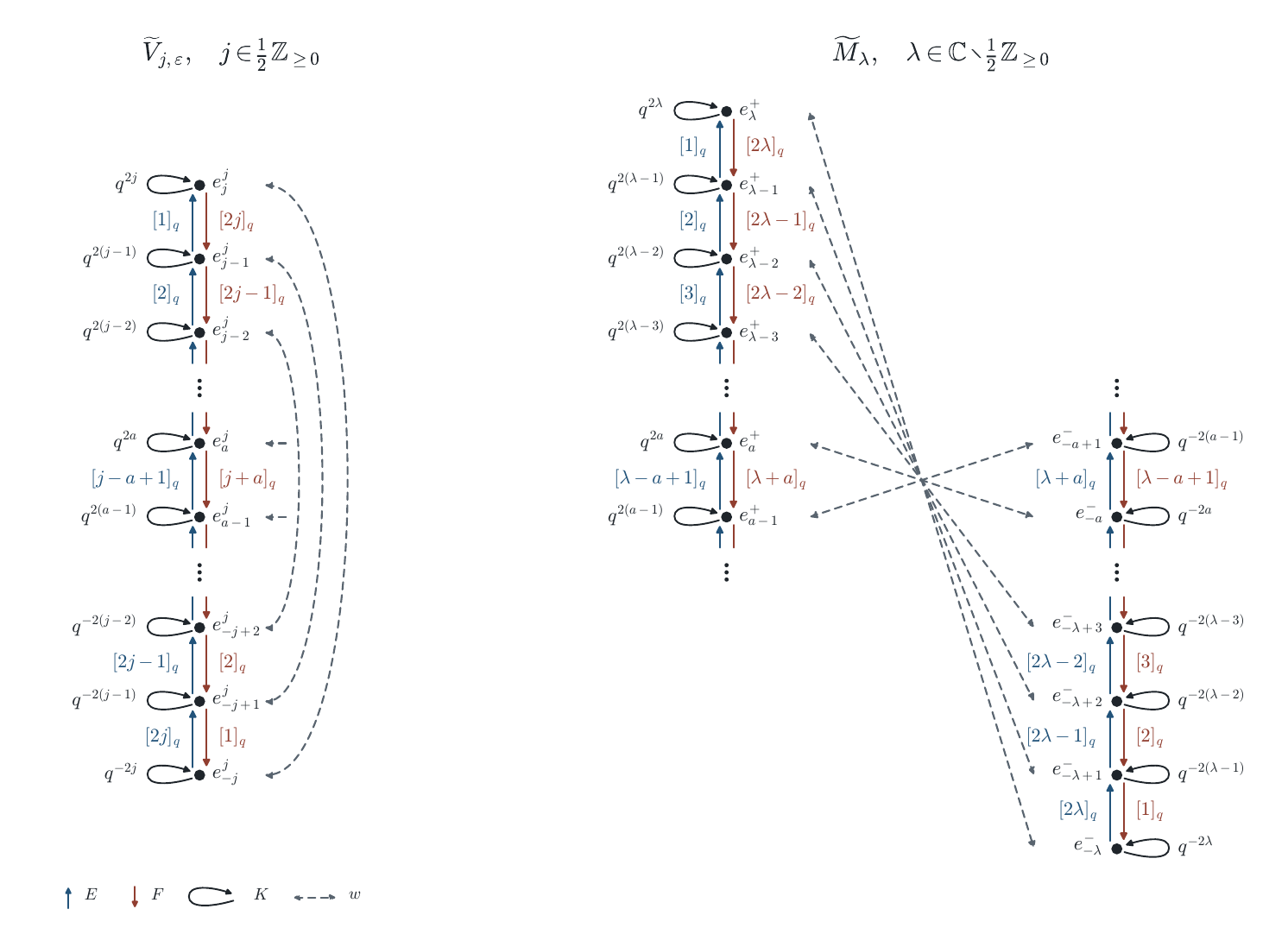}}
    \caption{The weight diagrams of $\wt{V}_{j,\eps}$, $j\in\frac{1}{2}\mbb{Z}_{\geq 0}$, and $\wt{M}_\ld$, $\ld\in\mbb{C}\setminus\frac{1}{2}\mbb{Z}_{\geq 0}$.}
    \label{VM}
\end{center}
\end{figure}

The weight diagrams of $\wt{V}_{j,\eps}$, $j\in\frac{1}{2}\mbb{Z}_{\geq 0}$, and $\wt{M}_\ld$, $\ld\in\mbb{C}\setminus\frac{1}{2}\mbb{Z}_{\geq 0}$ are given in Figure~\ref{VM}.
Informally, $\wt{M}_\ld$, $\ld\in\mbb{C}\setminus\frac{1}{2}\mbb{Z}_{\geq 0}$ resembles an analytic continuation of $\wt{V}_{j,\eps}$, $j\in\frac{1}{2}\mbb{Z}_{\geq 0}$. We construct a polarized module \(\msf{P}_\varepsilon(x)\) as an interpolation of $\wt{V}_{j,\eps}$ and $\wt{M}_\ld$. 

Fix \(\varepsilon\in\{+1,-1\}\) and put \(J=\tfrac12\mathbb Z_{\geq0}\). Put \(c_s=s(s+1)\) and \(\gamma_s=e^{\pi i s}q^{-c_s}\), with the choice of \(\log q\) fixed in Section~\ref{hopfalg}. The highest and
lowest vectors of \(\wt{V}_{j,\varepsilon}\) are \(e^j_j\) and
\(e^j_{-j}\). Measuring \textit{depth} \(k\) from either endpoint,
\eqref{fd} and \eqref{fdw} give, for \(0\leq k\leq 2j\),
\begin{equation}\label{pends}
 u_k^+(j,\varepsilon)=e^j_{j-k},\qquad
 u_k^-(j,\varepsilon)=(-1)^k w u_k^+(j,\varepsilon)
                    =\varepsilon\gamma_j e^j_{-j+k}.
\end{equation}
Set both vectors equal to zero for \(k>2j\). For each fixed depth \(k\geq0\), define
the following two sequences
\[
 u_k^\pm(\varepsilon)
   =\bigl(u_k^\pm(j,\varepsilon)\bigr)_{j\in J}
   \in\prod_{j\in J}\wt{V}_{j,\varepsilon}.
\]
The superscripts specify the endpoint. The Weyl sign \(\varepsilon\)
is fixed throughout each sequence. We abbreviate \(u_k^\pm(\varepsilon)\) to \(u_k^\pm\) below and suppress the fixed sign in the diagram labels. Two sequences are equal if they agree at every \(j\in J\). For \(2j>2d\), the \(2(d+1)\) vectors \(u_k^\pm(j,\varepsilon)\), \(0\leq k\leq d\), have distinct weights and are linearly independent.

\subsubsection{The base ring \(\bB\)}\label{bring}
Both choices of \(\varepsilon\) use the same coefficient ring. In
\(\mathbb C^J\), let
\[
 (t,x,r)(j)=(j,q^{2j},q^{-2c_j})
\]
and let \(\delta_j\) be the characteristic function of \(\{j\}\).
Set
\begin{equation}\label{pring}
 \bB=\bL+\bD,\qquad
 \bL=\mathbb C[t,x^{\pm1},r^{\pm1}],\qquad
 \bD=\bigoplus_{j\in J}\mathbb C\delta_j .
\end{equation}
On the highest weight line $J$, \(t,x,r\) record the actions of \(H/2,K,v\),
respectively. In particular, \(t\) fixes the lift of \(x\) used for the
\(H\)-weights, and \(r\) gives the ribbon scalar on that lift.

\begin{lemma}\label{spinval}
Let \(f\in\mathbb C[t,x^{\pm1},r^{\pm1}]\). If
\[
 f\bigl(n,q^{2n},q^{-2n(n+1)}\bigr)=0
\]
for every sufficiently large integer \(n\), then \(f=0\).
\end{lemma}
For the proof see Appendix \ref{profspinval}. This Lemma identifies \(\bL\) with its image in \(\mathbb C^J\). Since every element of \(\bD\) has finite support and vanishes at sufficiently large spins, the lemma also gives \(L\cap D=0\). Thus each element of \(\bB\) has a unique decomposition \(f+h\) with \(f\in \bL\) and \(h\in \bD\).

Define the generic
character \(\chi_\lambda\) and the finite character
\(\operatorname{ev}_j\) by
\begin{equation*}
 \chi_\lambda(f+h)=f(\lambda,q^{2\lambda},q^{-2c_\lambda}),
 \qquad
 \operatorname{ev}_j(f+h)=(f+h)(j).
\end{equation*}
The first factors through \(\bB/\bD\simeq\bL\), and the second is
evaluation at the spin \(j\). At \(\lambda=j\) they have the same
value on \(t,x,r\), while
\(\chi_j(\delta_j)=0\) and \(\operatorname{ev}_j(\delta_j)=1\).

Give \(\bB\) the linear topology defined, for \(N\geq0\), by the ideals
\begin{equation}\label{idealstop}
 I_N=p_N\bB,\qquad
 p_N=1-\sum_{j\in J_N}\delta_j,\qquad
 J_N=\{j\in J:2j<N\}.
\end{equation}
Restriction to \(J_N\) identifies \(\bB/I_N\) with
\(\mathbb C^{J_N}\). In particular, \(\operatorname{ev}_j\) factors
through \(\bB/I_{2j+1}\) and is continuous. It is the evaluation
associated with the principal ultrafilter at \(j\), with residue
field \(\mathbb C\). For a free ultrafilter \(\mathcal U\) on \(J\),
the map \(\bB\to\mathbb C^J/\mathcal U\) factors through \(\bB/\bD\),
since \(f+h\) and \(f\) agree outside the finite support of \(h\).

The ideal \(\bD\) discarded in this base change is dense in the topology given by ideals $I_N$, since it supplies arbitrary values on any finite set of spins $j$. In particular, \(1-p_N\in \bD\) tends to \(1\), while \(\chi_\lambda(1-p_N)=0\) for every \(N\). Thus \(\chi_\lambda\) is discontinuous and has no continuous extension to the product \(\mathbb C^J\). In the following we will see that the same vanishing of \(D\) that causes discontinuity of \(\chi_\ld\) is responsible for separation of $\wt{V}_{j,\eps}$ in two independent Verma branches.

\subsubsection{Structure of \(\msf{P}_\varepsilon(x)\)}
Regard the \(u_k^\pm\) of \eqref{pends} as elements of
\(\prod_{j\in J}\widetilde V_{j,\varepsilon}\) with \(\bB\) acting coordinatewise. Put
\[
 \msf{P}_\varepsilon^\pm(x)=\sum_{k\geq0}\bB\,u_k^\pm,\qquad
 \msf{P}_\varepsilon(x)
 =\msf{P}_\varepsilon^+(x)+\msf{P}_\varepsilon^-(x).
\]
These sums are algebraic, so every element in \(\msf{P}(x)\) has a fixed depth bound measured from the two ends. Their relations over \(\bB\) are
\begin{equation}\label{prels}
 (1-p_k)u_k^\pm=0,\qquad
 \delta_j\bigl(u_k^--\varepsilon\gamma_j u_{2j-k}^+\bigr)=0,
\end{equation}
where \(j\in J,\) and \(0\leq k\leq 2j\). Indeed, in any relation involving depths at most \(d\), the coefficients vanish at every \(j\) with \(2j>2d\), since the vectors in that coordinate have distinct weights. The coefficients therefore belong to \(\bD\). At each spin in their finite support, the first relation in \eqref{prels} eliminates the generators of depth greater than \(2j\), and the second expresses the lower vectors in terms of the upper ones. Therefore, the vectors \(u_0^+,\ldots,u_{2j}^+\) form a basis at \(j\) and \eqref{prels} gives a presentation of \(\msf{P}(x)\). 

Modulo \(\bD \msf{P}_{\varepsilon}(x)\), all these relations vanish and \(\msf{P}_\varepsilon(x)/\bD\msf{P}_\varepsilon(x)\) is free over \(\bL\) on the images of the two families \(u_k^\pm\). At each \(j\), either family spans \(\delta_j\msf{P}_\varepsilon(x)\). Thus \(\bD\msf{P}_\varepsilon(x)\) lies in both \(\msf{P}_\varepsilon^+(x)\) and \(\msf{P}_\varepsilon^-(x)\). Their images in \(\msf{P}_\varepsilon(x)/\bD\msf{P}_\varepsilon(x)\) intersect trivially, therefore
\[
 \msf{P}_\varepsilon^+(x)\cap\msf{P}_\varepsilon^-(x)
 =\bD\msf{P}_\varepsilon(x).
\]

\begin{figure}[ht]
  \centering
  \includegraphics[width=450pt]{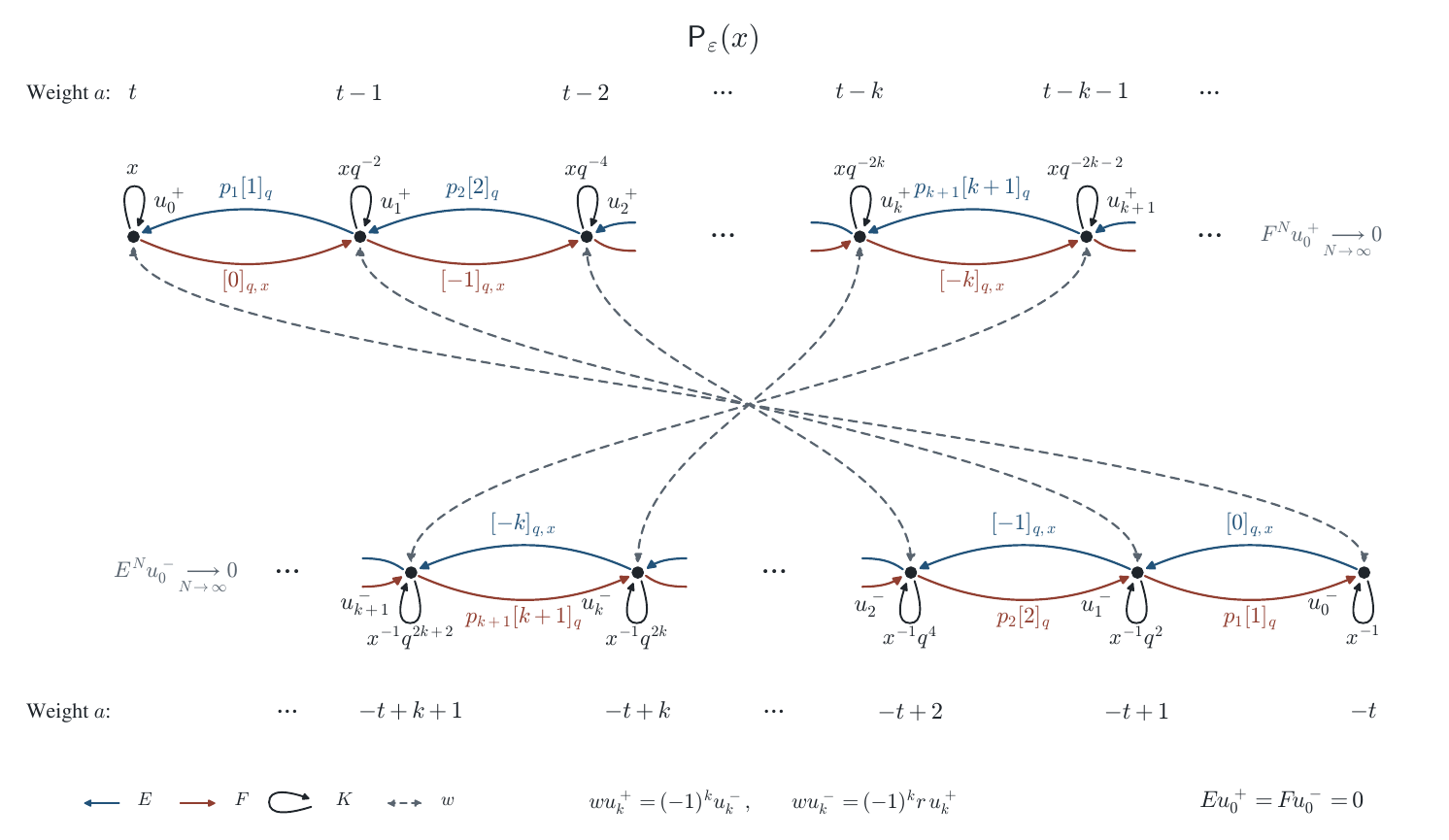}
  \caption{The action of \(\wUq\) on \(\msf{P}_\varepsilon(x)\)
  in the endpoint generators of~\eqref{pact}.}
  \label{px}
\end{figure}

Set \(u_{-1}^\pm=0\) and write
\[
 [-k]_{q,x}=\frac{xq^{-k}-x^{-1}q^k}{q-q^{-1}},
 \qquad [-k]_{q,q^{2j}}=[2j-k]_q.
\]
Relations \eqref{fd} and \eqref{fdw} give
\begin{equation}\label{pact}
\left\{
\begin{alignedat}{2}
 H u_k^\pm &=\pm2(t-k)u_k^\pm, &\qquad
 K u_k^\pm &=(xq^{-2k})^{\pm1}u_k^\pm,\\
 E u_k^+ &=p_k[k]_q\,u_{k-1}^+, &
 E u_k^- &=[-k]_{q,x}\,u_{k+1}^-,\\
 F u_k^+ &=[-k]_{q,x}\,u_{k+1}^+, &
 F u_k^- &=p_k[k]_q\,u_{k-1}^-,\\
 w u_k^+ &=(-1)^k u_k^-, &
 w u_k^- &=(-1)^k r\,u_k^+.
\end{alignedat}
\right.
\end{equation}
The factor \(p_k\) makes \(E u_k^+\) and \(F u_k^-\) vanish at spins
with \(2j<k\), where the source vector is zero. The relations of
\(\wUq\) hold coordinatewise. In particular,
\(wE=-Fw\), \(wF=-Ew\), \(wK=K^{-1}w\), \(wH=-Hw\), and
\(w^2=r=v\) on \(\msf{P}_\varepsilon(x)\). Thus \(w\) exchanges the two \(U_q(\mathfrak{sl}_2)\)-submodules \(\msf{P}_\varepsilon^\pm(x)\) with inverse \(r^{-1}w\).
Figure~\ref{px} shows the action.
Iterating actions of $F$ and $E$ in \eqref{pact} gives
\[
 F^N u_0^+
 =\left(\prod_{k=0}^{N-1}[-k]_{q,x}\right)u_N^+
 =\frac{x^N q^{-\binom N2}}{(q-q^{-1})^N}
      (x^{-2};q^2)_N\,u_N^+,
\]
where \((z;p)_N=\prod_{k=0}^{N-1}(1-zp^k)\). The same coefficient
multiplies \(u_N^-\) in \(E^N u_0^-\). At spin \(j\), the factor
with index \(2j\) vanishes whenever \(N>2j\). Hence
\begin{equation*}
 (x^{-2};q^2)_N\in I_N,\qquad
 (x^{-2};q^2)_\infty:=\lim_{N\to\infty}(x^{-2};q^2)_N=0
\end{equation*}
in the \(I_N\)-topology on \(\bB\). In particular, \(F^N u_0^+\)
and \(E^N u_0^-\) tend to zero in the topology defined by the
submodules \(I_N\msf{P}_\varepsilon(x)\).

\begin{theorem}[Specialization]\label{pspec}
For a character \(\chi:\bB\to\mathbb C\), put
\((\msf{P}_\varepsilon)_\chi
=\msf{P}_\varepsilon(x)\otimes_{\bB,\chi}\mathbb C\). Then
\[
 \begin{aligned}
 (\msf{P_\varepsilon})_{\chi_\lambda}&\simeq\widetilde M_\lambda,
   &\chi_\lambda(x)&=q^{2\lambda},
   &&\lambda\in\mathbb C,\\
 (\msf{P}_\varepsilon)_{\operatorname{ev}_j}&\simeq\widetilde V_{j,\varepsilon},
   &\operatorname{ev}_{j}(x)&=q^{2j},
   && j\in J.
 \end{aligned}
\]
\end{theorem}
In the first specialization \(\widetilde M_\lambda\) has action~\eqref{normverma} and~\eqref{wverma}. It is irreducible exactly when
\begin{equation}\label{excset}
 \lambda\notin
 \left\{\frac{m}{2}+\frac{\pi in}{2\log q}:
            m\in\mathbb Z_{\geq0},\ n\in\mathbb Z\right\}.
\end{equation}
The specialization \(\operatorname{ev}_{j}\) has dimension \(2j+1\).

\begin{proof}
At \(\chi_\lambda\) every \(\delta_j\) vanishes and every \(p_k\)
equals \(1\). By \eqref{prels}, the images of \(u_k^+,u_k^-\),
\(k\geq0\), form a basis. Using the positive sign in the normalization
\eqref{wverma} of \(\wt{M}_\lambda\), define
\begin{equation*}
 u_k^+\longmapsto e^+_{\lambda-k},\qquad
 u_k^-\longmapsto\gamma_\lambda e^-_{-\lambda+k}.
\end{equation*}
Substitution in \eqref{pact} gives \eqref{normverma} and
\eqref{wverma}. Thus the two branches together give one copy of
\(\wt{M}_\lambda\) for either value of \(\varepsilon\). Multiplying
the lower branch by \(-1\) gives the other normalization of \(w\).

If \([2\lambda-m]_q=0\) for some \(m\in\mathbb Z_{\geq0}\), then
\(F u_m^+=E u_m^-=0\). The span of \(u_k^\pm\) for \(0\leq k\leq m\)
is a proper \(\wUq\)-submodule. These are exactly the values excluded
in \eqref{excset}. For all other \(\lambda\), the \(H\)-weights of
the basis vectors are pairwise distinct and the coefficients joining
adjacent weights in each branch are nonzero. A nonzero submodule
therefore contains a weight vector, then its entire branch by the
actions of \(E,F\), and finally the other branch by the action of \(w\).

At \(\operatorname{ev}_j\), the idempotent \(\delta_j\) acts as \(1\).
The relations~\eqref{prels} give
\[
 u_k^-=\varepsilon\gamma_j u_{2j-k}^+,\quad 0\leq k\leq2j,
\]
\[
 u_k^\pm=0,\quad k>2j.
\]
Evaluation sends \(u_0^+,\ldots,u_{2j}^+\) to the basis
\(e_j^j,\ldots,e_{-j}^j\) of \(\wt{V}_{j,\varepsilon}\).
It is therefore bijective, and \eqref{pact} shows that it intertwines
the full \(\wUq\)-action.
\end{proof}

\begin{figure}[ht]
  \centering
  \includegraphics[width=450pt]{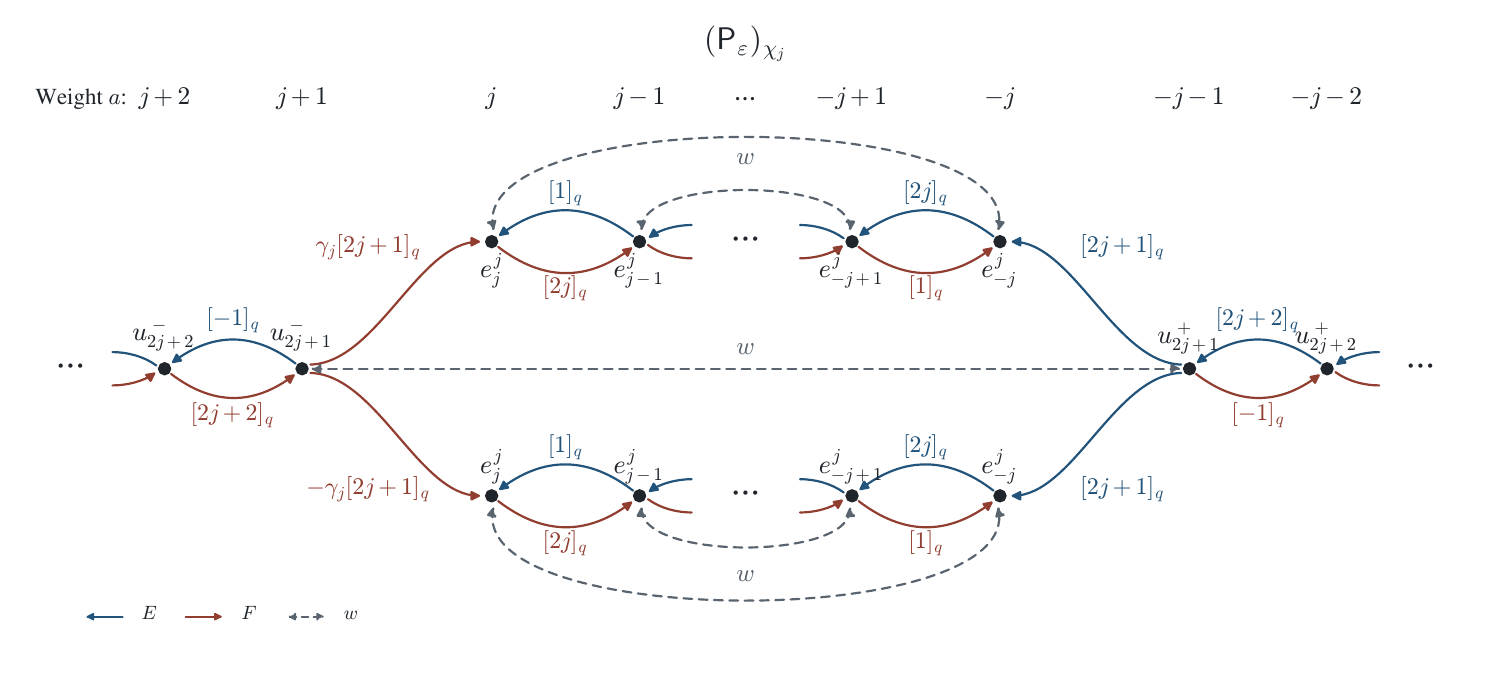}
  \caption{The \(\wUq\)-action on
  \((\msf{P}_\varepsilon)_{\chi_j}\), with its finite submodule
  written in the basis~\eqref{genbasj}.}
  \label{pchij}
\end{figure}

At \(\lambda=j\), the generic specialization still has two independent
branches. In \((\msf{P}_\varepsilon)_{\chi_j}\) the subspace
\begin{equation}\label{baschang}
 \langle u_0^+,\ldots,u_{2j}^+\rangle
 \oplus
 \langle u_0^-,\ldots,u_{2j}^-\rangle
\end{equation}
is stable under \(\wUq\). To describe its finite summands, consider basis given by
\begin{equation}\label{genbasj}
 v_{k,\sigma}
 =\tfrac12\bigl(u_k^++\sigma\gamma_j^{-1}u_{2j-k}^-\bigr),
 \qquad 0\leq k\leq2j,\quad \sigma=\pm1 .
\end{equation}
For each \(\sigma\), these vectors have the \(U_q(\mathfrak{sl}_2)\)-action of the basis \(e^j_{j-k}\), and \eqref{pact} gives
\(w v_{k,\sigma}=\sigma(-1)^k\gamma_j v_{2j-k,\sigma}\).
Thus the subspace \eqref{baschang} is isomorphic to
\(\wt{V}_{j,+}\oplus\wt{V}_{j,-}\) by
\begin{equation*}
 v_{k,+}\longmapsto(e^j_{j-k},0),\qquad
 v_{k,-}\longmapsto(0,e^j_{j-k}).
\end{equation*}
At the finite character \(\operatorname{ev}_j\), the same expression
for \(v_{k,\sigma}\) gives
\(\tfrac12(1+\sigma\varepsilon)u_k^+\), so only the summand with
\(\sigma=\varepsilon\) occurs.  The weight diagram of $(\msf{P}_\varepsilon)_{\chi_j}$ in basis~\eqref{genbasj} is given in Figure~\ref{pchij}.

\subsubsection{The completion map \(\widehat\chi\) as a continuous
analogue of \(\chi_\lambda\)}
Recall that in the \(I_N\)-topology on \(B\), one has \(p_N\to0\), while \(\chi_\ld(p_N)=1\) for every \(N\), hence the generic character \(\chi_\ld\) is discontinuous. Due to \(\chi_\ld\) annihilating \(D\), the two strings \(\msf{P}_\varepsilon^\pm\) become the bases of the two independent Verma branches of \(\wt{M}_\ld\). To define a continuous analog of this specialization, we use the canonical coefficient map \(\widehat{\chi}: B\to\widehat B\) to the completion of \(B\) in the \(I_N\)-topology. The completed module \(\widehat{\msf{P}}_\varepsilon(x)\) inherits from \(\msf{P}(x)\) the \(\wUq\)-action on the two infinite strings \(\msf{P}_\varepsilon^\pm\) and their closure in \(I_N\)-topology coincides with \(\widehat{\msf{P}}_\varepsilon(x)\). While in \(\wt{M}_\ld\) the two Verma branches are independent, in the completion \(\widehat{\msf{P}}_\varepsilon(x)\) every vector of either branch is a limit of vectors from the other.

Explicitly,
\[
 \widehat\chi:\bB\longrightarrow
 \widehat{\bB}=\varprojlim_N\bB/I_N\simeq\mathbb C^J,
 \qquad b\longmapsto(b+I_N)_N .
\]
Its composite with the projection to \(B/I_N\) is the quotient map, so \(\widehat\chi\) is continuous in the inverse limit topology. Define
\[
 \widehat{\msf{P}}_\varepsilon(x)
 :=\varprojlim_N
   \msf{P}_\varepsilon(x)/I_N\msf{P}_\varepsilon(x).
\]
The relations~\eqref{pact} still hold for this \(\widehat B\)-module, since \(\wUq\)-action is \(B\)-linear and preserves \(I_N\mathsf P(x)\) for every \(N\). 

Multiplication by \(1-p_N=\sum_{j\in J_N}\delta_j\) identifies
the finite quotient with
\[
 \msf{P}_\varepsilon(x)/I_N\msf{P}_\varepsilon(x)
 \simeq (1-p_N)\msf{P}_\varepsilon(x)
 =\bigoplus_{j\in J_N}\delta_j\msf{P}_\varepsilon(x)
 \simeq \prod_{j\in J_N}\wt{V}_{j,\varepsilon}.
\]
The maps between these quotients restrict a tuple to the smaller set
of spins. Since \(\bigcup_N J_N=J\), we obtain
\[
 \widehat{\msf{P}}_\varepsilon(x)
 \simeq\prod_{j\in J}\wt{V}_{j,\varepsilon}.
\]
For each \(N\), every element of the completion can be matched at all signed spins \(j\) with \(2j<N\) by an element of either branch \(\msf{P}_\varepsilon^\pm\) alone. These approximations converge to the given element as \(N\) grows, so
\begin{equation}\label{clos}
 \overline{\msf{P}_\varepsilon^+(x)}
 =\overline{\msf{P}_\varepsilon^-(x)}
 =\widehat{\msf{P}}_\varepsilon(x).
\end{equation}
Explicitly, \eqref{prels} and \eqref{pact}
give
\begin{equation*}
 \begin{aligned}
  u_0^-(j,\varepsilon)
   &=\frac{\varepsilon\gamma_j}{[2j]_q!}\,
        F^{2j}u_0^+(j,\varepsilon),\\
  u_0^+(j,\varepsilon)
   &=\frac{1}{\varepsilon\gamma_j[2j]_q!}\,
        E^{2j}u_0^-(j,\varepsilon).
 \end{aligned}
\end{equation*}
Summing over \(J_N\) gives the explicit approximations
\[
 \begin{aligned}
  \sum_{j\in J_N}\frac{\varepsilon\gamma_j}{[2j]_q!}\,
       \delta_j F^{2j}u_0^+
   &=(1-p_N)u_0^- \longrightarrow u_0^-,\\
  \sum_{j\in J_N}\frac{1}{\varepsilon\gamma_j[2j]_q!}\,
       \delta_j E^{2j}u_0^-
   &=(1-p_N)u_0^+ \longrightarrow u_0^+ .
 \end{aligned}
\]
In each line the difference belongs to \(I_N\msf{P}_\varepsilon(x)\).

Let \(\widehat{\operatorname{ev}}_j:\widehat{\bB}\to\mathbb C\)
denote projection to the \(j\)-coordinate. Then
\(\operatorname{ev}_j=\widehat{\operatorname{ev}}_j\circ\widehat\chi\).
Since \(\ker\widehat{\operatorname{ev}}_j
=(1-\delta_j)\widehat{\bB}\), the map
\(z\otimes a\mapsto a\,z(j)\) induces an isomorphism
\[
 \widehat{\msf{P}}_\varepsilon(x)
 \otimes_{\widehat{\bB},\widehat{\operatorname{ev}}_j}\mathbb C
 \simeq \wt{V}_{j,\varepsilon}.
\]
More generally, in \(\widehat B\cong\mathbb C^J\), the element \(x=(q^{2j})_{j\in J}\) acts by \((xv)_{j}=q^{2j}v_{j,\varepsilon}\). Since \(q\) is not a root of unity, these values are distinct. Imposing \(x=q^{2\ld}\) amounts to taking a quotient by \((x-q^{2\ld})\widehat{\msf{P}}_\varepsilon(x)\), which results in
\[
 \frac{\widehat{\msf{P}}_\varepsilon(x)}
      {(x-q^{2\lambda})\widehat{\msf{P}}_\varepsilon(x)}
 \simeq
 \begin{cases}
   \wt{V}_{j,\varepsilon},
       & q^{2\lambda}=q^{2j}\text{ for some }j\in J,\\
   0,  & q^{2\lambda}\notin\{q^{2j}:j\in J\}.
 \end{cases}
\]

In what follows, we suppress the hat on completed polarized modules, writing \(\mathsf P_\varepsilon(x)\) for \(\widehat{\mathsf P}_\varepsilon(x)\). When referring to the algebraic module, we write \(\mathsf P_\varepsilon^{\mathrm{alg}}(x)\).
\section{Tensor products of polarized modules}\label{sec:mixed}
In this section, we decompose tensor products of polarized modules over $\wUq$ via suitable completions of the underlying vector spaces.

\subsection{The completion procedure}
\label{subsec:polarized-completion}

\subsubsection{The coefficient ring for tensor products}
In a tensor product of multiple polarized modules, let \(x_1,\ldots,x_d\) denote distinct arguments. An argument may occur in several tensor positions. Give each \(x_a\) its own copy \(B_{x_a}\) of~\eqref{pring} and topology defined as in~\eqref{idealstop}, with \(I_N^{x_a}=p_N^{x_a}B_{x_a}\). Put \(\boldsymbol N=(N_1,\ldots,N_d)\) and
\[
 B^{(d)}=\bigotimes_{a=1}^d B_{x_a},\qquad
 A_{\boldsymbol N}=\bigotimes_{a=1}^d(B_{x_a}/I_{N_a}^{x_a}),\qquad
 \widehat B^{(d)}=\varprojlim_{N_1,\ldots,N_d}A_{\boldsymbol N},
\]
where these tensor products are over \(\mathbb C\). For \(J_N=\{j,\in J:2j<N\}\), write \(J_{\boldsymbol N}=\prod_a J_{N_a}\) and denote \(e_{\boldsymbol N}=\prod_a(1-p_{N_a}^{x_a})\). The point idempotents give
\[
 A_{\boldsymbol N}\simeq e_{\boldsymbol N}B^{(d)}
 \simeq\mathbb C^{J_{\boldsymbol N}},\qquad
 \widehat B^{(d)}\simeq\mathbb C^{J^d}.
\]
The kernel of \(B^{(d)}\to A_{\boldsymbol N}\) is \((1-e_{\boldsymbol N})B^{(d)}\), and the transition maps are restrictions. For distinct arguments, each copy \(B_{x_a}\) acts on the corresponding tensor factor.

For a repeated argument \(x\), use the balanced tensor product
\(\mathsf{P}^{\mathrm{alg}}_\varepsilon(x)\otimes_B \mathsf{P}^{\mathrm{alg}}_\varepsilon(x)\), and for completed polarized modules \(\mathsf{P}_\varepsilon(x)\otimes_{\widehat{B}} \mathsf{P}_\varepsilon(x)\). The coefficient map
\(B_x\otimes_{\mathbb C}B_y\to B_x\) sends \(b\otimes c\mapsto bc\)
after identifying the two copies of \(B\).

\subsubsection{The completion}\label{thecompp}
Let \(T\) be the algebraic tensor product of polarized modules with
\(d\) distinct arguments \(x_1,\ldots,x_d\), with a fixed Weyl sign
in each factor. Fix \(\boldsymbol N=(N_1,\ldots,N_d)\). In a factor
\(\mathsf P^{\mathrm{alg}}_\varepsilon(x_a)\), we keep all weights at each spin \(j\)
with \(2j<N_a\). This gives the quotient
\[
 \mathsf P^{\mathrm{alg}}_{\varepsilon,N_a}(x_a)
 =\mathsf P^{\mathrm{alg}}_\varepsilon(x_a)/I_{N_a}^{x_a}\mathsf P^{\mathrm{alg}}_\varepsilon(x_a)\simeq \mathsf P_\varepsilon(x_a)/I_{N_a}^{x_a}\mathsf P_\varepsilon(x_a).
\]
All occurrences of a repeated argument \(x_a\) use the same bound
\(N_a\) and are balanced over \(B_{x_a}/I_{N_a}^{x_a}\).
Write \(T_{\boldsymbol N}\) for the resulting tensor product. Two
tensors have the same image in \(T_{\boldsymbol N}\) exactly when they
agree on every spin component with \(2j_a<N_a\) for all \(a\).

Multiplication by \(e_{\boldsymbol N}\) keeps exactly these spin
components. Since \(A_{\boldsymbol N}\simeq e_{\boldsymbol N}B^{(d)}\),
changing coefficients from \(B^{(d)}\) to \(A_{\boldsymbol N}\) gives
\[
 T_{\boldsymbol N}
 \simeq A_{\boldsymbol N}\otimes_{B^{(d)}}T
 \simeq e_{\boldsymbol N}T.
\]
Under this identification, the quotient map is the projection
\(v\mapsto e_{\boldsymbol N}v\), with kernel
\[
 K_{\boldsymbol N}
 =\ker(T\to T_{\boldsymbol N})
 =(1-e_{\boldsymbol N})T
 =\sum_a p_{N_a}^{x_a}T.
\]
In particular, for independent arguments \(x,y\) and fixed signs
\(\varepsilon,\eta\), this becomes
\[
 K_{N,M}
 =I_N^x\mathsf P^{\mathrm{alg}}_\varepsilon(x)\otimes\mathsf P^{\mathrm{alg}}_\eta(y)
  +\mathsf P^{\mathrm{alg}}_\varepsilon(x)\otimes I_M^y\mathsf P^{\mathrm{alg}}_\eta(y).
\]

These kernels form a basis of neighborhoods of zero in \(T\).
For \(\boldsymbol M\ge\boldsymbol N\) coordinatewise, multiplication by
\(e_{\boldsymbol N}\) projects \(T_{\boldsymbol M}\) onto
\(T_{\boldsymbol N}\). A tensor in the completion is a family
\(v=(v_{\boldsymbol N})\) with \(v_{\boldsymbol N}\in T_{\boldsymbol N}\)
and \(e_{\boldsymbol N}v_{\boldsymbol M}=v_{\boldsymbol N}\) whenever
\(\boldsymbol M\ge\boldsymbol N\). Giving each finite quotient the
discrete topology, we obtain
\[
 \widehat T=\varprojlim_{\boldsymbol N}T_{\boldsymbol N}
 \simeq\varprojlim_{\boldsymbol N}T/K_{\boldsymbol N}.
\]
This inverse limit is Hausdorff and complete. The natural map
\(T\to\widehat T\) has dense image because every map
\(T\to T_{\boldsymbol N}\) is surjective. The proof of the decomposition
theorem below shows that
\[
 \ker(T\to\widehat T)=\bigcap_{\boldsymbol N}K_{\boldsymbol N}=0.
\]

For two factors, the construction gives
\begin{equation}\label{eq:polarized-rectangle-limit}
\begin{aligned}
 \mathsf P_\varepsilon(x)\widehat\otimes\mathsf P_\eta(y)
 &=\varprojlim_{N,M}
   \bigl(\mathsf P_{\varepsilon,N}(x)
     \otimes_{\mathbb C}\mathsf P_{\eta,M}(y)\bigr),\\
 \mathsf P_\varepsilon(x)\widehat\otimes_{\widehat B}
     \mathsf P_\varepsilon(x)
 &=\varprojlim_N
   \bigl(\mathsf P_{\varepsilon,N}(x)
     \otimes_{B/I_N}\mathsf P_{\varepsilon,N}(x)\bigr).
\end{aligned}
\end{equation}
Note that completing the tensor product of algebraic factors \(\mathsf{P}^{\mathrm{alg}}\) gives the same finite tensor products \(T_{\boldsymbol N}\) with the same projection maps, and hence the same \(\widehat T\).

Let \(\rho_{\boldsymbol N}\) denote the coproduct action of \(\wUq\)
on \(T_{\boldsymbol N}\), using the iterated coproduct for more than two
factors. By~\eqref{defw}, \(\Delta(w)=\mc{R}^{-1}(w\otimes w)\).
On \(T_{N,M}\) the series in \(\mc{R}^{-1}\) truncates since \(E^N=0\)
on \(\mathsf P_{\varepsilon,N}(x)\) and \(F^M=0\) on
\(\mathsf P_{\eta,M}(y)\). The projections between finite quotients
intertwine these actions, including those of \(w^{\pm1}\), because
the coproduct acts on each spin component by the same formula in
every quotient containing it. The induced \(\widehat B^{(d)}\)-linear
action on \(\widehat T\) is characterized by
\[
 \pi_{\boldsymbol N}(Av)
 =\rho_{\boldsymbol N}(A)\,\pi_{\boldsymbol N}(v),
 \qquad \pi_{\boldsymbol N}:\widehat T\to T_{\boldsymbol N}.
\]
Thus each \(A\in\wUq\) preserves every \(\ker\pi_{\boldsymbol N}\).
Since these kernels form a basis of neighborhoods of zero, each
\(A\) acts continuously, and \(w\) acts by a homeomorphism.

\subsubsection{Associativity}
For three distinct arguments \(x_1,x_2,x_3\), fix Weyl signs
\(\varepsilon_1,\varepsilon_2,\varepsilon_3\) and work over the common
coefficient ring \(\widehat B^{(3)}\). Use the same bounds
\(\boldsymbol N=(N_1,N_2,N_3)\) in both bracketings. By
\eqref{eq:polarized-rectangle-limit}, each completed pair projects to
the tensor product of the corresponding finite quotients. Thus
\[
\begin{aligned}
 \bigl(\mathsf P_{\varepsilon_1}(x_1)\widehat\otimes
        \mathsf P_{\varepsilon_2}(x_2)\bigr)
        \widehat\otimes\mathsf P_{\varepsilon_3}(x_3)=\varprojlim_{\boldsymbol N}
   \bigl((\mathsf P_{\varepsilon_1,N_1}(x_1)\otimes
          \mathsf P_{\varepsilon_2,N_2}(x_2))\otimes
          \mathsf P_{\varepsilon_3,N_3}(x_3)\bigr),\\[4pt]
 \mathsf P_{\varepsilon_1}(x_1)\widehat\otimes
   \bigl(\mathsf P_{\varepsilon_2}(x_2)\widehat\otimes
         \mathsf P_{\varepsilon_3}(x_3)\bigr)=\varprojlim_{\boldsymbol N}
   \bigl(\mathsf P_{\varepsilon_1,N_1}(x_1)\otimes
         (\mathsf P_{\varepsilon_2,N_2}(x_2)\otimes
          \mathsf P_{\varepsilon_3,N_3}(x_3))\bigr).
\end{aligned}
\]
The ordinary associator \(\alpha_{\boldsymbol N}\) sends \((u\otimes v)\otimes h\) to \(u\otimes(v\otimes h)\). It is \(A_{\boldsymbol N}\)-linear and intertwines the \(\wUq\)-action by coassociativity of \(\Delta\). The projection \(T_{\boldsymbol M}\to T_{\boldsymbol N}\), \(\boldsymbol M\ge\boldsymbol N\), acts on each of the three entries, hence commutes with \(\alpha_{\boldsymbol N}\) and its inverse. Their inverse limits are continuous over \(\widehat B^{(3)}\). 

For the product of four polarized modules, both paths around the pentagon send \(((u_1\otimes u_2)\otimes u_3)\otimes u_4\) to \(u_1\otimes\bigl(u_2\otimes(u_3\otimes u_4)\bigr)\) in every finite quotient. Since the two maps agree in every finite quotient, they agree on the completed product over \(\widehat B^{(4)}\). This proves the pentagon identity.

\subsection{Decomposition theorem}
\begin{theorem}\label{thm:polarized-completed-product}
For fixed Weyl signs \(\varepsilon,\eta\in\{+1,-1\}\), there are
isomorphisms of complete \(\wUq\)-modules over \(\widehat B^{(2)}\)
\begin{equation}\label{eq:polarized-completed-decomposition}
 \mathsf P_\varepsilon(x)\widehat\otimes\mathsf P_\eta(y)
 \simeq\prod_{k\geq0}
    \mathsf P_{\varepsilon\eta(-1)^k}(xyq^{-2k}).
\end{equation}
For repeated arguments, the decomposition is balanced over \(\widehat B\)
\begin{equation}\label{eq:polarized-completed-decomposition2}
 \mathsf P_\varepsilon(x)\widehat\otimes_{\widehat B}
    \mathsf P_\varepsilon(x)
 \simeq\prod_{k\geq0}
    \mathsf P_{(-1)^k}(x^2q^{-2k}).
\end{equation}
Both products carry the product topology.
\end{theorem}
The proof of Theorem~\ref{thm:polarized-completed-product} is given
in Appendix~\ref{decprooof}.

Here the polarized modules on the right-hand sides of
\eqref{eq:polarized-completed-decomposition} and \eqref{eq:polarized-completed-decomposition2} are understood as
families over the original coefficient rings. Explicitly, for either
Weyl sign \(\sigma\), we write
\begin{equation}\label{eq:polarized-completed-pullback}
 \mathsf P_\sigma(xyq^{-2k})
 =\prod_{\substack{j_1,j_2\in J\\
                     k\leq 2\min(j_1,j_2)}}
       \wt{V}_{j_1+j_2-k,\sigma},\quad\quad
 \mathsf P_\sigma(x^2q^{-2k})
 =\prod_{\substack{j\in J\\k\leq 2j}}
       \wt{V}_{2j-k,\sigma}.
\end{equation}

The rings \(\widehat B^{(2)}\) and \(\widehat B\) act coordinatewise
on these products. A coefficient \(b\in\widehat B_z\) of
\(\mathsf P_\sigma(z)\) becomes \(b(t_x+t_y-k)\) and
\(b(2t_x-k)\), respectively, on the corresponding supports. In both decompositions, the Casimir operator \(\Delta(C)\) acts on the \(k\)-th factor by multiplication by \([t_x+t_y-k+\tfrac12]_q^2\) on its support, and similarly for a repeated argument \(x\). 

Since \(p_k\) vanishes modulo \(I_N\) for \(k\geq N\),
only the factors with \(k<\min(N,M)\) occur in \(T_{N,M}\)
and those with \(k<N\) in the corresponding diagonal quotient.

\subsubsection{The four endpoint presentations and reindexing the decomposition}\label{fourpres}
Fix the Weyl signs \(\varepsilon,\eta\). Recall that each polarized
module \(\msf{P}_\varepsilon(x)\) has an upper branch
\(\msf{P}_\varepsilon^+(x)\) and a lower branch
\(\msf{P}_\varepsilon^-(x)\). Choosing one branch in each factor
gives four algebraic tensor products
\[
 T^{\sigma\tau}
 =\msf{P}_\varepsilon^\sigma(x)\otimes
  \msf{P}_\eta^\tau(y),
 \qquad \sigma,\tau\in\{+,-\}.
\]
Since the finite quotients are discrete, the density of each branch
established in~\eqref{clos} implies that both branches map onto
\(\msf{P}_{\varepsilon,N}(x)\) for every \(N\).
Applying this to both factors, we obtain
\[
 e_{N,M}T^{\sigma\tau}=T_{N,M}
 \qquad\text{for all }N,M.
\]
It follows from Section~\ref{thecompp} that
\[
 \overline{T^{\sigma\tau}}
 =\msf{P}_\varepsilon(x)\widehat{\otimes}
  \msf{P}_\eta(y),
 \qquad\sigma,\tau\in\{+,-\}.
\]

We now describe how the choice of branches affects the
presentation of the decomposition~\eqref{eq:polarized-completed-decomposition}.
Denote by \(\Pi_k\) the Casimir projector onto the \(k\)-th factor.
By~\eqref{eq:polarized-completed-pullback}, its support idempotent
is \(p_k^xp_k^y\), and the corresponding spin and Weyl sign are
\begin{equation}\label{spinsign}
 s_k=t_x+t_y-k,\qquad
 \eta_k=\varepsilon\eta(-1)^k.
\end{equation}

First consider \(\sigma=\tau\). The \(++\) and \(--\) presentations describe the \(k\)-th factor starting from its highest and lowest weights, respectively.
The action of \(K\) gives
\[
 q^{2s_k}=xyq^{-2k},
 \qquad
 q^{-2s_k}=x^{-1}y^{-1}q^{2k}.
\]
At each weight \(\mu\) of the \(k\)-th factor, the upper and lower generators are related by~\eqref{pends},
\[
 u^-_{s_k+\mu}(s_k,\eta_k)
 =\eta_k\gamma_{s_k}\,
  u^+_{s_k-\mu}(s_k,\eta_k).
\]
Thus reversing the endpoint identifies the \(++\) and \(--\)
presentations factor by factor.

Now consider mixed signs \(\sigma+\tau=0\). Put \(\delta=t_x-t_y\).
The mixed endpoint vectors
\[
 u_0^+(x)\otimes u_0^-(y),
 \qquad
 u_0^-(x)\otimes u_0^+(y)
\]
have weights \(\delta\) and \(-\delta\), respectively. By~\eqref{eq:polarized-mixed-extremes}, both mixed endpoint vectors
have nonzero projections onto every irreducible summand. In the
\(k\)-th factor, their respective distances from the highest
weight \(s_k\) are
\begin{equation}\label{eq:polarized-endpoint-reindexing}
 k_1=s_k-\delta=2t_y-k,\qquad
 k_2=s_k+\delta=2t_x-k,\qquad
 k_2=k_1+2t_x-2t_y.
\end{equation}
Their distances from the lowest weight \(-s_k\) are therefore
\(k_2\) and \(k_1\), respectively. Hence the eigenvalues of \(K\) on the highest and lowest weight vectors of the \(k\)-th factor are, respectively,
\begin{equation*}
 \begin{aligned}
  q^{2s_k}
  &=xyq^{-2k}
   =xy^{-1}q^{2k_1}
   =x^{-1}yq^{2k_2},\\
  q^{-2s_k}
  &=x^{-1}y^{-1}q^{2k}
   =xy^{-1}q^{-2k_2}
   =x^{-1}yq^{-2k_1}.
 \end{aligned}
\end{equation*}

Now let us proceed with reindexing the decomposition~\eqref{eq:polarized-completed-decomposition}. Recall that the \(k\)-th factor is given by
\[
 F_k=\msf{P}_{\eta_k}(xyq^{-2k})
 =\prod_{\substack{j_1,j_2\in J\\
                    k\leq2\min(j_1,j_2)}}
   \wt{V}_{j_1+j_2-k,\eta_k}.
\]
Thus, for fixed \(k\), the family \(F_k\) consists of the
irreducible summands of spin \(j_1+j_2-k\) as
\((j_1,j_2)\) ranges over all admissible pairs of spins \(0\leq k\leq 2\min(j_1,j_2)\). The relations~\eqref{eq:polarized-endpoint-reindexing} suggest two further ways of forming polarized families,
by fixing either \(k_1\) or \(k_2\) and allowing
\(j_1,j_2\) to vary. 

Indeed, at each pair of spins \((j_1,j_2)\) we have
\[
 k_1=2j_2-k,\qquad k_2=2j_1-k.
\]
Consequently, fixing \(k_1=r\) amounts to selecting the summand
with \(k=2j_2-r\), while fixing \(k_2=r\) amounts to selecting
the summand with \(k=2j_1-r\), whenever the corresponding index
is admissible. For example, fixing \(k_1=0\) selects the summand of spin \(j_1-j_2\) at every pair \((j_1,j_2)\) with \(j_1\geq j_2\).
For \(j_2=0\) this summand belongs to \(F_0\), for
\(j_2=\tfrac12\) it belongs to \(F_1\), for \(j_2=1\) it belongs
to \(F_2\), and so on. Thus a single polarized family obtained
by fixing \(k_1\) contains components of different families \(F_k\).

Accordingly, for each \(r\geq0\), define
\[
  Q_{1,r}=\sum_{k\geq0}\mathbf{1}_{\{2t_y=k+r\}}\Pi_k,\qquad Q_{2,r}=\sum_{k\geq0}\mathbf{1}_{\{2t_x=k+r\}}\Pi_k.
\]
Here the idempotent \(\mathbf{1}_{\{2t_y=k+r\}}\) selects
the pairs of spins satisfying \(2j_2=k+r\), and
\(\mathbf{1}_{\{2t_x=k+r\}}\) those satisfying \(2j_1=k+r\).
Both sums are finite on every \(T_{N,M}\), since \(\Pi_k\)
vanishes on this quotient for \(k\geq\min(N,M)\).
Hence they define continuous \(\widehat B^{(2)}\)-linear
endomorphisms of the completed tensor product commuting with
the action of \(\wUq\). By orthogonality and completeness of the Casimir projectors,
for each \(i=1,2\) we have
\[
 Q_{i,r}Q_{i,r'}=\delta_{r,r'}Q_{i,r},
 \qquad
 \sum_{r\geq0}Q_{i,r}=\mathrm{Id}.
\]
Indeed, at every pair of spins \((j_1,j_2)\), each admissible
index \(k\) determines precisely one value of \(k_1\) and one
value of \(k_2\).

Denote the images of these projectors by
\(G_{i,r}=\operatorname{Im}Q_{i,r}\). Explicitly,
\[
 G_{1,r}
 =\prod_{k\geq0}\mathbf{1}_{\{2t_y=k+r\}}F_k,
 \qquad
 G_{2,r}
 =\prod_{k\geq0}\mathbf{1}_{\{2t_x=k+r\}}F_k.
\]
For \(r\geq0\), substituting \(k=2t_y-r\) and \(k=2t_x-r\),
respectively, into the admissibility condition and the expressions~\eqref{spinsign} for \(s_k\) and \(\eta_k\) gives
\[
\begin{array}{c|c|c|c|c}
 i & \mathbf{1}_{S_{i,r}}
   & s_{i,r}
   & \eta_{i,r}
   & q^{\pm2s_{i,r}}\\ \hline
 1 & \mathbf{1}_{\{2(t_y-t_x)\leq r\leq2t_y\}}
   & t_x-t_y+r
   & \varepsilon\eta(-1)^{2t_y-r}
   & (xy^{-1}q^{2r})^{\pm1}\\[4pt]
 2 & \mathbf{1}_{\{2(t_x-t_y)\leq r\leq2t_x\}}
   & t_y-t_x+r
   & \varepsilon\eta(-1)^{2t_x-r}
   & (x^{-1}yq^{2r})^{\pm1}
\end{array}
\]
Here \(S_{i,r}\subseteq J^2\) denotes the support of \(G_{i,r}\).
Observe that its Weyl sign may vary with the pair of spins even
for fixed \(r\).

Write \(\widehat{\otimes}_i\) for the presentation of the completed
tensor product obtained by fixing the index \(k_i\). The two
mixed decompositions are
\[
\begin{aligned}
 \msf{P}_\varepsilon(x)\widehat{\otimes}_1\msf{P}_\eta(y)
 &\simeq\prod_{r\geq0}G_{1,r}
 =\prod_{r\geq0}\msf{P}_{\varepsilon\eta(-1)^{2t_y-r}}(xy^{-1}q^{2r}),\\
 \msf{P}_\varepsilon(x)\widehat{\otimes}_2\msf{P}_\eta(y)
 &\simeq\prod_{r\geq0}G_{2,r}
 =\prod_{r\geq0}\msf{P}_{\varepsilon\eta(-1)^{2t_x-r}}(x^{-1}yq^{2r}).
\end{aligned}
\]

For each pair of spins \((j_1,j_2)\), the reindexing
\eqref{eq:polarized-endpoint-reindexing} preserves the irreducible
summands. Thus, on every \(T_{N,M}\), all three presentations
have the same joint kernel \(K_{N,M}\) on \(T\) and hence induce
the same topology. The identity on \(T\) therefore extends to
continuous isomorphisms
\[
 \msf{P}_\varepsilon(x)
 \widehat{\otimes}_1
 \msf{P}_\eta(y)
 \simeq
 \msf{P}_\varepsilon(x)
 \widehat{\otimes}
 \msf{P}_\eta(y)
 \simeq
 \msf{P}_\varepsilon(x)
 \widehat{\otimes}_2
 \msf{P}_\eta(y).
\]
The common components of the individual factors are determined
by orthogonality of the Casimir projectors,
\[
 Q_{1,r}\Pi_k
 =\mathbf{1}_{\{2t_y=k+r\}}\Pi_k,
 \qquad
 Q_{2,r}\Pi_k
 =\mathbf{1}_{\{2t_x=k+r\}}\Pi_k.
\]
Hence, \(F_k\) and \(G_{1,r}\) have the same irreducible components at precisely those pairs of spins in the support of \(F_k\) for which \(2j_2=k+r\). For \(F_k\) and \(G_{2,r}\), the corresponding condition is \(2j_1=k+r\).

For \(j_1=j_2=j\), we have \(k_1=k_2=2j-k=s_k\).
Thus both mixed presentations coincide and group the summands
by their spin. For \(\eta=\varepsilon\), this gives
\[
 \msf{P}_\varepsilon(x)
 \widehat{\otimes}_{\widehat B}
 \msf{P}_\varepsilon(x)
 \simeq
 \prod_{r\geq0}
 \left(
   \prod_{\substack{j\in J\\r\leq 2j}}
   \wt{V}_{r,(-1)^{2j-r}}
 \right).
\]
In particular, at each spin \(j\), the projectors \(\Pi_0\)
and \(Q_{1,0}=Q_{2,0}\) select the summands
\(\wt{V}_{2j,+1}\) and \(\wt{V}_{0,(-1)^{2j}}\), respectively.

\subsection{Specialization and characters}
\subsubsection{Specialization \(\operatorname{ev}_j\) commutes with the completed tensor product of
polarized modules}\label{specchar}
For \(\boldsymbol j=(j_1,\ldots,j_d)\in J^d\),
put
\[
 \delta_{\boldsymbol j}=\prod_{a=1}^d\delta_{j_a}^{x_a}.
\]
For any module \(W\) over \(\widehat B^{(d)}\), we have
\[
 \operatorname{ev}_{\boldsymbol j}(W)
 :=W\otimes_{\widehat B^{(d)},\operatorname{ev}_{\boldsymbol j}}
 \mathbb C
 \simeq\delta_{\boldsymbol j}W.
\]
Since \(\delta_{\boldsymbol j}e_{\boldsymbol N}
=\delta_{\boldsymbol j}\) whenever \(2j_a<N_a\) for all \(a\),
specialization of \(\widehat T\) reduces to specialization of
the finite tensor product \(T_{\boldsymbol N}\). In particular, for any \(\sigma,\tau\in\{+,-\}\), we obtain
\[
 \operatorname{ev}_{j_1,j_2}
 \bigl(\overline{T^{\sigma\tau}}\bigr)
 \simeq
 \operatorname{ev}_{j_1,j_2}
 \bigl(\msf{P}_\varepsilon(x)
 \widehat{\otimes}\msf{P}_\eta(y)\bigr)\simeq
 \operatorname{ev}_{j_1}\bigl(\msf{P}_\varepsilon(x)\bigr)
 \otimes
 \operatorname{ev}_{j_2}\bigl(\msf{P}_\eta(y)\bigr)\simeq
 \wt{V}_{j_1,\varepsilon}\otimes\wt{V}_{j_2,\eta}.
\]
Moreover, for \(0\leq k\leq2\min(j_1,j_2)\), we have
\[
 \operatorname{ev}_{j_1,j_2}(\Pi_k)
 =\operatorname{ev}_{j_1,j_2}(Q_{1,2j_2-k})
 =\operatorname{ev}_{j_1,j_2}(Q_{2,2j_1-k}).
\]
Thus all four presentations described in Section~\ref{fourpres} recover the same decomposition
\[
 \wt{V}_{j_1,\varepsilon}\otimes \wt{V}_{j_2,\eta}
 \simeq
 \bigoplus_{k=0}^{2\min(j_1,j_2)}
 \wt{V}_{j_1+j_2-k,\,\varepsilon\eta(-1)^k}.
\]

For repeated arguments, specialization at \(j\) applies to every
occurrence of the same argument. In particular,
\[
 \operatorname{ev}_j
 \bigl(\msf{P}_\varepsilon(x)
 \widehat{\otimes}_{\widehat B}\msf{P}_\varepsilon(x)\bigr)\simeq
 \wt{V}_{j,\varepsilon}\otimes\wt{V}_{j,\varepsilon}\simeq
 \bigoplus_{k=0}^{2j}\wt{V}_{2j-k,\,(-1)^k}.
\]

\subsubsection{Characters}
Let \(z\) be a formal weight variable and consider the character
algebra \(
 \mathcal X^{(d)}
 =\varprojlim_{\boldsymbol N}
 A_{\boldsymbol N}[z,z^{-1}].\)
The character of a polarized module is given by
\[
 \operatorname{ch}_z\msf{P}_\varepsilon(x)
 =\sum_{j\in J}\delta_j^x
   \sum_{\mu=-j}^{j}z^{2\mu}
 =\sum_{j\in J}\delta_j^x[2j+1]_z.
\]
In particular, it is independent of the Weyl sign. All four presentations give the same identity in \(\mathcal X^{(2)}\),
\[
 \begin{aligned}
 \operatorname{ch}_z\msf{P}_\varepsilon(x)\,
 \operatorname{ch}_z\msf{P}_\eta(y)
 =
 \operatorname{ch}_z
 \bigl(\msf{P}_\varepsilon(x)
 \widehat{\otimes}\msf{P}_\eta(y)\bigr)=\\
 =\sum_{k\geq0}
 \operatorname{ch}_z\msf{P}_{\eta_k}(xyq^{-2k})
 =\sum_{r\geq0}
 \operatorname{ch}_z\msf{P}_{\eta_{1,r}}(xy^{-1}q^{2r})&=\sum_{r\geq0}
 \operatorname{ch}_z\msf{P}_{\eta_{2,r}}(x^{-1}yq^{2r}).
 \end{aligned}
\]
All three series converge in the \(I_N\)-topology, since their
images in \(A_{N,M}[z,z^{-1}]\) are finite sums.

Finally, taking characters commutes with specialization,
\[
 \operatorname{ev}_{\boldsymbol j}
 \bigl(\operatorname{ch}_z W\bigr)
 =
 \operatorname{ch}_z
 \bigl(\operatorname{ev}_{\boldsymbol j}W\bigr).
\]
Consequently, specializing the character identity at
\((j_1,j_2)\) recovers
\[
 [2j_1+1]_z[2j_2+1]_z
 =
 \sum_{k=0}^{2\min(j_1,j_2)}
 [2(j_1+j_2-k)+1]_z.
\]
\section{Invariants of links associated with polarized modules}\label{sec:polarized_links}
In this section, we define the category of polarized modules \(\mc{P}(x_1,\ldots,x_d)\), show that it is a ribbon category and obtain invariants of links using Reshetikhin-Turaev functor \cite{RT1}.

\subsection{The category of polarized modules \(\mc{P}(x_1,\ldots,x_d)\)}
Fix the arguments $x_1,\ldots,x_d$ and the ring $\dB$. As in Section~\ref{subsec:polarized-completion}, $\msf{P}_\varepsilon(x)$ denotes the completed polarized module. We regard it as a family
over $\wh{B}^{(d)}$ by letting it depend on the corresponding coordinate.

\begin{definition}
The category of polarized modules $\mathcal P(x_1,\ldots,x_d)$ is the category generated by the polarized modules $\msf{P}_{\pm1}(x_i)$ and the unit $\mbf{1}=\dB$ with the counit action, under completed tensor products over $\dB$, finite direct sums, duals
and direct summands, including isomorphic copies. The morphisms are continuous $\dB$-linear homomorphisms of $\wUq$-modules.
\end{definition}

More precisely, we take these operations in the category of
products of finite-dimensional type $1$ modules for $\wUq$, equipped with the product topology. Writing $W_{\boldsymbol j}=\delta_{\boldsymbol j}W$ as in Section~\ref{specchar},
we have
\begin{equation}\label{eq:ribbon_products}
\begin{aligned}
 W\widehat\otimes_{\dB} Z
 &=
 \prod_{\boldsymbol j\in J^d}
 W_{\boldsymbol j}\otimes_{\mathbb C}Z_{\boldsymbol j},
 &
 W^\vee
 &=
 \prod_{\boldsymbol j\in J^d}W_{\boldsymbol j}^*,
 \\
 \operatorname{Hom}_{\mathcal P}(W,Z)
 &=
 \prod_{\boldsymbol j\in J^d}
 \operatorname{Hom}_{\wUq}
 (W_{\boldsymbol j},Z_{\boldsymbol j}),
 &
 \operatorname{End}_{\mathcal P}(\mathbf 1)
 &=\dB.
\end{aligned}
\end{equation}
Indeed, each homomorphism commutes with every
$\delta_{\boldsymbol j}$, and a product of homomorphisms is
continuous. On $W^\vee$ the action is given by $(Xf)(u)=f(S(X)u)$.
This is the dual with values in $\dB$. We suppress the subscript $\dB$ below.

\begin{theorem}\label{thm:ribbon_category}
The category $\mathcal P(x_1,\ldots,x_d)$ is ribbon.
Its braiding, twist and pivotal isomorphism are given by
\begin{equation*}
 \mathsf c_{A,B}=\operatorname{flip}R_{A,B},
 \qquad
 \vartheta_A=v_A^{-1},
 \qquad
 j_A(u)(f)=f(Ku),
\end{equation*}
where $\operatorname{flip}$ interchanges the tensor factors.

Identification of the variables $x_1,\ldots,x_d$ and 
specialization at any $\boldsymbol j\in J^d$ are ribbon functors.
\end{theorem}
The proof is parallel to the finite-dimensional case of $\Uq$. All these maps commute with the projections to smaller finite quotients. By \eqref{eq:ribbon_products} they define continuous
maps satisfying the same identities in the inverse limit.

\subsubsection{The Weyl element and the twist}
Recall that by~\eqref{clos}, the upper and lower branches give two presentations
of the same polarized module $\mathsf{P}_{\varepsilon}(x)$.
In particular, \eqref{prels} gives
\begin{equation}\label{eq:ribbon_bases}
    u_i^-=\varepsilon
    \sum_{\substack{j\in J\\2j\geq i}}
    \gamma_j\delta_j^x u_{2j-i}^+,
    \qquad
    \gamma_j=(-1)^jq^{-j(j+1)},
\end{equation}
where the sum converges in the $I_N$-topology.

Recall that $r_x\in\widehat{B}_x$ is given by~\eqref{pring},
\[
r_x=\sum_{j\in J}q^{-2j(j+1)}\delta_j^x
\in\widehat B_x.
\]
By~\eqref{pact}, the Weyl element and the twist act as follows
\begin{equation}\label{eq:ribbon_weyl}
    \begin{aligned}
        wu_i^+&=(-1)^i u_i^-,
        & wu_i^-&=(-1)^i r_x u_i^+,\\
        w^{-1}&=r_x^{-1}w,
        & \vartheta^{\pm 1}u_i^\sigma
        &=r_x^{\mp 1}u_i^\sigma,
        \qquad \sigma\in\{+,-\}.
    \end{aligned}
\end{equation}

Extend $\theta$ to $\widetilde{U}_q(\mathfrak{sl}_2)$ by
$\theta(w)=w$ and denote by
${}^{\theta}\mathsf{P}_{\varepsilon}(x)$
the module with the underlying space of
$\mathsf{P}_{\varepsilon}(x)$ and the action
\[
    A\cdot_{\theta}u=\theta(A)\cdot u,\quad \forall A\in\wUq.
\]
Since $wA=\theta(A)w$, the Weyl element defines an isomorphism
\[
    w\colon\mathsf{P}_{\varepsilon}(x)
    \longrightarrow{}^{\theta}\mathsf{P}_{\varepsilon}(x).
\]
Moreover, by~\eqref{defw},
\begin{equation*}
    w^2=\vartheta^{-1},
    \qquad
    w(u\otimes v)=\mc{R}^{-1}(wu\otimes wv),\qquad u\in\mathsf{P}_{\varepsilon}(x),\,v\in\mathsf{P}_{\eta}(y).
\end{equation*}

Thus, passing from one presentation of
$\mathsf{P}_{\varepsilon}(x)$ to the other amounts to
expressing the identity morphism in different bases $u_k^+$ and $u_k^-$,
whereas the Weyl element intertwines the actions on
$\mathsf{P}_{\varepsilon}(x)$ and
${}^{\theta}\mathsf{P}_{\varepsilon}(x)$.

\subsubsection{Evaluation and coevaluation}
\label{sec:ribbon_duality}
Denote by $(u_i^\pm)^*$ the elements of
$\mathsf{P}_{\varepsilon}(x)^\vee$ determined by
\[
    (u_i^\pm)^*(u_k^\pm)=\delta_{ik}p_i^x,
\]
where recall that $p_i^x=1-\sum_{\substack{j\in J\\2j<i}}\delta_j^x$. The left and right evaluations and coevaluations are given by
\begin{equation*}
    \begin{aligned}
        \lev(f\otimes u)
        &=f(u), &\lcoev(1)
        &=\sum_{i\geq 0}
        u_i^\pm\otimes (u_i^\pm)^*,\\
        \rev(u\otimes f)
        &=f(Ku),
        &\rcoev(1)
        &=\sum_{i\geq 0}(xq^{-2i})^{\mp 1}
        (u_i^\pm)^*\otimes u_i^\pm.
    \end{aligned}
\end{equation*}
Both sums converge in the $I_N$-topology, since $p_i^x$ vanishes modulo $I_N^x$ for $i\geq N$.

Polarized module and its dual are given by
\begin{equation}\label{eq:ribbon_dual}
    \mathsf{P}_{\varepsilon}(x)
    \simeq
    \prod_{j\in J}
    \widetilde{V}_{j,\varepsilon},\quad \mathsf{P}_{\varepsilon}(x)^\vee
    \simeq
    \prod_{j\in J}
    \widetilde{V}_{j,(-1)^{2j}\varepsilon}.
\end{equation}

At each spin $j$, we normalize the second isomorphism
in~\eqref{eq:ribbon_dual} by requiring
\[
    \lev\bigl(u_0^+(A^\vee)\otimes u_{2j}^+(A)\bigr)=1,
    \qquad A=\mathsf P_\varepsilon(x).
\]
So, the left evaluation and coevaluation are
\begin{equation}\label{eq:ribbon_pairing}
    \begin{aligned}
        \lev(u_i^+\otimes u_k^+)
        &=
        \delta_{\frac{i+k}{2}}^x
        (-1)^i x^{-i}q^{i(i-1)}
        \frac{[i]_q![k]_q!}{[i+k]_q!},\\
        \lcoev(1)
        &=
        \sum_{i,k\geq 0}
        \delta_{\frac{i+k}{2}}^x
        (-1)^i x^i q^{-i(i-1)}
        \frac{[i+k]_q!}{[i]_q![k]_q!}
        u_k^+\otimes u_i^+.
    \end{aligned}
\end{equation}
and the right evaluation and coevaluation are
\begin{equation*}
    \begin{aligned}
        \rev(u_i^+\otimes u_k^+)
        &=
        \delta_{\frac{i+k}{2}}^x
        (-1)^k x^{-i}q^{i(i-1)}
        \frac{[i]_q![k]_q!}{[i+k]_q!},\\
        \rcoev(1)
        &=
        \sum_{i,k\geq 0}
        \delta_{\frac{i+k}{2}}^x
        (-1)^k x^i q^{-i(i-1)}
        \frac{[i+k]_q!}{[i]_q![k]_q!}
        u_k^+\otimes u_i^+.
    \end{aligned}
\end{equation*}
The Weyl signs of the vectors are determined by
the corresponding tensor factors. These formulas can be derived by analogy with \cite[Section 2.3.4]{Sol} for finite-dimensional representations, and passing to the inverse limit completes the derivation.

The remaining endpoint presentations follow from~\eqref{prels}.
Indeed, at each spin $j$, changing an upper endpoint of
depth $i$ to a lower one amounts to replacing $i$ by $2j-i$
and multiplying the corresponding coefficient by
$\eta\gamma_j$ for evaluations and by $(\eta\gamma_j)^{-1}$
for coevaluations, where $\eta=\varepsilon$ for
$\mathsf{P}_{\varepsilon}(x)$ and
$\eta=(-1)^{2j}\varepsilon$ for its dual.

In particular, since
$\varepsilon\gamma_j\cdot(-1)^{2j}\varepsilon\gamma_j
=q^{-2j(j+1)}$, in the $--$ presentation we obtain
\begin{equation*}
    \begin{aligned}
        \overleftarrow{\operatorname{ev}}
        (u_i^-\otimes u_k^-)
        &=
        \delta_{\frac{i+k}{2}}^x
        (-1)^k r_x x^{-k}q^{k(k-1)}
        \frac{[i]_q![k]_q!}{[i+k]_q!},\\
        \overleftarrow{\operatorname{coev}}(1)
        &=
        \sum_{i,k\geq 0}
        \delta_{\frac{i+k}{2}}^x
        (-1)^k r_x^{-1}x^k q^{-k(k-1)}
        \frac{[i+k]_q!}{[i]_q![k]_q!}
        u_k^-\otimes u_i^-.
    \end{aligned}
\end{equation*}
The right evaluation and coevaluation are obtained by
replacing $(-1)^k$ with $(-1)^i$ and interchanging the
Weyl signs of the tensor factors.

In the mixed presentations, the numerical coefficients
of the left and right evaluations coincide, and similarly
for the coevaluations. Suppressing the arrows, we obtain
\begin{equation*}
    \begin{aligned}
        \operatorname{ev}(u_i^+\otimes u_k^-)
        &=xq^{-2i}\operatorname{ev}(u_i^-\otimes u_k^+)\\
        &=\delta_{ik}\varepsilon(-1)^i x^{-i}q^{i(i-1)}
        \sum_{\substack{j\in J\\2j\geq i}}
        \gamma_j\delta_j^x
        \frac{[i]_q![2j-i]_q!}{[2j]_q!},
    \end{aligned}
\end{equation*}
and
\begin{equation*}
    \begin{aligned}
        \operatorname{coev}(1)
        &=
        \sum_{j\in J}\sum_{i=0}^{2j}
        \frac{\varepsilon(-1)^i\delta_j^x}{\gamma_j}
        x^i q^{-i(i-1)}
        \frac{\displaystyle\prod_{l=0}^{i-1}[-l]_{q,x}}
        {[i]_q!}
        u_i^-\otimes u_i^+\\
        &=
        \sum_{j\in J}\sum_{i=0}^{2j}
        \frac{\varepsilon(-1)^i\delta_j^x}{\gamma_j}
        x^{i+1}q^{-i(i+1)}
        \frac{\displaystyle\prod_{l=0}^{i-1}[-l]_{q,x}}
        {[i]_q!}
        u_i^+\otimes u_i^-.
    \end{aligned}
\end{equation*}

Observe that, at a generic Verma specialization, weight
conservation allows nonzero pairings only between vectors
belonging to opposite branches. In the completion, relations~\eqref{prels} allow nonzero pairings within the same branch,
supported at the spin $j=\frac{i+k}{2}$.

Now the quantum dimension of a polarized
module is given by
\begin{equation*}
    \begin{aligned}
        \dim_q\mathsf{P}_{\varepsilon}(x)
        &=\rev
        \circ\lcoev(1)
        =\lev
        \circ\rcoev(1)\\
        &=\sum_{i\geq 0}p_i^x xq^{-2i}
        =\frac{xq-x^{-1}q^{-1}}{q-q^{-1}}
        =[1]_{q,x}.
    \end{aligned}
\end{equation*}

\subsubsection{The $\mathcal{R}$-matrix and the crossings}
\label{sec:ribbon_R_matrix}

Denote by $R_{x,y}$ the action of the universal
$\mathcal{R}$-matrix \eqref{rmatr} on
$\mathsf{P}_{\varepsilon}(x)\widehat{\otimes}
\mathsf{P}_{\eta}(y)$. The positive and negative crossings
are given by
\begin{equation}\label{eq:ribbon_crossing_weights}
    \check{R}^+_{x,y}=\operatorname{flip}\circ R_{x,y},
    \qquad
    \check{R}^-_{x,y}=(\check{R}^+_{y,x})^{-1}
    =R_{y,x}^{-1}\circ\operatorname{flip}.
\end{equation}
Both maps take values in
$\mathsf{P}_{\eta}(y)\widehat{\otimes}
\mathsf{P}_{\varepsilon}(x)$.

Fix an endpoint presentation $\sigma,\tau\in\{+,-\}$
as in Section~\ref{fourpres}, and consider
$u_k^\sigma(x)\in\mathsf{P}_{\varepsilon}(x)$ and
$u_m^\tau(y)\in\mathsf{P}_{\eta}(y)$, where the arguments
are retained to indicate the respective modules.
The upper and lower indices of a matrix element record
the incoming and outgoing depths, respectively,
\begin{equation*}
    \check{R}^\pm_{x,y}
    \bigl(u_k^\sigma(x)\otimes u_m^\tau(y)\bigr)
    =
    \sum_{k',m'\geq 0}
    (\check{R}^\pm_{x,y})^{k,m}_{m',k'}
    u_{m'}^\tau(y)\otimes u_{k'}^\sigma(x).
\end{equation*}

In what follows, we abuse notation by suppressing the
check in the matrix elements of the crossings.
The only nonzero matrix elements are of the form
\begin{equation}\label{eq:ribbon_crossing_entries}
    \begin{aligned}
        (R^+_{x,y})^{k,m}_{m+\tau n,k-\sigma n}
        &=
        \bigl(\mathcal{K}_{k-\sigma n,m+\tau n}(x,y)
        \bigr)^{\sigma\tau}
        \frac{q^{\binom{n}{2}}(q-q^{-1})^n}{[n]_q!}
        \prod_{l=0}^{n-1}d_l^+,\\
        (R^{-}_{x,y})^{k,m}_{m-\tau n,k+\sigma n}
        &=
        \bigl(\mathcal{K}_{k,m}(x,y)\bigr)^{-\sigma\tau}
        \frac{q^{-\binom{n}{2}}(q^{-1}-q)^n}{[n]_q!}
        \prod_{l=0}^{n-1}d_l^-,
    \end{aligned}
\end{equation}
where $n\geq 0$, the Cartan factor $q^{H\otimes H/2}$ acts on
$u_k^\sigma(x)\otimes u_m^\tau(y)$ by multiplication by
$\bigl(\mathcal{K}_{k,m}(x,y)\bigr)^{\sigma\tau}$, where
\[
    \mathcal{K}_{k,m}(x,y)
    =\sum_{j,j'\in J}
    q^{2(j-k)(j'-m)}\delta_j^x\delta_{j'}^y
    =x^{-m}y^{-k}q^{2km}
    \sum_{j,j'\in J}
    q^{2jj'}\delta_j^x\delta_{j'}^y,
\]
\[
    \mathcal{K}_{k,m}(x,y)^{-1}
    =x^my^kq^{-2km}
    \sum_{j,j'\in J}
    q^{-2jj'}\delta_j^x\delta_{j'}^y.
\]
The remaining factors are given by
\begin{equation}\label{eq:ribbon_R_presentations}
    \begin{array}{c|cc}
        (\sigma,\tau)&d_l^+&d_l^-\\ \hline
        (+,+)&
        [k-l]_q[-m-l]_{q,y}&
        [-k-l]_{q,x}[m-l]_q\\
        (-,-)&
        [-k-l]_{q,x}[m-l]_q&
        [k-l]_q[-m-l]_{q,y}\\
        (+,-)&
        [k-l]_q[m-l]_q&
        [-k-l]_{q,x}[-m-l]_{q,y}\\
        (-,+)&
        [-k-l]_{q,x}[-m-l]_{q,y}&
        [k-l]_q[m-l]_q
    \end{array}
\end{equation}

Each matrix element is supported on
$p_k^xp_m^yp_{k'}^xp_{m'}^y$ and vanishes for negative
depths. The operator $E^n\otimes F^n$ in \eqref{rmatr} is
supported on $p_n^xp_n^y$ and hence vanishes in
$T_{N,M}$ for $n\geq\min(N,M)$. Thus the partial
sums stabilize in every finite quotient, proving
convergence in the $I_N$-topology. The same argument
applies to $\mathcal{R}^{-1}$.

\subsubsection{The $q3j$-symbols}
Denote by
\[
    \pi_n\colon
    \mathsf{P}_{\varepsilon}(x)\widehat{\otimes}
    \mathsf{P}_{\eta}(y)\longrightarrow F_n,
    \qquad
    \psi_n\colon F_n\longrightarrow
    \mathsf{P}_{\varepsilon}(x)\widehat{\otimes}
    \mathsf{P}_{\eta}(y),
\]
where
\begin{equation*}
    F_n=\mathsf{P}_{\varepsilon\eta(-1)^n}(z),
    \qquad z=xyq^{-2n},\qquad n\geq 0,
\end{equation*}
is the $n$-th factor in the decomposition~\eqref{eq:polarized-completed-decomposition}.

\begin{definition}\label{def:ribbon_q3j}
The $q3j$-symbols for the projection and the embedding
in the $++$ presentation are defined by
\begin{equation}\label{eq:ribbon_q3j_definition}
    \begin{aligned}
        \pi_n\bigl(u_k^+(x)\otimes u_m^+(y)\bigr)
        &=
        \sum_{d\geq 0}
        \left[\begin{matrix}
            x&y&z\\ k&m&d
        \end{matrix}\right]_q^\pi u_d^+(z),\\
        \psi_n\bigl(u_d^+(z)\bigr)
        &=
        \sum_{k,m\geq 0}
        \left[\begin{matrix}
            x&y&z\\ k&m&d
        \end{matrix}\right]_q^\psi
        u_k^+(x)\otimes u_m^+(y).
    \end{aligned}
\end{equation}
The upper row records the arguments of the three polarized
modules and the lower row records the corresponding depths.
\end{definition}
Since $\Delta(K)=K\otimes K$, preservation of weights gives
\[
    (xq^{-2k})(yq^{-2m})=zq^{-2d},
    \qquad k+m=n+d.
\]
Consequently, both $q3j$-symbols vanish unless $k+m=n+d$,
so the sum defining $\psi_n$ is finite.
All subsequent formulae are understood on the common
support of the three vectors and extended by zero elsewhere.

\subsubsection{Formulae for the $q3j$-symbols}
Let us denote
\[
    C_k(x)=\frac{\displaystyle\prod_{l=0}^{k-1}[-l]_{q,x}}
                       {[k]_q!}.
\]
\begin{proposition}\label{prop:ribbon_q3j}
For $z=xyq^{-2n}$ and $d=k+m-n$, the $q3j$-symbol
for the projection is given by
\begin{equation*}
    \left[\begin{matrix}
        x&y&z\\ k&m&d
    \end{matrix}\right]_q^\pi
    =
    \sum_{t=\max(0,n-m)}^{\min(k,n)}
    \frac{(-1)^t x^{-t}y^{k-t}
    q^{t(t-1)-(k-t)(m+n-t)}}{C_t(x)C_{n-t}(y)}
    \begin{bmatrix}n\\ t\end{bmatrix}_q
    \begin{bmatrix}k\\ t\end{bmatrix}_q
    \begin{bmatrix}m\\ n-t\end{bmatrix}_q.
\end{equation*}
The corresponding $q3j$-symbol for the embedding is
given by
\begin{equation*}
    \left[\begin{matrix}
        x&y&z\\ k&m&d
    \end{matrix}\right]_q^\psi
    =
    x^{n-m}y^{n-k}q^{2km-n(n-1)}
    \frac{C_k(x)C_m(y)C_n(x)C_n(y)}
         {C_d(z)C_n(xyq^{1-n})}
    \left[\begin{matrix}
        x&y&z\\ k&m&d
    \end{matrix}\right]_q^\pi.
\end{equation*}
\end{proposition}
The derivation is completely parallel to \cite[Section 3.1]{Sol}, also see \cite{Kir}.

Recall that from~\eqref{pact} we have
\[
    u_k^-(x)=\varepsilon\gamma_j u_{2j-k}^+(x),
    \qquad
    u_m^-(y)=\eta\gamma_{j'}u_{2j'-m}^+(y),
    \qquad
    u_d^-(z)=\varepsilon\eta(-1)^n\gamma_s u_{2s-d}^+(z).
\]
Hence, in the presentation $\sigma,\tau$,
\begin{equation}\label{eq:ribbon_q3j_change_basis}
    \begin{aligned}
        \pi_n\bigl(u_k^\sigma(x)\otimes u_m^\tau(y)\bigr)
        &=
        L\left[\begin{matrix}
            x&y&z\\ k'&m'&d'
        \end{matrix}\right]_q^\pi u_d^\nu(z),\\
        \psi_n\bigl(u_d^\nu(z)\bigr)
        &=
        \sum_{k,m}
        L^{-1}\left[\begin{matrix}
            x&y&z\\ k'&m'&d'
        \end{matrix}\right]_q^\psi
        u_k^\sigma(x)\otimes u_m^\tau(y),
    \end{aligned}
\end{equation}
where $d$ is measured from the endpoint $\nu$ of $F_n$
and $k',m',d'$ are measured from the upper endpoints.
The corresponding depths and coefficients are given by
\begin{equation}\label{eq:ribbon_q3j_presentations}
    \begin{array}{c|c|c|ccc|c}
        (\sigma,\tau)&\nu&d&k'&m'&d'&L\\ \hline
        (+,+)&+&k+m-n&k&m&d&1\\
        (-,-)&-&k+m-n&2j-k&2j'-m&2s-d&
        (-1)^n\gamma_j\gamma_{j'}/\gamma_s\\
        (+,-)&+&2j'-n+k-m&k&2j'-m&d&\eta\gamma_{j'}\\
        (-,+)&+&2j-n-k+m&2j-k&m&d&\varepsilon\gamma_j
    \end{array}
\end{equation}
The sum in \eqref{eq:ribbon_q3j_change_basis} is taken over
all admissible pairs $(k,m)$ giving the prescribed depth $d$.
To change the endpoint of $F_n$, replace $d$ by $2s-d$ and
$L$ by $L(\varepsilon\eta(-1)^n\gamma_s)^{-\nu}$,
keeping $d'$ fixed.

For the mixed decompositions of Section~\ref{fourpres},
the projections $\pi_{i,r}$ and embeddings $\psi_{i,r}$
are obtained from $\pi_n$ and $\psi_n$, respectively,
by the following substitutions at each pair of spins
$(j,j')$,
\[
    \begin{array}{c|ccc}
        & n & z & d\\ \hline
        G_{1,r}&2j'-r&xy^{-1}q^{2r}&r+k-m\\
        G_{2,r}&2j-r&x^{-1}yq^{2r}&r-k+m
    \end{array}
\]
with both maps extended by zero outside the corresponding
supports.

For $y=x$, both presentations coincide and $r=2j-n$
is the spin of the intermediate factor. If the second
module is $\mathsf{P}_{\varepsilon}(x)^\vee$, then
$G_{1,0}$ is the tensor unit and
\[
    \psi_{1,0}(1)=
    \frac{1}{[1]_{q,x}}
    \left(\sum_{j\in J}(-1)^{2j}\delta_j^x\right)
    \overleftarrow{\operatorname{coev}}(1).
\]

\subsection{The Reshetikhin--Turaev functor}
\label{sec:polarized_RT}

Let $\mathcal P=\mathcal P(x_1,\ldots,x_d)$. The objects of
$\operatorname{Rib}_{\mathcal P}$ are finite ordered sequences of
oriented intervals colored by objects of $\mathcal P$. Its morphisms
are $\mathcal P$-colored ribbon graphs up to isotopy relative to the
boundary. Composition is given by stacking and the tensor product
by juxtaposition. By Theorem~\ref{thm:ribbon_category} and~\cite{RT1}, we have a ribbon functor
\begin{equation*}
    \mathcal F\colon\operatorname{Rib}_{\mathcal P}
    \longrightarrow\mathcal P.
\end{equation*}
We read graphs from bottom to top and tensor factors from left
to right. An upward ribbon colored by $A$ contributes $A$ and a
downward one $A^\vee$. The empty sequence is sent to $\mathbf 1$.
We write $1_A$ for the identity of $A$ and $\otimes$ for the
completed tensor product in $\mathcal P$. In particular,
\[
    \mathcal F(H\circ G)=\mathcal F(H)\circ\mathcal F(G),
    \qquad
    \mathcal F(G\otimes H)=\mathcal F(G)\otimes\mathcal F(H).
\]

\subsubsection{Elementary graphs}

We use the blackboard framing and indicate at the bases the objects
assigned to the intervals. A coupon colored by a morphism $f$ is sent to
$f$, with inputs at its lower base and outputs at its upper base.
We draw the projection $\pi_n$ and the embedding $\psi_n$ as
trivalent vertices.

\begin{figure}[ht]
    \centering
    \includegraphics{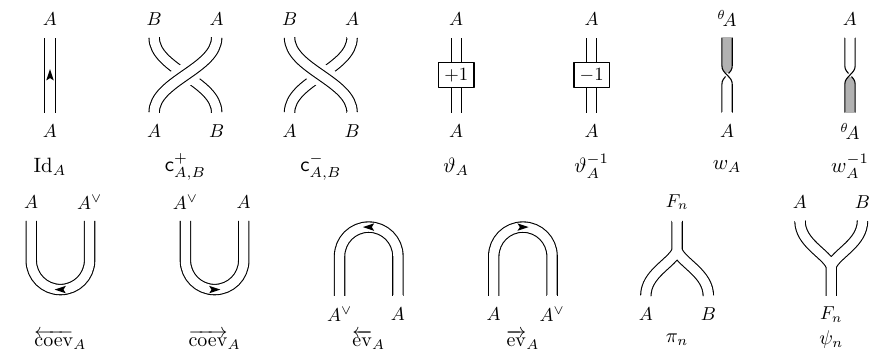}
    \caption{Elementary graphs and their images.
    The marks $\pm1$ denote full twists.}
    \label{fig:polarized_elementary}
\end{figure}

Denote $A=\mathsf P_\varepsilon(x)$ and $B=\mathsf P_\eta(y)$. In Figure~\ref{fig:polarized_elementary},
$\mathsf c^+_{A,B}=\mathsf c_{A,B}$ and
$\mathsf c^-_{A,B}=(\mathsf c_{B,A})^{-1}$.
These are $\check R^\pm_{x,y}$ of~\eqref{eq:ribbon_crossing_weights}.
The matrix elements of the trivalent vertices are given by
the $q3j$-symbols in~\eqref{eq:ribbon_q3j_change_basis}.

For example, a downward $A$ crossing over an upward $B$ gives
\begin{gather*}
    \begin{aligned}
        \mathsf c^+_{A^\vee,B}
        ={}&(\overleftarrow{\operatorname{ev}}_A
             \otimes 1_B\otimes 1_{A^\vee})\\
           &{}\circ(1_{A^\vee}\otimes\mathsf c^-_{B,A}
             \otimes 1_{A^\vee})
             \circ(1_{A^\vee}\otimes 1_B
             \otimes\overleftarrow{\operatorname{coev}}_A).
    \end{aligned}
    \\[3pt]
    \includegraphics{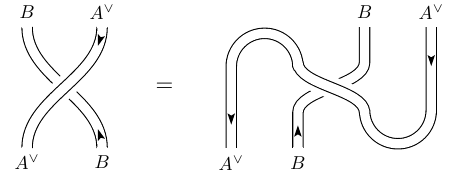}\notag
\end{gather*}

\subsubsection{White and grey ribbons}

In~\cite[Figure~24]{Sol} we introduced white and grey ribbons, each represent highest
and lowest weight Verma modules, respectively. Here we use white
and grey to distinguish the upper and lower endpoint presentations
$u_k^+(x)$ and $u_k^-(x)$ of the same polarized module
$\mathsf P_\varepsilon(x)$. The shade is independent of the
orientation and the Weyl sign~$\varepsilon$.

A change of presentation is indicated by a transverse line.
It represents the identity of $A=\mathsf P_\varepsilon(x)$
written in different bases. More precisely, at spin $j$, let
\[
    u_k^\sigma(x)=
    \sum_{m=0}^{2j}(U^A_{\tau\sigma})^k_m u_m^\tau(x).
\]
By~\eqref{eq:ribbon_bases}, we have
\begin{equation}\label{eq:polarized_change}
    (U^A_{-+})^k_m
    =(\varepsilon\gamma_j)^{-1}\delta_{m,2j-k},
    \qquad
    (U^A_{+-})^k_m
    =\varepsilon\gamma_j\delta_{m,2j-k},
    \qquad
    (U^A_{\sigma\sigma})^k_m=\delta_{mk}.
\end{equation}
In the dual bases the corresponding matrix is the inverse
transpose. Under the identification~\eqref{eq:ribbon_dual},
we use~\eqref{eq:polarized_change} with Weyl sign
$(-1)^{2j}\varepsilon$.

We represent the Weyl element
$w_A\colon A\longrightarrow{}^\theta A$
by a negative half-twist and its inverse by a positive half-twist.
Both half-twists interchange white and grey ribbons.
On \({}^\theta A\) we use the endpoint vectors of the
underlying space of $A$.

\begin{figure}[ht]
    \centering
    \includegraphics{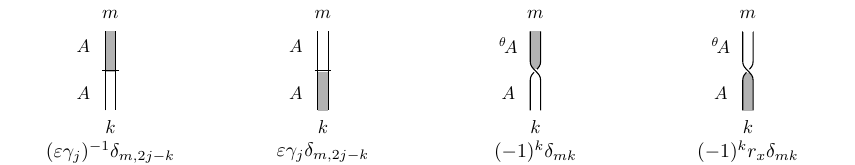}
    \caption{The identity and the negative half-twist
    in opposite endpoint presentations.}
    \label{fig:polarized_shades}
\end{figure}

By~\eqref{eq:ribbon_weyl}, a half-twist preserves the depth,
whereas a transverse line replaces $k$ by $2j-k$.
The corresponding matrix elements are given in
Figure~\ref{fig:polarized_shades}.

The choice of the sign of the half-twist is consistent with
our convention for the twist, since
\[
    w_{{}^\theta A}\circ w_A
    =\vartheta_A^{-1},
    \qquad
    w_A^{-1}=r_x^{-1}w_{{}^\theta A}.
\]

Successive changes of presentation satisfy
\begin{gather*}
    \sum_{m=0}^{2j}
        (U^A_{\tau\sigma})^k_m
        (U^A_{\rho\tau})^m_l
    =(U^A_{\rho\sigma})^k_l.
    \\[3pt]
    \includegraphics{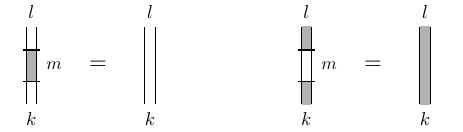}
    \notag
\end{gather*}
Consequently, rewriting all matrix elements in the upper
presentations cancels the internal changes of basis.
Only those at the boundary remain. The half-twists are
preserved under this operation.

At a crossing the shade follows the ribbon.
An evaluation or coevaluation does not require a change of
shade. At a trivalent vertex the shades of the three incident
ribbons determine the endpoint presentations in~\eqref{eq:ribbon_q3j_change_basis} and~\eqref{eq:ribbon_q3j_presentations}.
There is no summation over shades.

For example, consider the projection $\pi_n$ with the second
incoming ribbon grey and the remaining two ribbons white.
For $z_n=xyq^{-2n}$ and $d=2j'-n+k-m$, we obtain
\begin{gather*}
    \left.(\pi_n)^{k,m}_{d}\right|_{(+,-)\to+}
    =\eta\gamma_{j'}
    \left[\begin{matrix}
        x&y&z_n\\
        k&2j'-m&d
    \end{matrix}\right]_q^\pi .
    \\[3pt]
    \includegraphics{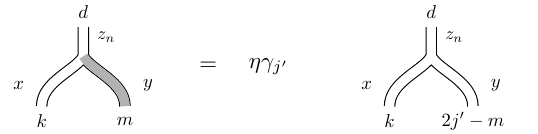}
\end{gather*}

In what follows, whenever the choice of endpoint presentations
is immaterial, we suppress the shades.

\subsubsection{Joining elementary graphs}

Separate the crossings, extrema and coupons by horizontal cuts.
Upper indices record incoming depths and lower indices
outgoing depths. Placing $H$ above $G$ and using the same bases
at the common ends gives
\begin{gather}
    \mathcal F(H\circ G)^{\boldsymbol k}_{\boldsymbol l}
    =\sum_{\boldsymbol m}
       \mathcal F(G)^{\boldsymbol k}_{\boldsymbol m}
       \mathcal F(H)^{\boldsymbol m}_{\boldsymbol l}.
    \label{eq:polarized_join}\\[3pt]
    \includegraphics{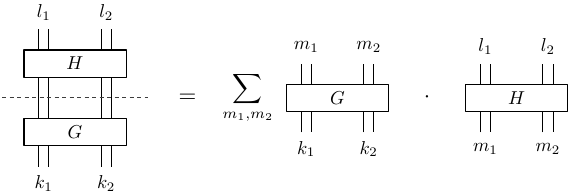}\notag
\end{gather}
For presentations $\sigma,\tau$ at a common end colored by $A$,
the contraction becomes
\[
    \sum_{m,m'}
       \mathcal F(G)^{\boldsymbol k}_{m}
       (U^A_{\tau\sigma})^m_{m'}
       \mathcal F(H)^{m'}_{\boldsymbol l},
\]
where we suppress the other common indices.
We sum over depths and multiplicity indices,
keeping the colors fixed. For juxtaposition,
\[
    \mathcal F(G\otimes H)^{\boldsymbol k,\boldsymbol m}
                         _{\boldsymbol l,\boldsymbol p}
    =\mathcal F(G)^{\boldsymbol k}_{\boldsymbol l}
     \mathcal F(H)^{\boldsymbol m}_{\boldsymbol p}.
\]

For example, the flip identifies \({}^\theta(A\otimes B)\) with
\({}^\theta B\otimes{}^\theta A\). By~\eqref{defw},
\begin{gather*}
    W_{A,B}=\operatorname{flip}\circ w_{A\otimes B}
    =\mathsf c^-_{{}^\theta A,{}^\theta B}
       \circ(w_A\otimes w_B).
    \\[3pt]
    \includegraphics{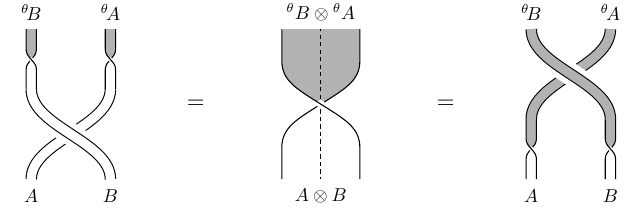}\notag
\end{gather*}

The sums in~\eqref{eq:polarized_join} stabilize in every finite
quotient, where independence of the cuts follows from~\cite{RT1}.
By~\eqref{eq:ribbon_products} the compatible maps determine a continuous morphism.
The functor commutes with specialization and identification of
arguments. For a closed graph $G$ we have
\[
    \mathcal F(G)\in\operatorname{End}_{\mathcal P}(\mathbf 1)
    =\widehat B^{(d)},\qquad
    \mathcal F(G)=\sum_{\boldsymbol j\in J^d}
       \delta_{\boldsymbol j}\,
       \mathcal F_{\boldsymbol j}(G_{\boldsymbol j}),
\]
where $G_{\boldsymbol j}$ is obtained by specializing all colors
and coupons at $\boldsymbol j$ and $\mathcal F_{\boldsymbol j}$
is the finite-dimensional Reshetikhin--Turaev functor.
The sum converges in the $I_N$-topology.

The completion is already necessary for a cup. Indeed, if
$\overleftarrow{\operatorname{coev}}_A(1)$ were a sum of $h$
simple tensors for $A=\mathsf P_\varepsilon(x)$, the triangle
identity at spin $j$ would give $2j+1\leq h$ for every $j\in J$.

\subsection{Relations between elementary graphs}
\label{sec:polarized_relations}
For
$A=\mathsf P_\varepsilon(x)$ and $B=\mathsf P_\eta(y)$ let $j,j'$
be the corresponding spins, $z_n=xyq^{-2n}$ and $s=j+j'-n$.
Each matrix entry is extended by zero off its support.
Products of morphisms are read from right to left.

\begin{proposition}[Triangle identities]
\begin{gather*}
    (1_A\otimes\overleftarrow{\operatorname{ev}}_A)
    (\overleftarrow{\operatorname{coev}}_A\otimes1_A)=1_A,
    \qquad
    (\overleftarrow{\operatorname{ev}}_A\otimes1_{A^\vee})
    (1_{A^\vee}\otimes\overleftarrow{\operatorname{coev}}_A)
    =1_{A^\vee}.
    \\[3pt]
    \includegraphics{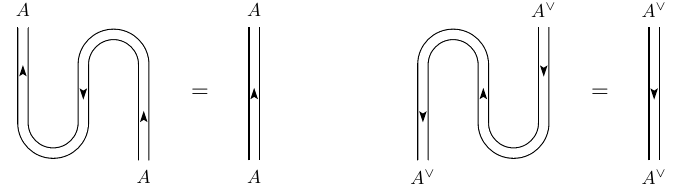}\notag
\end{gather*}
\end{proposition}

\begin{proposition}[Sliding a coupon]
For $f\colon U\longrightarrow V$ we have
\begin{gather}
    \begin{aligned}
        (f\otimes1_{U^\vee})
        \overleftarrow{\operatorname{coev}}_U
        &=(1_V\otimes f^\vee)
        \overleftarrow{\operatorname{coev}}_V,\\
        \overrightarrow{\operatorname{ev}}_V
        (f\otimes1_{V^\vee})
        &=\overrightarrow{\operatorname{ev}}_U
        (1_U\otimes f^\vee).
    \end{aligned}
    \label{eq:polarized_slide}\\[3pt]
    \includegraphics{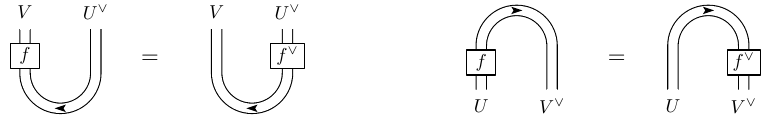}\notag
\end{gather}
\end{proposition}

\begin{proposition}[Orthogonality and completeness]
We have $\pi_\ell\psi_n=\delta_{\ell n}1_{F_n}$,
$\psi_n\pi_n=\Pi_n$ and $\sum_{n\geq0}\Pi_n=1_{A\otimes B}$.
In matrix elements,
\begin{gather}
    \begin{aligned}
        \sum_{k,m}
        \left[\begin{matrix}
            x&y&z_n\\ k&m&d
        \end{matrix}\right]_q^\psi
        \left[\begin{matrix}
            x&y&z_\ell\\ k&m&d'
        \end{matrix}\right]_q^\pi
        &=\delta_{n\ell}\delta_{dd'},\\
        \sum_{n,d}
        \left[\begin{matrix}
            x&y&z_n\\ k&m&d
        \end{matrix}\right]_q^\pi
        \left[\begin{matrix}
            x&y&z_n\\ k'&m'&d
        \end{matrix}\right]_q^\psi
        &=\delta_{kk'}\delta_{mm'}.
    \end{aligned}
    \label{eq:polarized_orthogonality}\\[3pt]
    \includegraphics{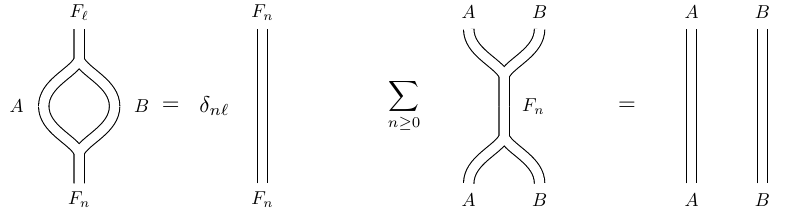}\notag
\end{gather}
For each $i=1,2$ the same relations hold for
$\pi_{i,r},\psi_{i,r}$ with $G_{i,r},Q_{i,r}$ in place of
$F_n,\Pi_n$.
\end{proposition}

\begin{samepage}
\begin{proposition}[The projection and the embedding]
Put $z=z_n$ and
\[
    \kappa_n=(-1)^n
    \frac{C_n(xyq^{1-n})}{C_n(x)C_n(y)}.
\]
Denote by $\pi_{A^\vee F_n}^{B}$ and $\pi_{F_n B^\vee}^{A}$
the projections~\eqref{eq:ribbon_q3j_definition} of indices $2j-n$ and $2j'-n$, respectively,
with the duals identified as in~\eqref{eq:ribbon_dual}. Then
\begin{equation*}
    \begin{aligned}
        (1_A\otimes\pi_{A^\vee F_n}^{B})
        (\overleftarrow{\operatorname{coev}}_A\otimes1_{F_n})
        &=\kappa_n\psi_n\\
        &=(-1)^{2j'}
        (\pi_{F_n B^\vee}^{A}\otimes1_B)
        (1_{F_n}\otimes\overrightarrow{\operatorname{coev}}_B).
    \end{aligned}
\end{equation*}
Equivalently, for $d=k+m-n$,
\begin{gather*}
    \begin{aligned}
        \kappa_n
        \left[\begin{matrix}
            x&y&z\\ k&m&d
        \end{matrix}\right]_q^\psi
        &=(-1)^{2j-k}x^{k+1}q^{-k(k+1)}C_k(x)
        \left[\begin{matrix}
            x&z&y\\ 2j-k&d&m
        \end{matrix}\right]_q^\pi\\
        &=(-1)^m y^m q^{-m(m-1)}C_m(y)
        \left[\begin{matrix}
            z&y&x\\ d&2j'-m&k
        \end{matrix}\right]_q^\pi .
    \end{aligned}\\[3pt]
    \includegraphics{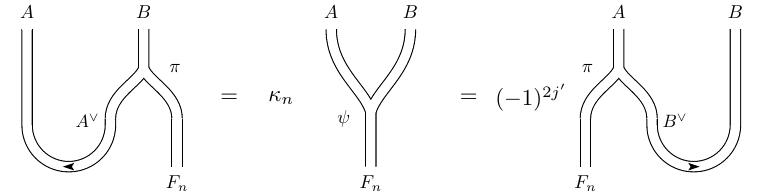}
\end{gather*}
\end{proposition}
\end{samepage}

\begin{proposition}[The circle and the trivial summand]
On $A\otimes A^\vee$ the projector onto the tensor unit is
$Q_{1,0}=Q_{2,0}$. We have
\begin{gather*}
    \overrightarrow{\operatorname{ev}}_A
    \overleftarrow{\operatorname{coev}}_A
    =[1]_{q,x}\,1_{\mathbf 1},
    \qquad
    Q_{1,0}=
    \frac{\overleftarrow{\operatorname{coev}}_A
          \overrightarrow{\operatorname{ev}}_A}{[1]_{q,x}}.
    \\[3pt]
    \includegraphics{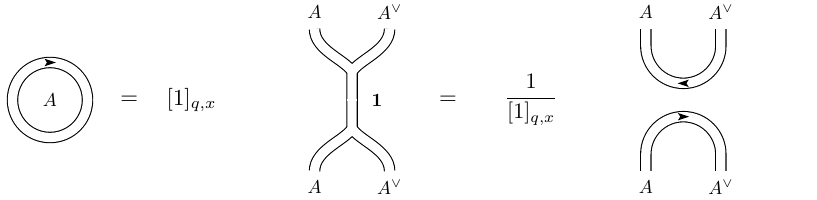}\notag
\end{gather*}
\end{proposition}

\begin{samepage}
\begin{proposition}[Interchanging the two factors]
Indicate the order of the factors by superscripts and put
\[
    \lambda_n=(-1)^n(xy)^{-n}q^{n(n-1)}
    \mathcal K_{0,0}(x,y).
\]
Then
\begin{gather}
    \pi_n^{y,x}\check R^\pm_{x,y}
    =\lambda_n^{\pm1}\pi_n^{x,y},
    \qquad
    \check R^\pm_{x,y}\psi_n^{x,y}
    =\lambda_n^{\pm1}\psi_n^{y,x}.
    \label{eq:polarized_interchange}\\[3pt]
    \includegraphics{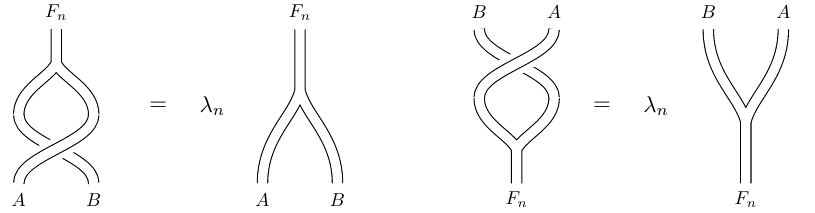}\notag
\end{gather}
\end{proposition}
\end{samepage}

\begin{proposition}[Reversal of depths]
For $z=z_n$ and $\alpha\in\{\pi,\psi\}$ we have
\begin{gather*}
    \left[\begin{matrix}
        x&y&z\\ k&m&d
    \end{matrix}\right]_q^\alpha
    =
    \left[\begin{matrix}
        y&x&z\\ 2j'-m&2j-k&2s-d
    \end{matrix}\right]_q^\alpha .
    \\[3pt]
    \includegraphics{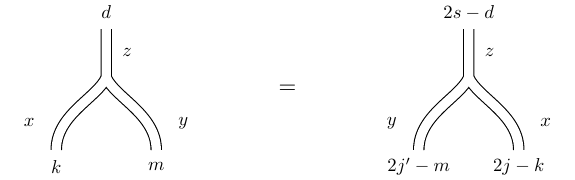}\notag
\end{gather*}
\end{proposition}

\begin{proposition}[The Weyl element and the twist]
On the support of $F_n$ we have
$r_{z_n}^{-1}=\lambda_n^2r_x^{-1}r_y^{-1}$ and
\begin{gather*}
    w_{{}^\theta A}w_A=\vartheta_A^{-1},
    \qquad
    \vartheta_{F_n}\pi_n=
    \pi_n\mathsf c_{B,A}\mathsf c_{A,B}
    (\vartheta_A\otimes\vartheta_B).
    \\[3pt]
    \includegraphics{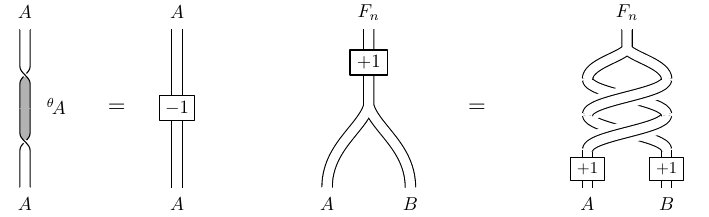}\notag
\end{gather*}
\end{proposition}

\begin{proposition}[Inverse crossings]
\begin{gather*}
    \sum_{u,v}
    (R^\pm_{x,y})^{k,m}_{u,v}
    (R^\mp_{y,x})^{u,v}_{l,p}
    =\delta_{kl}\delta_{mp}.
    \\[3pt]
    \includegraphics{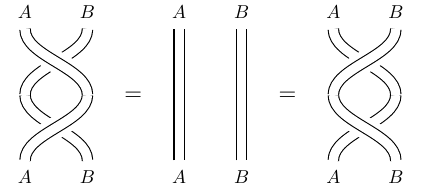}\notag
\end{gather*}
\end{proposition}

\begin{proposition}[The braid relation]
\begin{gather*}
    \begin{aligned}
        &(\mathsf c_{B,C}\otimes1_A)
        (1_B\otimes\mathsf c_{A,C})
        (\mathsf c_{A,B}\otimes1_C)\\
        &\qquad=
        (1_C\otimes\mathsf c_{A,B})
        (\mathsf c_{A,C}\otimes1_B)
        (1_A\otimes\mathsf c_{B,C}).
    \end{aligned}
    \\[3pt]
    \includegraphics{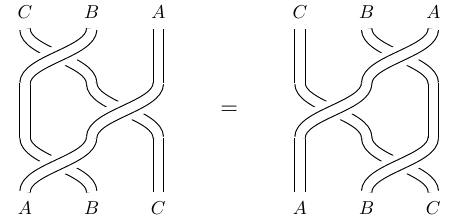}\notag
\end{gather*}
\end{proposition}

\begin{proposition}[A curl]
In the upper presentation,
\begin{gather*}
    \sum_{m=0}^{2j}
    xq^{-2m}(R^\pm_{x,x})^{k,m}_{l,m}
    =r_x^{\mp1}\delta_{kl}.
    \\[3pt]
    \includegraphics{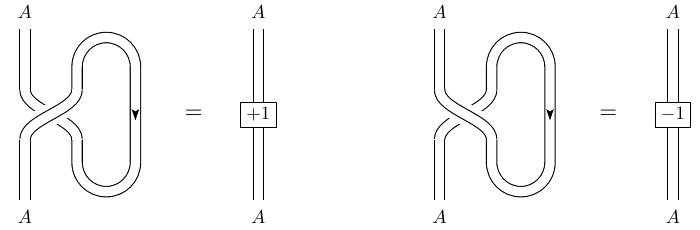}\notag
\end{gather*}
\end{proposition}

\begin{proposition}[Sliding a ribbon past a cap]
With $\mathsf c^\pm_{X,A\otimes B}
=(1_A\otimes\mathsf c^\pm_{X,B})
(\mathsf c^\pm_{X,A}\otimes1_B)$, we have
\begin{gather*}
    (\overleftarrow{\operatorname{ev}}_A\otimes1_X)
    \mathsf c^\pm_{X,A^\vee\otimes A}
    =1_X\otimes\overleftarrow{\operatorname{ev}}_A.
    \\[3pt]
    \includegraphics{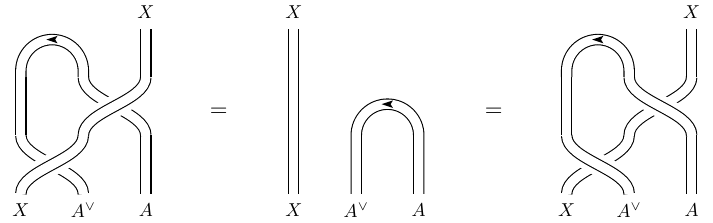}\notag
\end{gather*}
\end{proposition}

\begin{proposition}[Sliding a ribbon past a trivalent vertex]
\begin{gather*}
    \begin{aligned}
        (\pi_n\otimes1_X)\mathsf c^\pm_{X,A\otimes B}
        &=\mathsf c^\pm_{X,F_n}(1_X\otimes\pi_n),\\
        \mathsf c^\pm_{X,A\otimes B}(1_X\otimes\psi_n)
        &=(\psi_n\otimes1_X)\mathsf c^\pm_{X,F_n}.
    \end{aligned}
    \\[3pt]
    \includegraphics{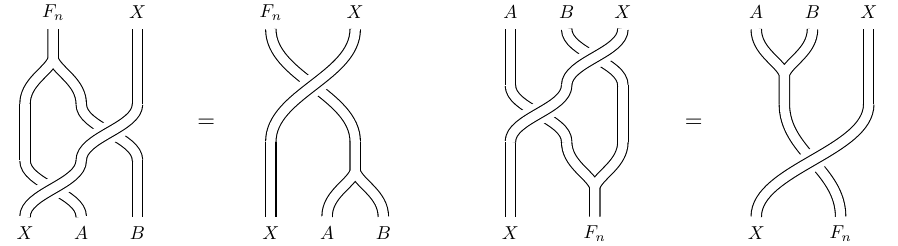}\notag
\end{gather*}
\end{proposition}

\begin{proposition}[Changing the intermediate ribbon]
At fixed spins let $A,B,C$ be simple and let $Y$ be a simple
summand of $A\otimes B\otimes C$. For an admissible intermediate
summand $E$ of $A\otimes B$, write $\pi_{AB}^E,\psi_E^{AB}$
for its projection and embedding. Define $U_{FE}$ by
\[
    U_{FE}1_Y=
    \pi_{AF}^Y(1_A\otimes\pi_{BC}^F)
    (\psi_E^{AB}\otimes1_C)\psi_Y^{EC}.
\]
Then, summing over the admissible intermediate summands $F$,
\begin{gather*}
    (\psi_E^{AB}\otimes1_C)\psi_Y^{EC}
    =\sum_F U_{FE}
    (1_A\otimes\psi_F^{BC})\psi_Y^{AF}.
    \\[3pt]
    \includegraphics{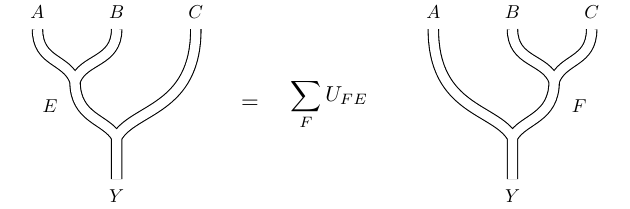}\notag
\end{gather*}
\end{proposition}

The proofs of these identities parallel those for finite-dimensional
representations and highest weight Verma modules in~\cite{KR,Sol}.
Let us illustrate the role of the $I_N$-topology by verifying the
following identity:
\[
    \includegraphics[width=.96\linewidth]
    {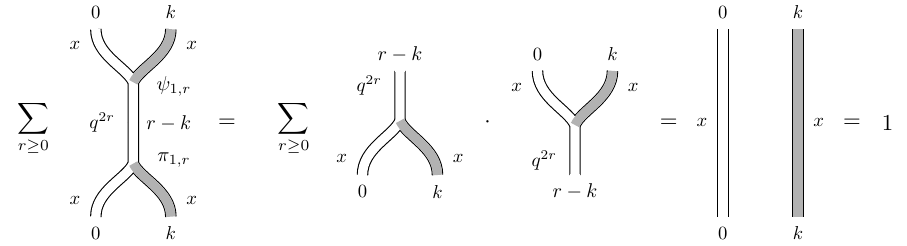}
\]
Let us compute the diagonal matrix element $S_k$ of
$\sum_{r\geq0}\psi_{1,r}\pi_{1,r}$ corresponding to
the vector $u_0^+(x)\otimes u_k^-(x)$.
To this end, consider first the corresponding matrix
element $S_{k,N}$ of the partial sum
$\sum_{r=0}^{N-1}\psi_{1,r}\pi_{1,r}$.

Observe that $u_k^-(x)$ is supported on $p_k^x$,
where $C_k(x)$ is invertible.
At spin $j$, substituting $n=2j-r$ gives the intermediate
argument $q^{2r}$ and depth $r-k$, so that only terms
with $k\leq r\leq 2j$ contribute.

Put $S_{-1,N}=0$ and
\[
    B_{k,r}=
    \frac{(x^2;q^{-2})_r}{(x^2q^2;q^2)_r}
    \frac{(qx)^k C_k(q^r)C_k(q^{r+k-1})}{C_k(x)}.
\]
The factors $\eta\gamma_j$ and $(\eta\gamma_j)^{-1}$
from the grey ribbon cancel.
Substituting the formulae for the $q3j$-symbols, we obtain
\[
\begin{aligned}
    S_{k,N}
    &=\sum_{r=0}^{N-1}
    \left[\begin{matrix}
        x&x&q^{2r}\\0&2j-k&r-k
    \end{matrix}\right]_q^\pi
    \left[\begin{matrix}
        x&x&q^{2r}\\0&2j-k&r-k
    \end{matrix}\right]_q^\psi\\
    &=\sum_{r=0}^{N-1}
    \frac{x^{k+2}(q^{-2r}-q^{2r+2})(x^2;q^{-2})_r}
         {(x^2q^2;q^2)_{r+1}}
    \frac{C_k(q^r)C_k(q^{r+k})}{C_k(x)}\\
    &=S_{k-1,N}+\sum_{r=0}^{N-1}
    (B_{k,r}-B_{k,r+1})\\
    &=S_{k-1,N}+\delta_{k0}-B_{k,N}
    =1-\sum_{h=0}^k B_{h,N}.
\end{aligned}
\]
Observe that all the remainders $B_{h,N}$ contain the factor
\[
    (x^2;q^{-2})_N
    =(-x^2)^N q^{-N(N-1)}(x^{-2};q^2)_N\in I_N^x.
\]
Since the denominators are invertible on $p_k^x$,
we have $S_{k,N}\equiv 1\pmod{I_N^x}$ on this support.
Consequently, in the $I_N$-topology,
\[
    S_k=\lim_{N\to\infty}S_{k,N}=S_0
    =1-\lim_{N\to\infty}
    \frac{(x^2;q^{-2})_N}{(x^2q^2;q^2)_N}=1.
\]
This proves the identity.

\subsection{The functional on ribbon graphs}
\label{sec:polarized_functional}

For a closed colored ribbon graph $\Gamma$ put
\begin{equation*}
    Z_{\mc{P}}(\Gamma)=\mathcal F(\Gamma)(1)
    =\sum_{\boldsymbol k}\prod_v
    \mathcal F(\Gamma_v)^{\boldsymbol k_v}_{\boldsymbol k'_v}
    \in\widehat B^{(d)},
\end{equation*}
where $\Gamma_v$ are the elementary graphs and
$\boldsymbol k_v,\boldsymbol k'_v$ their incoming and outgoing depths. The sum converges in the
$I_N$-topology.

The pictures carry the blackboard framing. For a link $L$ we write
$Z_{\mc{P}}(L)$ for its value in framing zero. By~\eqref{eq:ribbon_weyl} we multiply the value
of the diagram by $\prod_i r_{x_i}^{w_i}$, where $w_i$ is the
signed number of self-crossings of the $i$-th component.

\subsubsection{Closure}

For $T\in\operatorname{End}_{\mathcal P}(U)$ the two closures
give the quantum trace
\begin{equation*}
\begin{aligned}
    \operatorname{tr}_q(T)
    &=\overrightarrow{\operatorname{ev}}_U
    (T\otimes 1_{U^\vee})
    \overleftarrow{\operatorname{coev}}_U(1)
    =\operatorname{Tr}_U(KT)\\
    &=\overleftarrow{\operatorname{ev}}_U
    (1_{U^\vee}\otimes T)
    \overrightarrow{\operatorname{coev}}_U(1)
    =\operatorname{Tr}_U(K^{-1}T).
\end{aligned}
\end{equation*}
\[
    \includegraphics[width=.40\linewidth]
    {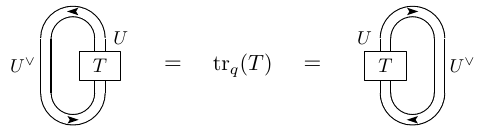}
\]
Indeed, at each tuple of spins $K$ and $K^{-1}$ have the same
trace on every simple summand.

Let $A=\mathsf P_\varepsilon(x)$ and $B=\mathsf P_\eta(y)$.
For $T\in\operatorname{End}(A\otimes B)$, closing the second
ribbon on the right gives, in the upper presentation,
\[
    (\operatorname{tr}_q^B T)^k_l
    =\sum_{m\geq0}yq^{-2m}T^{k,m}_{l,m}.
\]
Cutting a ribbon colored by $A$ in $\Gamma$ gives a tangle
$\Gamma_A$ whose image is scalar at each tuple of spins by
Schur's lemma. Hence
$Z_{\mc{P}}(\Gamma)=[1]_{q,x}\mathcal F(\Gamma_A)^0_0$.

\subsubsection{Two unknots}

Insert $1_{A\otimes B}=\sum_{n\geq0}\psi_n\pi_n$ and
slide the vertices along the cup and the cap by~\eqref{eq:polarized_slide}.
\[
    \includegraphics[width=.96\linewidth]
    {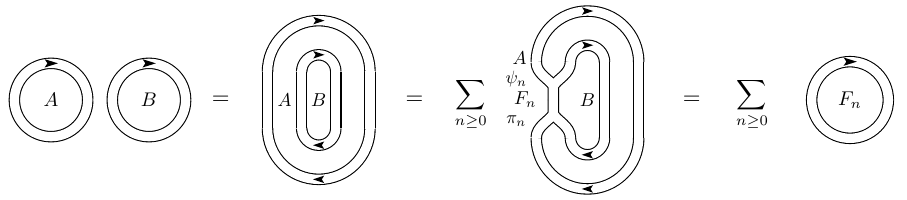}
\]
Putting $z_n=xyq^{-2n}$, we obtain
\begin{equation*}
\begin{aligned}
    Z_{\mc{P}}(\bigcirc_A\sqcup\bigcirc_B)
    &=\operatorname{tr}_q(1_{A\otimes B})
    =\sum_{n\geq0}\operatorname{tr}_q(\psi_n\pi_n)\\
    &=\sum_{n,k,m,d\geq0}xyq^{-2(k+m)}
    \left[\begin{matrix}
        x&y&z_n\\k&m&d
    \end{matrix}\right]_q^\pi
    \left[\begin{matrix}
        x&y&z_n\\k&m&d
    \end{matrix}\right]_q^\psi\\
    &=\sum_{n\geq0}\operatorname{tr}_q(\pi_n\psi_n)
    =\sum_{n\geq0}p_n^xp_n^y[1]_{q,z_n}
    =[1]_{q,x}[1]_{q,y}.
\end{aligned}
\end{equation*}
On each nonzero term $xyq^{-2(k+m)}=z_nq^{-2d}$,
so the sum over $k,m$ reduces by orthogonality.
Evaluating the two circles separately gives the last equality.

Thus, we have shown that
\[
    \dim_q(\mathsf P_\varepsilon(x) \otimes \mathsf P_\eta(y))=\sum_{n\geq0}\dim_q F_n
    =\dim_q \mathsf P_\varepsilon(x)\,\dim_q \mathsf P_\eta(y).
\]

\subsubsection{The Hopf link}

Let $H$ be the Hopf link of linking number $+1$.
Cut the component colored by $A$ and take depth zero
at both ends.
\[
    \includegraphics[width=.96\linewidth]
    {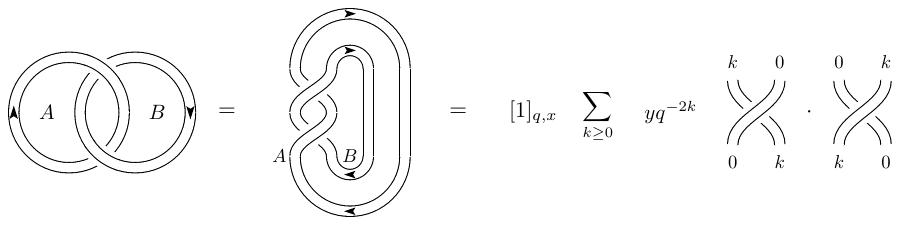}
\]
In~\eqref{eq:ribbon_crossing_entries} the incoming depth zero forces $n=0$ at the first
crossing and the outgoing depth zero forces $n=0$ at the
second. Hence
\begin{equation}\label{eq:polarized_hopf}
\begin{aligned}
    Z_{\mc{P}}(H)
    &=[1]_{q,x}\sum_{k\geq0}yq^{-2k}
      (R^+_{x,y})^{0,k}_{k,0}
      (R^+_{y,x})^{k,0}_{0,k}\\
    &=[1]_{q,x}\,y\,\mathcal K_{0,0}(x,y)^2
      \sum_{k\geq0}p_k^y(qx)^{-2k}\\
    &=\frac{qxy\,\mathcal K_{0,0}(x,y)^2
       -(qxy)^{-1}\mathcal K_{0,0}(x,y)^{-2}}
       {q-q^{-1}}.
\end{aligned}
\end{equation}

\subsubsection{The right-handed trefoil}

Color the trefoil by $A$. The three crossings are positive,
so the correction for the framing is $r_x^3$.
\[
    \includegraphics[width=.97\linewidth]
    {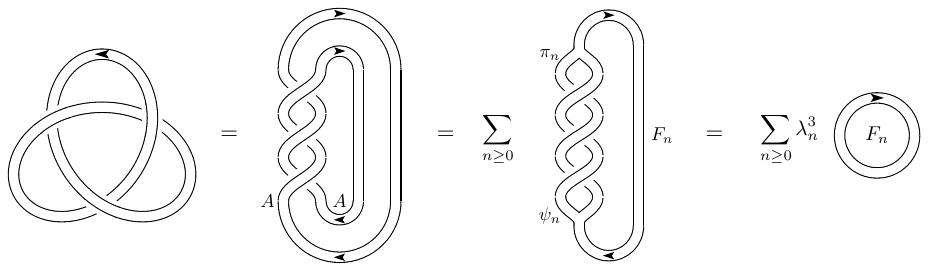}
\]
Write $R^\pm=R^\pm_{x,x}$ for the matrix elements.
By~\eqref{eq:polarized_orthogonality} and~\eqref{eq:polarized_interchange}, with $y=x$, we obtain
\begin{equation}\label{eq:polarized_trefoil}
\begin{aligned}
    Z_{\mc{P}}(3_1)
    &=r_x^3\operatorname{tr}_q
    \bigl((\check R^+_{x,x})^3\bigr)\\
    &=r_x^3\sum_{a,b,c,d,e,f\geq0}
      x^2q^{-2(a+b)}
      (R^+)^{a,b}_{c,d}
      (R^+)^{c,d}_{e,f}
      (R^+)^{e,f}_{a,b}\\
    &=r_x^3\sum_{n\geq0}p_n^x
      \lambda_n^3[1]_{q,x^2q^{-2n}}\\
    &=\sum_{n\geq0}p_n^x(-1)^n
      x^{-6n-3}q^{3n(n-1)}[1]_{q,x^2q^{-2n}}.
\end{aligned}
\end{equation}
Here we used $r_x\mathcal K_{0,0}(x,x)=x^{-1}$.

Let us rewrite~\eqref{eq:polarized_trefoil}
without the idempotents $p_n^x$.
Denote $Z_m=\left.Z_{\mc{P}}(3_1)\right|_{x=q^m}$.
Separating the zeroth summand and shifting the summation
index, we obtain
\[
    Z_m+q^{-6m-3}Z_{m-1}=q^{-3m}[2m+1]_q,
    \qquad m\geq1,\qquad Z_0=1.
\]

Put
\[
    P_n(x)=(x^2;q^{-2})_n(x^{-2}q^{-2};q^{-2})_n,
    \qquad
    a_n(x)=q^{-3n}[n+1]_{q,x}P_n(x).
\]
Observe that
\[
\begin{aligned}
    a_n(x)+q^{-3}x^{-6}a_n(xq^{-1})
    &=q^{-3n}\bigl([n+1]_{q,x}
    +q^{-3}x^{-6}[-n]_{q,x}\bigr)P_n(x)\\
    &=x^{-3}[1]_{q,x^2}
    \bigl(P_n(x)-P_{n+1}(x)\bigr).
\end{aligned}
\]
Since $P_0(x)=1$ and $P_n(x)\to0$ in the
$I_N$-topology, summing over $n\geq0$ gives the
same recurrence with the same initial condition.
Consequently,
\begin{equation*}
\begin{aligned}
    Z_{\mc{P}}(3_1)
    &=\sum_{n\geq0}q^{-3n}[n+1]_{q,x}
    (x^2;q^{-2})_n(x^{-2}q^{-2};q^{-2})_n\\
    &=[1]_{q,x}\sum_{n\geq0}
    (-1)^n q^{-n(n+3)}(q-q^{-1})^{2n}
    \prod_{\ell=1}^{n}
    [1-\ell]_{q,x}[1+\ell]_{q,x}.
\end{aligned}
\end{equation*}

\subsubsection{The figure-eight knot}

Color the figure-eight knot by $A$. In the middle diagram
$\sigma_a$ denotes the positive braid generator on intervals
$a,a+1$, numbered from the left. From bottom to top the
crossings are $\sigma_2,\sigma_2,\sigma_1^{-1},\sigma_2$.
The first three involve oppositely oriented intervals.
Thus the oriented signs are $-,-,+,+$ and the writhe is zero.
\[
    \includegraphics[width=.99\linewidth]
    {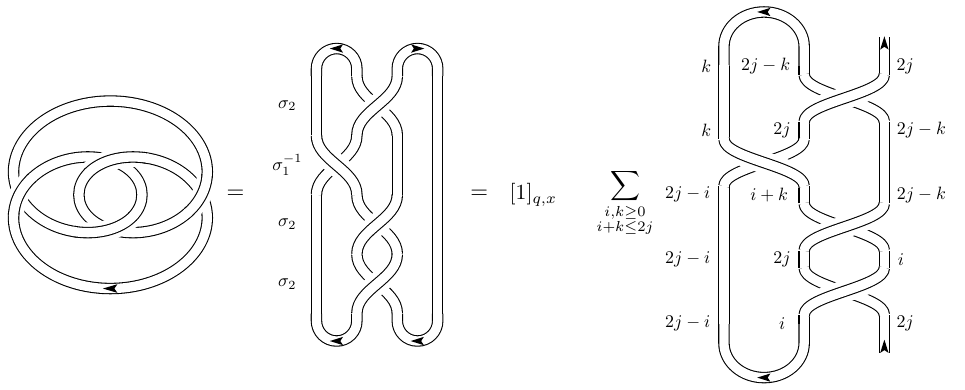}
\]

By Schur's lemma, we may cut the rightmost ribbon and
compute the diagonal matrix element corresponding to
$u_0^-(x)$. Passing to the upper presentation by~\eqref{eq:ribbon_bases},
the factors $\varepsilon\gamma_j$ and
$(\varepsilon\gamma_j)^{-1}$ cancel.
Since $Fu_0^-(x)=0$, the first crossing index is zero.
The remaining crossing indices are necessarily $k,i,0$,
respectively, as indicated in the diagram.

The crossing entries are independent of the Weyl signs.
By~\eqref{eq:ribbon_pairing} the cup and cap contribute $b_k/b_i$, where
$b_i=(-1)^i x^{-i}q^{i(i-1)}/C_i(x)$.
Put $h=i+k$. The four Cartan factors multiply to
$q^{2h(i-k)}$. Substituting~\eqref{eq:ribbon_crossing_entries} and~\eqref{eq:ribbon_R_presentations}, we obtain
\begin{equation*}
\begin{aligned}
    \frac{Z_{\mc{P}}(4_1)}{[1]_{q,x}}
    &=\sum_{\substack{i,k\geq0\\i+k\leq 2j}}
      \frac{b_k}{b_i}
      (R^+)^{i,2j}_{2j,i}
      (R^+)^{2j,i}_{i+k,2j-k}
      (R^-)^{2j-i,i+k}_{k,2j}
      (R^+)^{2j,2j-k}_{2j-k,2j}\\
    &=\sum_{h=0}^{2j}(q-q^{-1})^h
      \prod_{\ell=0}^{h-1}[-\ell]_{q,x}
      \sum_{k=0}^h(-1)^k
      \begin{bmatrix}h\\k\end{bmatrix}_q
      \bigl(xq^{(h+3)/2}\bigr)^{h-2k}.
\end{aligned}
\end{equation*}
By the symmetric $q$-binomial theorem the inner sum equals
\[
    \prod_{\ell=1}^h
    \bigl(xq^{1+\ell}-x^{-1}q^{-1-\ell}\bigr)
    =(q-q^{-1})^h\prod_{\ell=1}^h[1+\ell]_{q,x}.
\]
Consequently,
\begin{equation}\label{eq:polarized_figeight}
\begin{aligned}
    Z_{\mc{P}}(4_1)
    &=[1]_{q,x}\sum_{h\geq0}(q-q^{-1})^{2h}
    \prod_{\ell=1}^h[1-\ell]_{q,x}[1+\ell]_{q,x}\\
    &=[1]_{q,x}\sum_{h\geq0}\prod_{\ell=1}^h
    \bigl((qx)^2+(qx)^{-2}-q^{2\ell}-q^{-2\ell}\bigr).
\end{aligned}
\end{equation}
Observe that
\[
    \prod_{\ell=1}^{h}[1-\ell]_{q,x}
    =\frac{x^h q^{-\binom{h}{2}}}{(q-q^{-1})^h}
    (x^{-2};q^2)_h\in I_h^x.
\]
Thus the series converges in the $I_N$-topology.

\subsection{Properties of $Z_{\mathcal P}$}
\label{sec:pol_reconstruction}
We describe how the finite specialization $\operatorname{ev}_{\boldsymbol j}$ determine $Z_{\mathcal P}$.
For knots of framing zero we relate this functional to the
Melvin--Morton--Rozansky expansion. The proofs are given in
Appendix~\ref{app:pol_proofs}. In Appendix~\ref{app:GM} we
compare the results for the trefoil and the figure-eight knot
with the Gukov--Manolescu series.

\subsubsection{Finite specialization $\operatorname{ev}_{\boldsymbol j}$}

Let $L$ be a framed link with $d$ components colored by
$\mathsf P_{\varepsilon_i}(x_i)$ with independent arguments.
We use the unreduced functional with the prescribed framings.
Fix $q\in\mathbb C^\times$ generic and put $Q=q^2$.
Consider specialization $\operatorname{ev}_{\boldsymbol j}$, $\operatorname{ev}_{\boldsymbol j}(x_i)=q^{2j_i}$, as in Theorem~\ref{pspec}.

\begin{proposition}\label{prop:pol_finite}
For $\boldsymbol j=(j_1,\ldots,j_d)$ we have
\[
    \operatorname{ev}_{\boldsymbol j}
    \bigl(Z_{\mathcal P}(L)\bigr)=\left.Z_{\mathcal P}(L)\right|_{x_i=q^{2j_i}}
    =\operatorname{RT}_{U_q(\mathfrak{sl}_2)}
    (L\mid V_{j_1},\ldots,V_{j_d}).
\]
The functional is independent of the Weyl signs and has
a unique Newton expansion in $\widehat B^{(d)}$,
\begin{equation}\label{eq:pol_newton}
    Z_{\mathcal P}(L)=
    \sum_{k_1,\ldots,k_d\geq0}c_{k_1,\ldots,k_d}
    \prod_{i=1}^d\prod_{r=0}^{k_i-1}(x_i-q^r).
\end{equation}
For each $i$, infinitely many coefficients with $k_j=0$
for all $j\ne i$ are nonzero.
\end{proposition}

\subsubsection{The rational Melvin--Morton--Rozansky expansion}

In the remainder of this subsection we regard $q$ as an
indeterminate. For a knot $K$ of framing zero put $U=qx$,
$X=U^2$ and
\[
        J_{K,N}(Q)
        =\frac{\left.Z_{\mathcal P}(K)\right|_{x=q^{N-1}}}
               {[N]_q},\qquad Y_N
        :=(q-q^{-1})\left.Z_{\mathcal P}(K)\right|_{x=q^{N-1}}.
\]
Thus $J_{\bigcirc,N}=1$. Normalize the Alexander polynomial by
$\Delta_K(X^{-1})=\Delta_K(X)$ and $\Delta_K(1)=1$.

The leading term of the expansion below is given by
the Melvin--Morton--Rozansky theorem~\cite{BNG96}
and the form of the higher terms by Rozansky's
rationality theorem~\cite{Roz98}.

\begin{proposition}\label{prop:pol_mmr}
There is a unique series
$J_K^{\mathrm{MMR}}\in\mathbb Q(X)[[\hbar]]$,
regular coefficientwise at $X=1$, such that
\begin{equation}\label{eq:pol_interpolation}
    J_K^{\mathrm{MMR}}(e^{N\hbar},\hbar)
    =J_{K,N}(e^\hbar),\qquad N\geq1.
\end{equation}
It has the form
\begin{equation}\label{eq:pol_mmr}
    J_K^{\mathrm{MMR}}(X,\hbar)
    =\sum_{j\geq0}
    \frac{P_{K,j}(X)}{\Delta_K(X)^{2j+1}}\hbar^j,
    \qquad P_{K,0}=1,
\end{equation}
where $P_{K,j}\in\mathbb Q[X^{\pm1}]$ are invariant under
$X\mapsto X^{-1}$.

The series $J_K^{\mathrm{MMR}}$ and the functional
$Z_{\mathcal P}(K)$ determine one another.
\end{proposition}

Put
\[
    Y_K(U,\hbar)
    =(U-U^{-1})J_K^{\mathrm{MMR}}(U^2,\hbar).
\]
It follows from~\eqref{eq:pol_interpolation}--\eqref{eq:pol_mmr}
that
\[
    Y_K(e^{N\hbar/2},\hbar)
    =\left.Y_N\right|_{q=e^{\hbar/2}},
    \qquad
    Y_K(U^{-1},\hbar)=-Y_K(U,\hbar).
\]

\subsubsection{Laurent expansions at zero and infinity}

Denote by $\iota_0$ and $\iota_\infty$ the Laurent expansions
at $U=0$ and $U=\infty$, respectively, applied coefficientwise
in $\hbar$. We regard their sum as a two-sided array of
coefficients of $U^m$, $m\in\mathbb Z$.

We call $\widetilde Y_K\in\mathbb Z[Q^{\pm1}]((U))$ a lift
of $\iota_0Y_K$ if
\begin{equation}\label{eq:pol_lift}
    \widetilde Y_K(U,e^\hbar)
    =(\iota_0Y_K)(U,\hbar)
\end{equation}
coefficientwise in $U$. In particular, a lift requires a
common lower bound on the powers of $U$ occurring in all
coefficients of $\hbar$ in $\iota_0Y_K$.

\begin{theorem}\label{thm:pol_reconstruction}
The functional $Z_{\mathcal P}(K)$ and
$\frac12(\iota_0+\iota_\infty)Y_K$ determine one another.
If a lift exists, it is unique, and $Z_{\mathcal P}(K)$
and the two-sided series
\[
    \frac{\widetilde Y_K(U,Q)-\widetilde Y_K(U^{-1},Q)}{2}
\]
also determine one another.
\end{theorem}

\subsubsection{Equality of annihilator ideals}
Since $U=q^N$, the shift $N\mapsto N+1$ corresponds to
the substitution $U\mapsto qU$. Thus every $q$-difference
equation satisfied by $Y_K(U,\hbar)$ gives rise to a
recurrence relation for the sequence $(Y_N)_{N\geq1}$.
It is natural to ask whether the converse holds and
whether these relations are preserved upon passing
to the corresponding $q$-series. To this end, we consider
the left ideals of $q$-difference operators annihilating
the respective invariants.

Let $M,L$ act on sequences and on series by
\[
    \begin{aligned}
        (MY)_N&=q^NY_N, & (LY)_N&=Y_{N+1},\\
        (Mf)(U)&=Uf(U), & (Lf)(U)&=f(qU).
    \end{aligned}
\]
On series in $\hbar$ we put $q=e^{\hbar/2}$.
On two-sided arrays these formulae are understood
coefficientwise.

\begin{proposition}\label{prop:pol_ann}
For every finite sum $P=\sum_{s\in\mathbb Z}p_s(M,q)L^s$,
$p_s\in\mathbb Q[M^{\pm1},q^{\pm1}]$, we have
\[
    \begin{aligned}
        (PY)_N=0\ \text{for all sufficiently large }N
        &\quad\Longleftrightarrow\quad P Y_K=0\\
        &\quad\Longleftrightarrow\quad P(\iota_0Y_K)=0\\
        &\quad\Longleftrightarrow\quad
        P\left(\frac{\iota_0+\iota_\infty}{2}Y_K\right)=0.
    \end{aligned}
\]
If a lift exists, these conditions are also equivalent to
\[
    P\widetilde Y_K=0
    \quad\Longleftrightarrow\quad
    P\left(\frac{\widetilde Y_K(U,Q)
                  -\widetilde Y_K(U^{-1},Q)}{2}\right)=0.
\]
\end{proposition}
Garoufalidis~\cite[Section~3.1]{Gar08} observed that the
evaluation map on rational expansions is injective and
intertwines the shifts. In the first equivalence above,
it suffices to evaluate at all sufficiently large colors.
For related results in other completions,
see~\cite[Theorem~71]{Willetts}
and~\cite[Corollary~1.9]{GW26}.

The significance of this proposition becomes
apparent in the comparison of $Z_{\mc{P}}$ with the Gukov--Manolescu series.
Indeed, the termwise specialization $U=q^N$ of the latter
need not be defined, as illustrated below by the figure-eight
knot. Nevertheless, whenever the Gukov--Manolescu series
coincides with the antisymmetrization of the lift
$\widetilde Y_K(U,Q)$, all its $q$-difference equations
can be obtained directly from the recurrence relations
satisfied by the finite-spin evaluations of
$(q-q^{-1})Z_{\mathcal P}(K)$.

\subsubsection{Relation to the Gukov--Manolescu series}

We identify the variables of~\cite{GM} with $X,Q$,
respectively, and use the numbering of the arXiv version.
For the right-handed trefoil let $F_{3_1}$ be the series
of~\cite[(122)--(123)]{GM}. For the figure-eight knot let
$F_{4_1}$ be the series determined by the initial values,
recurrence and antisymmetrization of
\cite[p.~71, (173)--(174)]{GM}.

\begin{proposition}\label{prop:pol_GM}
For $K=3_1,4_1$ the lift~\eqref{eq:pol_lift} exists and
\begin{equation}\label{eq:pol_GM}
    \begin{aligned}
        F_K(U^2,Q)
        &=\frac{\widetilde Y_K(U,Q)
                 -\widetilde Y_K(U^{-1},Q)}{2},\\
        F_K(U^2,e^\hbar)
        &=\frac12(\iota_0+\iota_\infty)
        \left((U-U^{-1})J_K^{\mathrm{MMR}}(U^2,\hbar)\right).
    \end{aligned}
\end{equation}
Consequently, $F_K$ and $Z_{\mathcal P}(K)$ determine one
another. The annihilator of $F_K(U^2,Q)$ coincides with
the eventual annihilator of $(Y_N)_{N\geq1}$ in the sense
of Proposition~\ref{prop:pol_ann}.
\end{proposition}

The equalities in~\eqref{eq:pol_GM} are coefficientwise in $U$.
For the trefoil, substituting $U=q^N$ in the first equality
gives $Y_N$ in $\mathbb Q((q))$. For the figure-eight knot
this termwise substitution diverges for every $N\geq1$. Appendix~\ref{app:mmr_obstruction} shows that even for a
knot with trivial Alexander polynomial the powers of $U$
in $\iota_0Y_K$ need not have a common lower bound.

Observe that the second equality in~\eqref{eq:pol_GM}
alone suffices to establish a more general correspondence.

\begin{theorem}\label{thm:polarized_GM_general}
Let $K$ be a knot of framing zero admitting a series
\[
    F_K(U^2,Q)=\frac12\sum_{m>0}
    f_{K,m}(Q)(U^m-U^{-m})
\]
whose asymptotic expansion is given, coefficientwise in $U$, by
\[
    F_K(U^2,e^\hbar)
    \sim\frac12(\iota_0+\iota_\infty)
    \bigl((U-U^{-1})J_K^{\mathrm{MMR}}(U^2,\hbar)\bigr),
    \qquad \hbar\to0^-.
\]
Then $F_K$ determines $Z_{\mathcal P}(K)$.

If, moreover, the asymptotic expansion at $Q=1$ is
injective on a common class containing the coefficients
$f_{K,m}$, then $F_K$ and $Z_{\mathcal P}(K)$ determine
one another. In particular, for any two knots $K,K'$
satisfying these assumptions,
\[
    Z_{\mathcal P}(K)=Z_{\mathcal P}(K')
    \quad\Longleftrightarrow\quad
    F_K=F_{K'}.
\]
\end{theorem}

Extending the above reconstruction procedure to links
requires accounting for the linking matrix. Indeed,
already for the Hopf link the linking factors
$q^{\pm MN}$ appearing in~\eqref{eq:polarized_hopf}
obstruct the existence of a rational MMR expansion
of the above form. We discuss this obstruction in
Appendix~\ref{app:GM}, Proposition~\ref{prop:pol_hopf}.

\section{Invariants of \texorpdfstring{$3$}{3}-manifolds associated with polarized modules}
\label{sec:polarized_manifolds}

\subsection{Definition of the invariant}
\label{sec:polarized_surgery}

Let $M$ be a closed connected oriented $3$-manifold and let
$L\subset M$ be a framed oriented link. Present $M$ by integral
surgery on a framed link $K=K_1\sqcup\ldots\sqcup K_m$ in $S^3$.
Choose an orientation of each component of $K$ and denote by
$L$ also a representative of the given link in $S^3\setminus K$.

In order to promote the functional $Z_{\mc{P}}$ of
Section~\ref{sec:polarized_functional} to an invariant of $(M,L)$,
we need a Kirby color for the components of $K$ and a normalization
of the resulting functional, i.e. see~\cite[Chapter~II, Sections~2 and~3]{Turaev}.
The former should allow us to slide any other component of
$K\sqcup L$ over a component of $K$. The latter should compensate
for the addition or deletion of a split unknot of framing $\pm1$.
These are the second and the first Kirby moves, respectively.

Color the components of $L$ and $K$ by polarized modules with
arguments $x_1,\ldots,x_d$ and $y_1,\ldots,y_m$, respectively.
We shall integrate over the arguments $y_1,\ldots,y_m$, leaving
$x_1,\ldots,x_d$ free. Throughout this section we use the
unreduced functional with the prescribed framings. By
Proposition~\ref{prop:pol_finite} we may omit the Weyl signs.

\subsubsection{Regular functions of polarized arguments}

In order to specialize $q$ at roots of unity later on, we regard
$q^{1/4}$ as an indeterminate. Put
\[
    \mc{A}=\mbb{C}[q^{\pm1/4},(q-q^{-1})^{-1}],
    \qquad
    \mc{R}_d=\prod_{\boldsymbol j\in J^d}\mc{A},
    \qquad
    \mc{R}_0=\mc{A}.
\]
As in Section~\ref{subsec:polarized-completion}, a function $f(x)$ of a polarized argument $x$ is
determined by the family of its values
\[
    \operatorname{ev}_j(f)=f(q^{2j}),\qquad j\in J.
\]
We call $f(x)$ regular if $f(q^{2j})\in\mc{A}$ for
every $j\in J$.

Observe that $Z_{\mc{P}}(K\sqcup L)\in\mc{R}_{d+m}$.
Indeed, present $K\sqcup L$ as a braid closure and use presentations in the upper basis vectors $(+,+)$. In
\eqref{eq:ribbon_crossing_entries} and \eqref{eq:ribbon_R_presentations}
one of the two products divided by $[n]_q!$ is a quantum binomial
coefficient. All coefficients of the crossings, the quantum trace
and the twist belong to $\mc{A}$. Since $\operatorname{ev}_j(p_k^x)=0$ for $k>2j$, all sums are finite.

\subsubsection{The Kirby color}

Recall that by Section~\ref{sec:ribbon_duality}
and~\eqref{eq:ribbon_weyl} the quantum dimension and the
positive twist of $\msf{P}_\eps(y)$ are given by
$[1]_{q,y}$ and $r_y^{-1}$, respectively. At spin $j$ we have
\[
    \operatorname{ev}_j([1]_{q,y})=[2j+1]_q,\qquad
    \operatorname{ev}_j(r_y^{-1})=q^{2j(j+1)}.
\]

Let $q=e^{\pi\mathrm{i}/\ell}$, $\ell\geq3$, with
$q^{1/4}=e^{\pi\mathrm{i}/(4\ell)}$. In the $SU(2)$ theory
of level $\ell-2$ the Kirby color is given by
\[
    \Omega_\ell=\sum_{j\in J_{\ell-1}}[2j+1]_q V_j,
    \qquad
    V_{\frac12}\otimes\Omega_\ell=[2]_q\Omega_\ell
\]
in the fusion algebra, where $J_N=\{j\in J:2j<N\}$
as in~\eqref{idealstop}.

Let us require the same identity for a formal linear combination
$\Omega=\sum_{j\in J}c_jV_j$ at generic $q$. Specializing
\eqref{eq:polarized-completed-decomposition} at spins
$\frac12$ and $j$ and forgetting the Weyl signs, we get
\begin{equation}\label{eq:surgery_fusion}
    V_{\frac12}\otimes V_j
    \simeq V_{j-\frac12}\oplus V_{j+\frac12},
    \qquad V_{-\frac12}=0.
\end{equation}
Comparing the coefficients of $V_j$, we obtain
\[
    [2]_qc_j=c_{j-\frac12}+c_{j+\frac12},\qquad
    c_{-\frac12}=0,\qquad c_0=1,
\]
where we have normalized the coefficient of the tensor unit.
Hence $c_j=[2j+1]_q$.

Already for the $0$-framed unknot we would have to sum
\[
    \sum_{j\in J}[2j+1]_q^2.
\]
Observe that, unlike the series
$\sum_{j\in J}[2j+1]_q^2\delta_j^y=[1]_{q,y}^2$,
this series contains no point idempotents. Consequently,
none of its summands vanishes upon passage to a finite
quotient, and the $I_N$-topology does not provide
a meaning for this sum.

\subsubsection{The finite difference}

Let us restrict the summation to $J_N$. Putting
$\Omega^{(N)}=\sum_{j\in J_N}[2j+1]_q V_j$,
by~\eqref{eq:surgery_fusion} we obtain
\begin{equation}\label{OOOmega}
    [2]_q\Omega^{(N)}-V_{\frac12}\otimes\Omega^{(N)}
    =[N+1]_q V_{\frac{N-1}{2}}-[N]_q V_{\frac N2}.
\end{equation}
For a regular function $g(y)$ apply to both sides the
linear functional
\[
    V_j\longmapsto
    \operatorname{tr}_q\bigl(g(q^{2j})1_{V_j}\bigr)
    =[2j+1]_q g(q^{2j}),
\]
where $g(q^{2j})=\operatorname{ev}_j(g)$
in the argument $y$. The remaining arguments are suppressed.

Applying this functional to the right-hand side of~\eqref{OOOmega} gives
$[N]_q[N+1]_q(g(q^{N-1})-g(q^N))$, hence let us put $h(y)=g(y)-g(qy)$. Since
$[2]_q[1]_{q,y}=[0]_{q,y}+[2]_{q,y}$, the contribution of
the $j$-th summand on the left is the value at $y=q^{2j}$ of
\begin{equation}\label{eq:surgery_difference}
\begin{aligned}
    (\partial_y h)(y)
    &=[1]_{q,y}\bigl([2]_q[1]_{q,y}g(y)
      -[0]_{q,y}g(q^{-1}y)-[2]_{q,y}g(qy)\bigr)\\
    &=[1]_{q,y}\bigl([2]_{q,y}h(y)
      -[0]_{q,y}h(q^{-1}y)\bigr).
\end{aligned}
\end{equation}
At $y=1$ the terms containing $q^{-1}y$ are taken to be zero.
Consequently,
\begin{equation}\label{eq:surgery_boundary}
    \sum_{j\in J_N}\operatorname{ev}_j(\partial_y h)
    =[N]_q[N+1]_q h(q^{N-1}).
\end{equation}
Every regular $h$ is obtained in this way by putting
$g(1)=0$ and $g(qy)=g(y)-h(y)$.

At $q=e^{\pi\mathrm{i}/\ell}$ and $N=\ell-1$ the right-hand
side of~\eqref{eq:surgery_boundary} vanishes since $[\ell]_q=0$.
Thus,
\[
    \sum_{j\in J_{\ell-1}}
    \operatorname{ev}_j(\partial_y h)=0.
\]
For generic $q$ we seek an analog of this summation
over all $j\in J$, i.e. a meaning for the formal sum
\[
    \sum_{j\in J}\operatorname{ev}_j(f)
    =\sum_{j\in J}f(q^{2j}),
\]
such that the sum of $\partial_y h$ vanishes for every
regular function $h$. This motivates the following construction.

\subsubsection{Summation over polarized arguments}

Let $f$ be a regular function of $x_1,\ldots,x_d,y$.
Observe that, by~\eqref{eq:surgery_boundary}, replacing $f$
by $f+\partial_y h$ changes the $N$-th partial sum by
$[N]_q[N+1]_q h(q^{N-1})$. This suggests associating
with $f$ the family of residue classes
\[
    \sum_{j\in J_N}\operatorname{ev}_j(f)
    \quad\text{in}\quad
    \mc{R}_d/([N]_q[N+1]_q),
    \qquad N\geq1,
\]
which remains unchanged under such a replacement
for any regular function $h$.

\begin{definition}
We say that two regular functions $f$ and $g$ have the same
sum over the polarized argument $y$ if
\begin{equation}\label{eq:surgery_divisibility}
    \sum_{j\in J_N}\operatorname{ev}_j(f)
    \equiv
    \sum_{j\in J_N}\operatorname{ev}_j(g)
    \pmod{[N]_q[N+1]_q\mc{R}_d}
\end{equation}
for every $N\geq1$. We denote the corresponding equivalence
class of $f$ by $\langle f\rangle_1$ and the space of such
classes by $\mc{C}_{d,1}$.
\end{definition}

In particular,
\[
    \langle f\rangle_1=\langle g\rangle_1
    \quad\Longleftrightarrow\quad
    f-g=\partial_y h
\]
for some regular function $h$. Indeed, one implication
follows from~\eqref{eq:surgery_boundary}. For the other
one it suffices to put
\[
    h(q^{N-1})=
    \frac{\displaystyle\sum_{j\in J_N}
    \operatorname{ev}_j(f-g)}
    {[N]_q[N+1]_q},\qquad N\geq1.
\]
By~\eqref{eq:surgery_divisibility} the function $h$ is
regular, and subtracting consecutive partial sums gives
$f-g=\partial_y h$. Thus,
\[
    \mc{C}_{d,1}=
    \mc{R}_{d+1}/\partial_y\mc{R}_{d+1}.
\]

Observe that allowing arbitrary rational functions of $q^{1/4}$
at each spin would make $\mc{C}_{d,1}=0$, since the above
formula would give a solution of $f-g=\partial_y h$ for
any $f$ and $g$. However, taking $f=1$ and $g=0$, already
at $N=1$ we obtain
\[
    h(1)=\frac{1}{[2]_q}=\frac{1}{q+q^{-1}}\notin\mc{A},
\]
since it has a pole at $q=\mathrm{i}$. Thus, $\langle1\rangle_1\ne0$.

Let us now extend this construction to several polarized
arguments. We require that summation over each of them
satisfy the same relations and that the result be independent
of the order of summation.

\begin{definition}
Denote by $\mc{C}_{d,s}$ the quotient of $\mc{R}_{d+s}$
by the $\mc{A}$-linear relations
\[
    \langle\partial_{y_i}h\rangle_s=0,\qquad
    \langle f\rangle_s=\langle\sigma f\rangle_s,
\]
where $i=1,\ldots,s$, $f,h\in\mc{R}_{d+s}$ and
$\sigma\in\operatorname{Sym}(s)$ permutes the arguments
$y_1,\ldots,y_s$. Here $\langle f\rangle_s$ denotes
the class of $f$. Put $\mc{C}_{d,0}=\mc{R}_d$.
\end{definition}

Thus, the subscript $s$ of $\langle f\rangle_s$ records
the number of polarized arguments over which we sum,
while the remaining $d$ arguments are left free.

Finally, the product of two sums is a sum over the union
of their summation arguments. More precisely, put
\[
    \langle f\rangle_s\langle g\rangle_t
    =
    \big\langle
    f(\boldsymbol x,\boldsymbol y)
    g(\boldsymbol x,\boldsymbol y')
    \big\rangle_{s+t},
\]
where $\boldsymbol y$ and $\boldsymbol y'$ are disjoint
sets of arguments. Since multiplication by $g$ commutes
with $\partial_{y_i}$ and vice versa, this multiplication
is well defined and turns
\[
    \mc{C}_d=\bigoplus_{s\geq0}\mc{C}_{d,s}
\]
into a commutative graded $\mc{R}_d$-algebra.

\subsubsection{The Kirby functional}

\begin{definition}\label{def:surgery_kirby}
The Kirby functional in the argument $y$ is given by
\[
    \Omega_y\colon\mc{C}_{d+1}\longrightarrow\mc{C}_d,\qquad
    \Omega_y\langle f\rangle_s
    =\big\langle[1]_{q,y}f\big\rangle_{s+1},
\]
where $y$ becomes a summation argument.
\end{definition}

Thus, each application of the Kirby functional amounts to
multiplication by the corresponding quantum dimension
followed by summation over the respective polarized argument.

In particular, for $f\in\mc{R}_{d+1}$ we have
$\Omega_y f=\langle[1]_{q,y}f(y)\rangle_1$. Since multiplication by $[1]_{q,y}$ commutes with the
differences in the other arguments
\[
    [1]_{q,y}\partial_{y_i}h
    =\partial_{y_i}\bigl([1]_{q,y}h\bigr),
    \qquad i=1,\ldots,s,
\]
$\Omega_y$ is well defined.
Moreover, by the permutation relations, for independent
arguments $y,y'$ we have
\[
    \Omega_y\Omega_{y'}f
    =\big\langle[1]_{q,y}[1]_{q,y'}f\big\rangle_2
    =\Omega_{y'}\Omega_y f,\qquad f\in\mc{R}_{d+2}.
\]
Consequently, the result of applying the Kirby functional
to all components of the surgery link is independent of
their ordering.

\subsubsection{The global dimension and the Gauss sums}

Denote by $\bigcirc_p$ the unknot of framing $p$ colored
by $\msf{P}_\eps(y)$. Closing a ribbon with $p$ twists,
by~\eqref{eq:ribbon_weyl} we obtain
\[
    Z_{\mc{P}}(\bigcirc_p)
    =\operatorname{tr}_q(\vartheta^p)
    =r_y^{-p}\dim_q\msf{P}_\eps(y)
    =[1]_{q,y}r_y^{-p}.
\]
Hence, by Definition~\ref{def:surgery_kirby},
\[
    \Omega_y Z_{\mc{P}}(\bigcirc_p)
    =\Omega_y\bigl([1]_{q,y}r_y^{-p}\bigr)
    =\big\langle[1]_{q,y}^2r_y^{-p}\big\rangle_1.
\]
For $p=0,1,-1$ we obtain the global dimension and the two
Gauss sums, respectively,
\[
    \mc{V}=\big\langle[1]_{q,y}^2\big\rangle_1,\qquad
    \Delta_\pm=\big\langle[1]_{q,y}^2r_y^{\mp1}\big\rangle_1.
\]
We regard these elements of $\mc{C}_0$ as elements of $\mc{C}_d$
independent of $x_1,\ldots,x_d$.

Adding a split unknot of framing $\pm1$ to $K$ multiplies
the integrated functional by $\Delta_\pm$. Since this
operation preserves the surgery manifold, we need to
compensate for the additional factor by dividing by
$\Delta_\pm$. Moreover, in order to recover the usual
normalization of the Witten--Reshetikhin--Turaev invariant
upon specialization at roots of unity, it will be convenient
to have an invertible square root $\mc{D}$ of the global
dimension $\mc{V}$.

For this purpose we first consider the localization
\[
    \mc{C}_d[\mc{V}^{-1},\Delta_+^{-1},\Delta_-^{-1}]
\]
and subsequently adjoin a formal variable $\mc{D}$ subject
to the relation $\mc{D}^2=\mc{V}$. Thus, put
\[
    \mc{S}_d=
    \mc{C}_d[\mc{V}^{-1},\Delta_+^{-1},\Delta_-^{-1}]
    [\mc{D}]/(\mc{D}^2-\mc{V}).
\]
Since $\mc{D}^2=\mc{V}$, we have
$\mc{D}^{-1}=\mc{D}\mc{V}^{-1}$.

Let us show that $\mc{S}_d\ne0$. Fix
$\boldsymbol j\in J^d$ and take $\ell=3$. Consider the map
\[
    \mc{C}_d\longrightarrow\mbb{C},\qquad
    \langle f\rangle_s\longmapsto
    \left.
    \sum_{\boldsymbol k\in J_2^s}
    \operatorname{ev}_{(\boldsymbol j,\boldsymbol k)}(f)
    \right|_{q^{1/4}=e^{\pi\mathrm{i}/12}}.
\]
Since $[3]_q=0$, by~\eqref{eq:surgery_boundary} this map
vanishes on the finite differences and is clearly invariant
under permutations of the summation arguments. Moreover,
by the definition of multiplication in $\mc{C}_d$ it is
an algebra homomorphism.
Recalling that $J_2=\{0,\frac12\}$, we obtain
\[
    \mc{V}\longmapsto 2,\qquad
    \Delta_\pm\longmapsto 1\pm\mathrm{i}.
\]
Thus, all three elements have nonzero images and the
homomorphism extends to $\mc{S}_d$ by taking
$\mc{D}\longmapsto\sqrt{2}$, hence $\mc{S}_d\ne0$.

\subsubsection{The surgery formula}

Denote by $b_+$ and $b_-$ the numbers of positive and negative
eigenvalues of the linking matrix of $K$, with the framings
on the diagonal. Its nullity is $b_1(M)$ since this matrix
presents $H_1(M;\mbb{Z})$. Adding a split unknot of framing
$\pm1$ increases $b_\pm$ by one. This determines the powers
of the Gauss sums in the following definition.

\begin{definition}\label{def:polarized_surgery}
For a surgery presentation $M=M_K$ put
\begin{equation}\label{eq:polarized_surgery}
    \tau_{\mc{P}}(M,L;\boldsymbol x)
    =
    \frac{\Omega_{y_1}\ldots\Omega_{y_m}
    Z_{\mc{P}}(K\sqcup L)}
    {\Delta_+^{b_+}\Delta_-^{b_-}\mc{D}^{b_1(M)}}
    \in\mc{S}_d.
\end{equation}
For a disconnected manifold we take the product over its
connected components.
\end{definition}

The Kirby moves leave $b_1(M)$ unchanged. We choose the factor
$\mc{D}^{b_1(M)}$ so that surgery on the $0$-framed unknot gives
\[
    \tau_{\mc{P}}(S^1\times S^2)
    =\frac{\mc{V}}{\mc{D}}=\mc{D}.
\]
The empty surgery link gives $\tau_{\mc{P}}(S^3)=1$.

\subsubsection{Invariance under Kirby moves}
\label{sec:polarized_kirby_moves}

\begin{theorem}\label{thm:polarized_surgery}
Let $M$ be a closed oriented $3$-manifold and let $L\subset M$
be a framed oriented link whose $i$-th component is colored
by $\msf{P}_{\eps_i}(x_i)$, $i=1,\ldots,d$.
Then the element $\tau_{\mc{P}}(M,L;\boldsymbol x)\in\mc{S}_d$
defined by~\eqref{eq:polarized_surgery} is independent of
the surgery presentation of the pair $(M,L)$.
\end{theorem}

The proof is given in Appendix~\ref{app:polarized_kirby}.
Recall that the finite difference~\eqref{eq:surgery_difference}
arose from tensoring the truncated Kirby color with
$V_{\frac12}$. Using two of the presentations of
Section~\ref{fourpres}, we show that precisely the same
difference arises upon sliding a ribbon of argument $q$
over $K_i$. By considering parallel ribbons we extend this
result to an arbitrary argument. Thus the second Kirby move
changes $[1]_{q,y_i}Z_{\mc{P}}(K\sqcup L)$ by
$\partial_{y_i}h$ for some regular function $h$, which
explains the requirement that summation over a polarized
argument vanish on such differences. Finally, the
invertibility of $\Delta_\pm$ in $\mc{S}_d$ allows us to
compensate for the first Kirby move by the normalization
in~\eqref{eq:polarized_surgery}.

\subsection{Examples}
\label{sec:tau_examples}

Denote by $S^3_p(K)$ the result of surgery on a knot $K$
with framing $p=\pm1$. We indicate the framing by an integer
next to the ribbon. In $Z_{\mc{P}}(K)$ the framing is zero.
Thus, by~\eqref{eq:polarized_surgery},
\begin{equation}\label{eq:tau_unit_surgery}
    \tau_{\mc{P}}(S^3_p(K))
    =\frac{\Omega_y\bigl(r_y^{-p}Z_{\mc{P}}(K)\bigr)}{\Delta_p}
    =\frac{\big\langle[1]_{q,y}r_y^{-p}Z_{\mc{P}}(K)
    \big\rangle_1}{\Delta_p},
\end{equation}
where $\Delta_1=\Delta_+$ and $\Delta_{-1}=\Delta_-$.

\subsubsection{The unknot with a marked meridian}

Let $C$ be a meridian of $K$ of framing zero, colored by
$\msf{P}_\eps(x)$. Cutting the ribbon of
argument $y$ in $K\sqcup C$, we obtain the composition
of the endomorphisms corresponding to $K$ and the Hopf
link $H$. Closing the ribbon gives
\[
    [1]_{q,y}Z_{\mc{P}}(K\sqcup C)
    =Z_{\mc{P}}(K)Z_{\mc{P}}(H).
\]
Indeed, at each spin both endomorphisms are scalar and
closing the ribbon multiplies the scalar by its quantum
dimension. Consequently,
\begin{equation}\label{eq:tau_marked}
    \tau_{\mc{P}}(S^3_p(K),C;x)
    =\frac{\big\langle r_y^{-p}Z_{\mc{P}}(K)
        Z_{\mc{P}}(H)\big\rangle_1}{\Delta_p}.
\end{equation}

Take $K=\bigcirc$ and $p=-1$. Blowing down the
$(-1)$-framed component of the Hopf link increases
the framing of $C$ by one.
\[
    \includegraphics{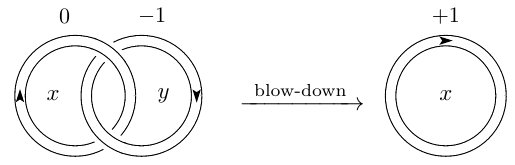}
\]
Thus, by~\eqref{eq:polarized_hopf} and
Theorem~\ref{thm:polarized_surgery},
\[
\begin{aligned}
    \tau_{\mc{P}}(S^3_{-1}(\bigcirc),C;x)
    &=\frac{\Omega_y\bigl(r_y Z_{\mc{P}}(H)\bigr)}{\Delta_-}=\frac{1}{\Delta_-}\left\langle
    [1]_{q,y}r_y
    \frac{qxy\mc{K}_{0,0}(x,y)^2
    -(qxy)^{-1}\mc{K}_{0,0}(x,y)^{-2}}{q-q^{-1}}
    \right\rangle_1\\
    &=Z_{\mc{P}}(\bigcirc_{+1})=r_x^{-1}[1]_{q,x}.
\end{aligned}
\]
Observe that we have summed over $y$ only, leaving $x$ free.

\subsubsection{The Laplace transform for $\pm1$-surgery}
Computing \(\tau_{\mathcal P}\) requires summation over a polarized argument, which is defined abstractly through equivalence classes of regular functions. Let us turn the formula for \(\tau_{\mathcal P}\) into an explicit computational procedure.

Let $p=\pm1$. By~\eqref{eq:tau_unit_surgery}, whenever
$Z_{\mc{P}}(K)=[1]_{q,y}f(y)$, we have
\[
    \tau_{\mc{P}}(S^3_p(K))
    =\frac{\big\langle[1]_{q,y}^2r_y^{-p}f(y)
    \big\rangle_1}{\Delta_p}.
\]
Let us first compute the right hand side for symmetric
Laurent polynomials in $X=(qy)^2$ and subsequently
extend the computation to infinite series. Put $Q=q^2$, $U=qy$, $X=U^2$ and consider the products
\[
    \Phi_h(X)=(QX;Q)_h(QX^{-1};Q)_h
    =(-1)^hQ^{h(h+1)/2}
    \prod_{a=1}^h(X+X^{-1}-Q^a-Q^{-a}).
\]
Observe that $\Phi_h(X)$ is a polynomial of degree $h$
in $X+X^{-1}$ with invertible leading coefficient.
Thus, the products $\Phi_h(X)$, $h\geq0$, form a basis
of $\mc{A}[X+X^{-1}]$ over $\mc{A}$. Moreover, at $y=q^{n-1}$ we have $X=Q^n$, therefore $\Phi_h(Q^n)=0$, $h\geq n$. In particular, $\Phi_h((qy)^2)\in I_h^y$ for $h\geq1$, so that infinite series in these products converge in the $I_N^y$-topology.

Let us compute
\begin{equation}\label{numPhi}
    \frac{\big\langle[1]_{q,y}^2r_y^{-p}
    \Phi_h(X)\big\rangle_1}{\Delta_p}.
\end{equation}
At $y=q^{n-1}$ we have $r_y^{-p}=q^{p(n^2-1)/2}$.
Multiplying by a monomial $X^a$ and recalling
that $p=\pm1$, we obtain
\[
    q^{p(n^2-1)/2}Q^{an}=q^{p(n^2+4pan+4a^2-1)/2-2pa^2}=Q^{-pa^2}q^{p((n+2pa)^2-1)/2}.
\]
Thus multiplication by $X^a$ amounts to shifting
the summation index $n\mapsto n+2pa$ and multiplying
by $Q^{-pa^2}$. This motivates the Laplace transform
of~\cite{BBLlaplace}, defined by $\mc{A}$-linearity and
\[
    \mc{L}_p\colon\mc{A}[X^{\pm1}]\longrightarrow\mc{A},
    \qquad
    \mc{L}_p(X^a)=Q^{-pa^2},\quad a\in\mbb{Z}.
\]

In general, shifting the summation index
changes the partial sums. However, by~\eqref{eq:surgery_divisibility},
it suffices to compare them modulo $[N]_q[N+1]_q$.
At each zero of this product the summand is periodic,
which allows us to justify the shift, as shown in
Appendix~\ref{app:tau}.

Recall that
\[
    [1]_{q,y}^2=\frac{X+X^{-1}-2}{(q-q^{-1})^2},
    \qquad
    \Delta_p=\big\langle[1]_{q,y}^2r_y^{-p}\big\rangle_1.
\]
Since $\Phi_0(X)=1$, the Gauss sum
$\Delta_p$ is obtained by taking $h=0$ in the numerator of~\eqref{numPhi}. Thus the same computation applies to both the numerator and the denominator.

\begin{lemma}\label{lem:tau_moment}
Put
\[
    B_h(Q)=\frac{(Q^{h+1};Q)_{h+1}}{1-Q}.
\]
For $h\geq0$ and $p=\pm1$ we have
\begin{equation}\label{eq:tau_moment}
\begin{aligned}
    \frac{\big\langle[1]_{q,y}^2r_y^{-p}
        \Phi_h(X)\big\rangle_1}{\Delta_p}
    &=\frac{\mc{L}_p\bigl((X+X^{-1}-2)\Phi_h(X)\bigr)}
           {\mc{L}_p(X+X^{-1}-2)}\\
    &=\begin{cases}
        B_h(Q),&p=-1,\\
        (-1)^hQ^{-h(h+3)/2}B_h(Q),&p=1.
    \end{cases}
\end{aligned}
\end{equation}
\end{lemma}

Denote the right hand side of~\eqref{eq:tau_moment}
by $B_{p,h}$. Let us now extend~\eqref{eq:tau_moment}
to series of the form
\[
    \sum_{h\geq0}c_h\Phi_h(X),
    \qquad c_h\in\mbb{Z}[Q^{\pm1}].
\]
We have already observed that such series converge
in the $I_N^y$-topology. To see how to sum the resulting
coefficients $c_hB_{p,h}$, observe that
\[
    B_h(Q)=(Q;Q)_h
    \frac{(Q;Q)_{2h}}{(Q;Q)_h^2}
    \frac{1-Q^{2h+1}}{1-Q}.
\]
The second factor is a Gaussian binomial coefficient.
Hence $(Q;Q)_h$ divides $B_{p,h}$ in $\mbb{Z}[Q^{\pm1}]$
and the series $\sum_{h\geq0}c_h B_{p,h}$ converges
in the Habiro ring
\[
    \widehat{\mbb{Z}[Q]}=
    \varprojlim_N\mbb{Z}[Q]/\bigl((Q;Q)_N\bigr).
\]

Observe that, for each $N$, it suffices to retain
the first $N$ terms of the series both before and
after applying the Laplace transform. Indeed,
for $h\geq N$ we have
\[
    \Phi_h((qy)^2)\in I_N^y,\qquad
    B_{p,h}\in[N]_q[N+1]_q\mc{A}.
\]
Indeed, for $h\geq N$ the product $(Q^{h+1};Q)_{h+1}$
contains factors divisible by $1-Q^N$ and $1-Q^{N+1}$.
Since $[N]_q$ and $[N+1]_q$ are relatively prime,
their product divides $B_{p,h}$. Thus, the same truncation to $h<N$ suffices both to
evaluate the original series at the spins in $J_N$
and to determine the resulting series
$\sum_{h\geq0}c_hB_{p,h}$ modulo $[N]_q[N+1]_q$.

The resulting series defines an element of the Habiro
ring, whereas $\tau_{\mc{P}}$ takes values in $\mc{S}_0$.
Let us therefore extend the inclusion
$\mbb{Z}[Q^{\pm1}]\hookrightarrow\mc{S}_0$ to the Habiro ring. Observe that for $F\in\mbb{Z}[Q^{\pm1}]$ we have
\[
    F=\frac{\big\langle[1]_{q,y}^2F\big\rangle_1}{\mc{V}},
\]
since $F$ is independent of $y$. The $N$-th partial sum
in the numerator is given by
\[
    \sum_{j\in J_N}\operatorname{ev}_j
    \bigl([1]_{q,y}^2F\bigr)
    =F\sum_{n=1}^N[n]_q^2.
\]
By~\eqref{eq:surgery_divisibility} it suffices to know
these partial sums modulo $[N]_q[N+1]_q$. Since $[N]_q[N+1]_q$ divides $(Q;Q)_{N+1}$ in $\mc{A}$,
it suffices, in turn, to know $F$ modulo $(Q;Q)_{N+1}$,
which makes sense for any element of the Habiro ring. Thus, let $F\in\widehat{\mbb{Z}[Q]}$ and, for each $N\geq1$,
choose a representative $F_N$ of $F$ modulo $(Q;Q)_{N+1}$.
Put $F_0=0$. We wish to construct a regular function
$f_F(y)$ whose partial sums are given by
\[
    \sum_{j\in J_N}\operatorname{ev}_j(f_F)
    =F_N\sum_{n=1}^N[n]_q^2.
\]
Taking consecutive differences and writing the resulting
function in terms of the point idempotents, we obtain
\[
    f_F(y)=\sum_{N\geq1}
    \left(
        F_N[N]_q^2+(F_N-F_{N-1})
        \sum_{n=1}^{N-1}[n]_q^2
    \right)\delta^y_{\frac{N-1}{2}}.
\]
Observe that this series converges in the $I_N^y$-topology.
Since $[N]_q[N+1]_q$ divides $(Q;Q)_{N+1}$ in $\mc{A}$,
the class $\langle f_F\rangle_1$ is independent of the
choice of representatives by~\eqref{eq:surgery_divisibility}.
Thus, put
\begin{equation}\label{eq:tau_iota}
    \iota\colon\widehat{\mbb{Z}[Q]}\longrightarrow\mc{S}_0,
    \qquad
    \iota(F)=\frac{\langle f_F\rangle_1}{\mc{V}}.
\end{equation}
For a Laurent polynomial $F$ we may take $F_N=F$ for
all $N\geq1$, recovering $f_F(y)=F[1]_{q,y}^2$ and
hence $\iota(F)=F$.

We can now state the summation formula for arbitrary
cyclotomic expansions.

\begin{proposition}\label{prop:tau_series}
For $p=\pm1$ and any sequence
$c_h\in\mbb{Z}[Q^{\pm1}]$, $h\geq0$, we have
\begin{equation}\label{eq:tau_series}
    \frac{1}{\Delta_p}\left\langle
    [1]_{q,y}^2r_y^{-p}\sum_{h\geq0}c_h\Phi_h(X)
    \right\rangle_1
    =\iota\left(\sum_{h\geq0}c_h B_{p,h}\right).
\end{equation}
In particular, if the functional of a zero-framed
knot $K$ admits the expansion
\[
    Z_{\mc{P}}(K)=[1]_{q,y}
    \sum_{h\geq0}c_h\Phi_h(X),
\]
then
\[
    \tau_{\mc{P}}(S^3_p(K))
    =\begin{cases}
        \displaystyle
        \iota\left(\sum_{h\geq0}c_hB_h(Q)\right),
        &p=-1,\\[10pt]
        \displaystyle
        \iota\left(\sum_{h\geq0}
        (-1)^hQ^{-h(h+3)/2}c_hB_h(Q)\right),
        &p=1.
    \end{cases}
\]
\end{proposition}

The proofs of Lemma~\ref{lem:tau_moment} and
Proposition~\ref{prop:tau_series} are given in
Appendix~\ref{app:tau}. In the following examples we rewrite the formulae for
$Z_{\mc{P}}(3_1)$ and $Z_{\mc{P}}(4_1)$ obtained in
Section~\ref{sec:polarized_functional} in the form of
cyclotomic expansions and apply Proposition~\ref{prop:tau_series}
to the resulting series.

\subsubsection{The Poincar\'e sphere}

Denote by $K_+=3_1$ the right-handed trefoil and by $K_-$
its mirror image. Orient the Brieskorn spheres as boundaries
of negative definite plumbings, as in~\cite[Section~2]{GM}.
Then $\Sigma(2,3,5)=S^3_{-1}(K_-)$.
\[
    \includegraphics{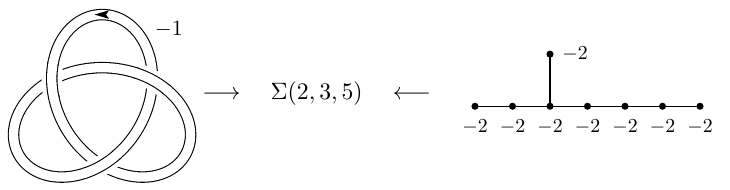}
\]
Rewriting the product formula following~\eqref{eq:polarized_trefoil}
in terms of $\Phi_h(X)$, we obtain
\[
    Z_{\mc{P}}(K_+)=[1]_{q,y}\sum_{h\geq0}
    Q^{-h(h+2)}\Phi_h(X).
\]
For the mirror image we replace $Q,X$ by $Q^{-1},X^{-1}$.
This multiplies $\Phi_h$ by $Q^{-h(h+1)}$, so the coefficient
of $\Phi_h$ becomes $Q^{h(h+2)-h(h+1)}=Q^h$.
Thus, by~\eqref{eq:tau_unit_surgery} and~\eqref{eq:tau_series},
\begin{equation}\label{eq:tau_235}
\begin{aligned}
    \tau_{\mc{P}}(\Sigma(2,3,5))
    &=\frac{\Omega_y\bigl(r_y Z_{\mc{P}}(K_-)\bigr)}{\Delta_-}=\frac{1}{\Delta_-}\left\langle
        [1]_{q,y}^2r_y\sum_{h\geq0}Q^h\Phi_h(X)
        \right\rangle_1\\
        &=\iota\left(\sum_{h\geq0}Q^h
        \frac{(Q^{h+1};Q)_{h+1}}{1-Q}\right).
\end{aligned}
\end{equation}

\subsubsection{The Brieskorn sphere $\Sigma(2,3,7)$}

We have $\Sigma(2,3,7)=S^3_{-1}(K_+)=S^3_{+1}(4_1)$.
\[
    \includegraphics{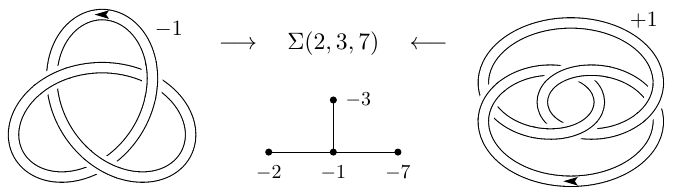}
\]
For the right-handed trefoil we obtain
\begin{equation}\label{eq:tau_237}
\begin{aligned}
    \tau_{\mc{P}}(\Sigma(2,3,7))
    &=\frac{\Omega_y\bigl(r_y Z_{\mc{P}}(K_+)\bigr)}{\Delta_-}=\frac{1}{\Delta_-}\left\langle
        [1]_{q,y}^2r_y\sum_{h\geq0}Q^{-h(h+2)}\Phi_h(X)
        \right\rangle_1\\
        &=\iota\left(\sum_{h\geq0}Q^{-h(h+2)}
        \frac{(Q^{h+1};Q)_{h+1}}{1-Q}\right).
\end{aligned}
\end{equation}
For the figure-eight knot, by~\eqref{eq:polarized_figeight},
\[
\begin{aligned}
    \tau_{\mc{P}}(S^3_{+1}(4_1))
    &=\frac{1}{\Delta_+}\left\langle
        [1]_{q,y}^2r_y^{-1}\sum_{h\geq0}
        (-1)^hQ^{-h(h+1)/2}\Phi_h(X)\right\rangle_1\\
    &=\iota\left(\sum_{h\geq0}
        (-1)^{2h}Q^{-h(h+1)/2-h(h+3)/2}B_h(Q)\right)\\
    &=\iota\left(\sum_{h\geq0}Q^{-h(h+2)}B_h(Q)\right).
\end{aligned}
\]
Thus, the two presentations give the same summand for every $h$.

\subsection{Properties of \texorpdfstring{$\tau_{\mc{P}}$}
{the surgery invariant}}
\label{sec:tau_properties}

We describe the specialization of $\tau_{\mc{P}}$ at roots
of unity and its relation to Habiro's unified invariant.
For the two Brieskorn spheres of Section~\ref{sec:tau_examples}
we also obtain the corresponding Gukov--Pei--Putrov--Vafa
series from the trefoil computation of Appendix~\ref{app:GM}.
The proofs are given in Appendix~\ref{app:tau}.

\subsubsection{Specialization at roots of unity}

For $\ell\geq3$ put $q_\ell=e^{\pi\mathrm{i}/\ell}$ and
$\zeta_\ell=q_\ell^2$. Fix $\boldsymbol j\in J_{\ell-1}^d$.
Recall that $[\,\ell\,]_{q_\ell}=0$. Thus,
by~\eqref{eq:surgery_boundary}, we may sum each surgery
argument over $J_{\ell-1}$.

\begin{proposition}\label{prop:tau_wrt}
The assignment
\[
    \operatorname{sp}_{\ell,\boldsymbol j}\langle f\rangle_s
    =\left.\sum_{\boldsymbol k\in J_{\ell-1}^s}
    \operatorname{ev}_{(\boldsymbol j,\boldsymbol k)}(f)
    \right|_{q^{1/4}=e^{\pi\mathrm{i}/(4\ell)}},
    \qquad
    \operatorname{sp}_{\ell,\boldsymbol j}(\mc{D})
    =\frac{\sqrt{\ell/2}}{\sin(\pi/\ell)}
\]
defines an algebra homomorphism $\mc{S}_d\longrightarrow\mbb{C}$.
Moreover,
\[
    \operatorname{sp}_{\ell,\boldsymbol j}
    \tau_{\mc{P}}(M,L;\boldsymbol x)
    =\operatorname{WRT}_{\ell}
    (M,L\mid V_{j_1},\ldots,V_{j_d}),
\]
where we use the $\mathrm{SU}(2)$ invariant of level $\ell-2$
with $\operatorname{WRT}_{\ell}(S^3)=1$ and twist
$q_\ell^{2j(j+1)}$ on $V_j$.
\end{proposition}

The specializations need not separate elements of
$\mc S_0$. Indeed, $\Delta_+\Delta_--\mc V$ specializes
to zero at every level by the proof of
Proposition~\ref{prop:tau_wrt}. It is nonzero in
$\mc S_0$, since the two terms are units of distinct
degrees in the grading
\[
    \deg\langle f\rangle_s=s,\qquad
    \deg\mc D=\frac12.
\]
The localization is homogeneous and the relation
$\mc D^2=\mc V$ preserves this grading.

\subsubsection{Surgery with a marked meridian}

For $d=0$ write $\operatorname{sp}_\ell$ and put
$\Delta_{p,\ell}=\operatorname{sp}_\ell(\Delta_p)$,
$\mc{D}_\ell=\operatorname{sp}_\ell(\mc{D})$.
By~\eqref{eq:polarized_hopf} the matrix corresponding to
the marked meridian is $([an]_{q_\ell})_{a,n=1}^{\ell-1}$.
Its square is $\mc{D}_\ell^2\operatorname{Id}$.

\begin{proposition}\label{prop:tau_marked}
For $1\leq n<\ell$ and $p=\pm1$ we have
\[
    \left.\operatorname{ev}_{(n-1)/2} Z_{\mc{P}}(K)\right|_{q=q_\ell}
    =\frac{\Delta_{p,\ell}}{\mc{D}_\ell^2}
    q_\ell^{-p(n^2-1)/2}
    \sum_{a=1}^{\ell-1}[an]_{q_\ell}
    \operatorname{sp}_{\ell,(a-1)/2}
    \tau_{\mc{P}}(S^3_p(K),C;x).
\]
Consequently, for fixed $p$, the invariant of the pair
$(S^3_p(K),C)$ with $x$ free and the functional
$Z_{\mc{P}}(K)$ determine one another.

More generally, let $L$ be a framed surgery link and $C$
the union of its meridians, each of framing zero in the
surgery diagram. Then $\tau_{\mc{P}}(M_L,C;\boldsymbol x)$
determines $Z_{\mc{P}}(L)$, and conversely for a fixed
linking matrix.
\end{proposition}

Suppose that $K$ is the closure of a homogeneous braid.
By~\cite[Corollary~5.3 and the proof of Theorem~B]{ParkFlow}
and uniqueness in Theorem~\ref{thm:pol_reconstruction},
the series of~\eqref{eq:pol_lift} is
\[
    \widetilde Y_K(U,Q)=(-1)^{1+\lambda}Q^{g-\lambda}
    U^{2g-1}\Phi_{S^3\setminus K}(U^2,Q),
\]
where $g$ is the genus, $\lambda$ is the Hopf invariant
of the fibration and $\Phi$ is Park's normalized count
of Morse flow loops. Since $\Phi_{S^3\setminus K}(0,Q)=1$,
the lowest power of $U$ and its coefficient recover $g$
and $\lambda$. For fixed $p=\pm1$,
Proposition~\ref{prop:tau_marked} therefore recovers all
three invariants from the marked pair.

\subsubsection{Integral homology spheres}

In~\eqref{eq:tau_235} and~\eqref{eq:tau_237} we have
expressed the invariants of the two Brieskorn spheres
as images of elements of the Habiro ring under the map
$\iota$ of~\eqref{eq:tau_iota}. The following theorem
identifies these elements and extends this observation
to arbitrary integral homology spheres.

\begin{theorem}\label{thm:tau_habiro}
The map $\iota$ of~\eqref{eq:tau_iota} is an injective
ring homomorphism and for every
$F\in\widehat{\mbb{Z}[Q]}$ and $\ell\geq3$ we have
\[
    \operatorname{sp}_\ell\iota(F)=F(\zeta_\ell).
\]
Moreover, for every oriented integral homology sphere $M$
we have
\begin{equation}\label{eq:tau_habiro}
    \tau_{\mc{P}}(M)=\iota(J_M),
\end{equation}
where $J_M\in\widehat{\mbb{Z}[Q]}$ is Habiro's unified
invariant~\cite{Habiro08}.
\end{theorem}

Observe that~\eqref{eq:tau_habiro} is an equality in
$\mc{S}_0$ prior to specialization at roots of unity.
Its proof is given in Appendix~\ref{app:tau}.
In particular, for integral homology spheres without
a marked link, $\tau_{\mc{P}}$ and $J_M$ determine
one another. For example, take $\ell=5$. Since $B_h(\zeta_5)=0$
for $h\geq2$, by~\eqref{eq:tau_235} and~\eqref{eq:tau_237}
we obtain
\[
\begin{aligned}
    \operatorname{sp}_5\tau_{\mc{P}}(\Sigma(2,3,5))
    &=1+\zeta_5(1+\zeta_5)(1-\zeta_5^3),\\
    \operatorname{sp}_5\tau_{\mc{P}}(\Sigma(2,3,7))
    &=1+\zeta_5^2(1+\zeta_5)(1-\zeta_5^3).
\end{aligned}
\]
Thus the two elements of $\mc{S}_0$ are distinct. 

For earlier unified invariants of rational homology
spheres, see~\cite{BBLlaplace} for $|H_1(M;\mathbb Z)|=2$,
\cite{BBueL} for $SO(3)$, and~\cite{Buehler} for $SU(2)$
when $|H_1(M;\mathbb Z)|$ is odd.

The construction of $\tau_{\mc{P}}$, however, imposes
no restrictions on the first homology group of the
surgery manifold. Moreover, already for rational homology
spheres its values need not belong to the image of
the Habiro ring.

\begin{proposition}\label{prop:tau_RP3}
We have $\tau_{\mc{P}}(\mbb{RP}^3)\ne0$ and
\[
    \mc{S}_0\,\tau_{\mc{P}}(\mbb{RP}^3)
    \cap\operatorname{Im}\iota=\{0\}.
\]
\end{proposition}

In particular, no multiplication by an invertible element
of $\mc{S}_0$ brings $\tau_{\mc{P}}(\mbb{RP}^3)$ into
the image of the Habiro ring. Observe also that
$b_1(\mbb{RP}^3)=0$, so that the normalization by
$\mc{D}$ in~\eqref{eq:polarized_surgery} is absent.

\subsubsection{Relation to the Gukov--Pei--Putrov--Vafa series}

Let $M$ be an integral homology sphere given by a negative
definite plumbing tree. Denote by $\widehat Z_0(M;Q)$ its unique homological
block~\cite[(3.145), arXiv version]{GPPVblocks}
in the normalization of~\cite[Definition~2.2]{MurakamiGPPV}. Along
$Q=\zeta_\ell e^{-t}$ we take
$Q^\alpha=\exp(\alpha(2\pi\mathrm{i}/\ell-t))$.

\begin{corollary}\label{cor:tau_gppv}
For every $\ell\geq3$ we have
\begin{equation}\label{eq:tau_radial}
    \operatorname{sp}_\ell\tau_{\mc{P}}(M)
    =\frac{1}{2(q_\ell-q_\ell^{-1})}
    \lim_{t\downarrow0}\widehat Z_0(M;\zeta_\ell e^{-t}).
\end{equation}
These radial limits determine $\tau_{\mc{P}}(M)$.
\end{corollary}

To recover $\widehat Z_0(M;Q)$ one cannot in general
simply expand $J_M$ at $Q=0$, since the result may
depend on the series representing $J_M$ in the Habiro ring.
For $\Sigma(2,3,5)$ and $\Sigma(2,3,7)$ we obtain the
blocks themselves from the trefoil series of~\eqref{eq:pol_GM}
by means of the Laplace transform of~\eqref{eq:tau_moment}.
The proof of Corollary~\ref{cor:tau_gppv} and both
computations are given in Appendix~\ref{app:GPPV}.

\subsubsection{Marked homological blocks and skein modules}
For the same two manifolds, Appendix~\ref{sec:trefoil_meridian}
retains the meridian of the surgery knot. The resulting
series recover the WRT invariants of the marked pairs by
radial limits (Proposition~\ref{prop:marked_blocks}).
Varying the color of this one curve gives a basis of each
generic skein module and proves injectivity of Park's
$q$-series map (Proposition~\ref{prop:meridian_basis}).

\appendix
\newpage
\renewcommand{\theequation}{A\arabic{equation}}
\renewcommand{\theHequation}{A\arabic{equation}}
\setcounter{equation}{0}
\section{Quantum numbers and related identities}
\subsection{Quantum numbers}\label{qnumb}
For $q$ generic and $\ld\in\mbb{C}$ we define the quantum numbers
$$
\q{\ld}=\frac{q^\ld-q^{-\ld}}{q-q^{-1}}.
$$
For $n\geq 0$ we define the quantum factorial as
$$
\q{n}!=\prod\limits_{s=1}^n \frac{q^s-q^{-s}}{q-q^{-1}},\quad \q{0}!=1.
$$
Quantum binomial coefficients are given by
$$
\begin{bmatrix}a\\ b\end{bmatrix}_q
    =\frac{[a]_q!}{[b]_q![a-b]_q!},
    \qquad 0\leq b\leq a.
$$
The quantum binomial coefficient is set equal to zero
for $b<0$ or $b>a$.

\section{Proof of Theorem \ref{thhopf} and Lemma \ref{spinval}}
\subsection{Proof of Theorem \ref{thhopf}}\label{apthhopf}
All series below are interpreted in the completed setting specified in Section~\ref{hopfalg}. Recall \textit{the Drinfeld element} $u$:
\begin{equation}\label{drinf}
u:=m^{\mrm{op}}((\mrm{Id}_{\Uq} \ot S)\mathcal{R})=\sum\limits_{n\geq 0} S(\beta_n)\alpha_n,
\end{equation}
where $m^{\mrm{op}}(A\ot B)=BA$ and $\mathcal{R}=\sum_{n\geq0}\alpha_n\ot\beta_n$.

The following lemma holds
\begin{lemma}\label{drelprop}
The Drinfeld element $u$ has the following properties
\begin{itemize}
    \item The element $u$ is invertible and
    \begin{equation*}
        u^{-1}=m^{\mrm{op}}((\mrm{Id}_{\Uq} \ot S^{-1})\mathcal{R}^{-1})=\sum\limits_{n\geq 0}\beta_n S^2(\alpha_n).
    \end{equation*}
    \item For any $A\in\Uq$
    \begin{equation*}
        S^2(A)=uAu^{-1}.
    \end{equation*}
\end{itemize}
\end{lemma}
These are the standard Drinfeld identities; see \cite[Section~1.5]{DCRS} and the references therein.

\begin{proof}[Proof of Theorem~\ref{thhopf}]
The identity $\theta(u)=S(u)$ gives $\theta(v)=v$.
Together with $\theta^2=\mrm{Id}$ and centrality of $v$, this ensures
that $wA=\theta(A)w$, $w^2=v$ define an associative extension with
normal form $a+bw$ over the completed base algebra. Define $\Delta(w)$
by \eqref{defw}, and extend the counit and antipode by
$$
\epsilon(w)=1,\qquad S(w)=uw^{-1}=Kw.
$$
The quasitriangular and ribbon identities verify that $\Delta$ respects
conjugation and $w^2=v$; normalization of $\mathcal R$ gives the counit
identities. The formulas $S\theta=\theta S^{-1}$ and
$S^2(A)=KAK^{-1}$ verify the antipode's conjugation relation, while
$(Kw)^2=v=S(v)$ verifies its square relation. Thus all three maps
respect the defining relations and inverses.

By \eqref{Rid1}--\eqref{Rid2},
\begin{align*}
(\Delta\ot\mrm{Id})\Delta(w)
=\mathcal R_{23}^{-1}\mathcal R_{13}^{-1}\mathcal R_{12}^{-1}w^{\otimes3},\quad (\mrm{Id}\ot\Delta)\Delta(w)
=\mathcal R_{12}^{-1}\mathcal R_{13}^{-1}\mathcal R_{23}^{-1}w^{\otimes3}.
\end{align*}
The two expressions coincide by the inverse Yang--Baxter identity.

Finally, the two expressions for $\Delta(w)$ and Lemma~\ref{drelprop} give
\begin{align*}
m(S\ot\mrm{Id})\Delta(w)=S(w)S(u^{-1})w=1,\quad m(\mrm{Id}\ot S)\Delta(w)=wu^{-1}S(w)=1.
\end{align*}
These identities hold on the base algebra and are preserved under
products. Since $w^{-1}=v^{-1}w$, they therefore hold for every
$A\in\wUq$, by continuity in the completed setting:
$$
m(S\ot\mrm{Id})\Delta(A)=\epsilon(A)1
=m(\mrm{Id}\ot S)\Delta(A).
$$
This constructs the required Hopf structure and proves the asserted formulas.
\end{proof}

\subsection{Proof of Lemma \ref{spinval}}\label{profspinval}
\begin{proof}
First suppose \(f=\sum_b p_b(t)x^b\). Its values at integer spins
are \(\sum_b p_b(n)\alpha_b^n\), where \(\alpha_b=q^{2b}\).
The \(\alpha_b\) are distinct since \(q\) is not a root of unity.
Let \(T\) act on sequences by \((Ts)(n)=s(n+1)\). Then
\[
(T-\alpha_c)\bigl(p_b(n)\alpha_b^n\bigr)
=\alpha_b^n\bigl(\alpha_b p_b(n+1)-\alpha_c p_b(n)\bigr).
\]
For \(c=b\) this lowers the degree of the polynomial factor.
For \(c\ne b\) it preserves the degree and multiplies the leading
coefficient by \(\alpha_b-\alpha_c\).
If \(p_b\ne0\), applying
\[
\prod_{\substack{c\ne b\\p_c\ne0}}
(T-\alpha_c)^{\deg p_c+1}
\]
kills every term except the \(b\)-th one and leaves its polynomial
factor nonzero. The resulting sequence cannot vanish for all large
\(n\). Thus all \(p_b\) are zero.

Now suppose a nonzero Laurent polynomial \(f=\sum_m f_m(t,x)r^m\) vanishes at all sufficiently large integer spins. Choose such an \(f\) with the fewest nonzero terms in \(r\). There are at least two terms, since \(r\) has nonzero values and a single term reduces to the preceding case. At the finite spin points, the shift \(n\mapsto n+1\) sends
\[
(t,x,r)\longmapsto(t+1,q^2x,ar),
\qquad a=q^{-4}x^{-2}.
\]
Writing \(\sigma g(t,x)=g(t+1,q^2x)\), the shifted polynomial is
\[
f'=\sum_m a^m(\sigma f_m)r^m.
\]
Choose \(\ell\) with \(f_\ell\ne0\). The combination
\(f_\ell f'-a^\ell(\sigma f_\ell)f\) still vanishes at large spins, and its \(r^\ell\)-th term cancels. Since \(f\) was chosen to have the fewest nonzero terms in \(r\), the combination is identically zero. Comparing coefficients at another index \(m\) with \(f_m\ne0\) gives
\[
\frac{\sigma g}{g}=a^{\ell-m},
\qquad g=\frac{f_m}{f_\ell}.
\]
The substitution \((t,x)\mapsto(t+1,q^2x)\) preserves the lowest power of \(x\) in the Laurent expansion of \(g\) at \(x=0\). Hence \(\sigma g/g\) has order zero at \(x=0\), and taking orders in the displayed identity gives \(0=-2(\ell-m)\), a contradiction.
\end{proof}

\section{Proof of tensor product decompositions of polarized modules}
\label{decprooof}
Here we prove Theorem~\ref{thm:polarized-completed-product}.
\begin{proof}
\renewcommand{\thesubsubsection}{Step~\arabic{subsubsection}}
We decompose \(T_{N,M}\) and pass to the inverse limit for each fixed \(k\).

\subsubsection{Reduction to pairs of spins}
The idempotents \(\delta_a^x\delta_b^y\) of
\(A_{N,M}\simeq\mathbb C^{J_N\times J_M}\) give
\[
 T_{N,M}
 =\mathsf P_{\varepsilon,N}(x)\otimes_{\mathbb C}
  \mathsf P_{\eta,M}(y)
 =\bigoplus_{(a,b)\in J_N\times J_M}W_{a,b},
\]
where
\[
 W_{a,b}:=\delta_a^x\delta_b^y T_{N,M}
 \simeq\wt{V}_{a,\varepsilon}\otimes_{\mathbb C}\wt{V}_{b,\eta}.
\]
By Section~\ref{thecompp}, the coproduct preserves each \(W_{a,b}\).
Fix \(a,b\) and put
\(m=2a\), \(n=2b\), and \(L=\min(m,n)\).

\subsubsection{The Casimir spectral problem}
We solve the equation
\begin{equation*}
 \Delta(C)v=\tau v,\qquad v\in T_{N,M},\quad \tau\in A_{N,M},
\end{equation*}
on \(W_{a,b}\), where \(\tau\) acts by the scalar \(\tau(a,b)\).
For \(0\leq k\leq L\), put \(s=s_k=a+b-k\). The vectors
\(e^a_{a-i}\otimes e^b_{b-r}\) of weight \(s\) satisfy \(i+r=k\),
and those of weight \(s+1\) satisfy \(i+r=k-1\). Since \(k\leq L\),
the two weight spaces have dimensions \(k+1\) and \(k\), respectively.
Hence there is a nonzero vector \(h_k\) of weight \(s\) killed
by \(\Delta(E)\). The identity
\[
 \Delta(E)\Delta(F)^i h_k
 =[i]_q[2s-i+1]_q\,\Delta(F)^{i-1}h_k,\qquad i\geq1,
\]
shows that \(\Delta(F)^i h_k\ne0\) for \(0\leq i\leq2s\).
By~\eqref{cas} and the centrality of \(C\), all these vectors have Casimir
eigenvalue \(\tau_s=[s+\tfrac12]_q^2\).

For distinct spins \(s,s'\) in this list,
\[
 \tau_s-\tau_{s'}=[s-s']_q[s+s'+1]_q\ne0,
\]
since \(q\) has infinite multiplicative order. The vectors in each
string have distinct weights, and different strings have distinct
Casimir eigenvalues. They therefore form a basis of \(W_{a,b}\), since
\[
 \sum_{k=0}^L(2s_k+1)=(m+1)(n+1)=\dim W_{a,b}.
\]
Each string thus spans its Casimir eigenspace. Since weight \(-s-1\)
is absent from this eigenspace, \(\Delta(F)^{2s+1}h_k=0\).
Hence the eigenspace is a copy of \(V_s\) over \(U_q(\mathfrak{sl}_2)\).

\subsubsection{Construction of the Casimir projectors}
Define \(\Pi_k^{N,M}\) on each \(W_{a,b}\) by
\begin{equation}\label{eq:polarized-finite-projector}
 \left.\Pi_k^{N,M}\right|_{W_{a,b}}
 =
 \begin{cases}
 \displaystyle
 \prod_{\substack{0\leq r\leq L\\r\ne k}}
 \frac{\Delta(C)-\tau_{s_r}}{\tau_{s_k}-\tau_{s_r}},
     &0\leq k\leq L,\\[6pt]
 0,  &k>L.
 \end{cases}
\end{equation}
The polynomial in~\eqref{eq:polarized-finite-projector} takes the
value \(1\) at \(\tau_{s_k}\) and \(0\) at every other eigenvalue.
Consequently, on \(T_{N,M}\),
\[
 \Pi_k^{N,M}\Pi_r^{N,M}=\delta_{kr}\Pi_k^{N,M},
 \qquad
 \sum_{k=0}^{\min(N,M)-1}\Pi_k^{N,M}=\mathrm{Id}.
\]
Since \(\theta(C)=C\), the projectors commute with \(\Delta(w)\).
Their images are therefore \(\wUq\)-submodules. The formula on
\(W_{a,b}\) is independent of \(N,M\), so the projectors commute
with all projections to smaller quotients.

\subsubsection{The Weyl signs}
Fix \(0\leq k\leq L\) and write \(s=s_k\). It remains to determine
which of the two actions~\eqref{fdw} occurs on \(V_s\).
The projector \(\Pi_k^{N,M}\) identifies
\(W_{a,b}/(\Delta(C)-\tau_s)W_{a,b}\) with the eigenspace of
\(\tau_s\). Choose a \(U_q(\mathfrak{sl}_2)\)-isomorphism of this
eigenspace with \(V_s\) and denote the resulting quotient map by
\(\pi_k:W_{a,b}\to V_s\). To normalize \(\pi_k\), put
\[
 z_{i,r}=F^{(i)}e_a^a\otimes F^{(r)}e_b^b,\qquad
 F^{(i)}=\frac{F^i}{[i]_q!},\qquad E^{(i)}=\frac{E^i}{[i]_q!},
\]
and write \(\pi_k(z_{i,k-i})=d_i e_s^s\). The vector
\(z_{i,k-1-i}\) has weight \(s+1\), so its image under \(\pi_k\)
is zero. Expanding \(\pi_k\Delta(F)z_{i,k-1-i}=0\) gives
\[
 [i+1]_q d_{i+1}=-q^{-m+2i}[k-i]_q d_i,\qquad 0\leq i<k.
\]
Since the \(z_{i,k-i}\) span the weight-\(s\) subspace,
surjectivity of \(\pi_k\) and the recurrence imply \(d_0\ne0\).
Choosing \(d_0=1\) gives \(d_k=(-1)^k q^{-mk+k(k-1)}\).

Put \(\delta=a-b\) and consider the two mixed endpoint vectors
\[
 u=e_a^a\otimes e_{-b}^b,\qquad
 u'=e_{-a}^a\otimes e_b^b.
\]
By~\eqref{fd} and the coproduct formula for \(E\),
\[
 \Delta(E^{(n-k)})u=z_{0,k},\qquad
 \Delta(E^{(m-k)})u'=q^{n(m-k)}z_{k,0}.
\]
Since \(s-\delta=n-k\), \(s+\delta=m-k\), and
\(E^{(s-\mu)}e_\mu^s=e_s^s\), applying \(\pi_k\) gives
\begin{equation}\label{eq:polarized-mixed-extremes}
 \pi_k(u)=e_\delta^s,\qquad
 \pi_k(u')=(-1)^k q^{c_s-c_a-c_b+2ab}e_{-\delta}^s.
\end{equation}
Here \(n(m-k)-mk+k(k-1)=c_s-c_a-c_b+2ab\).

By~\eqref{fdw}, \(w\otimes w\) sends \(u'\) to a scalar multiple
of \(u\). Since \(Ee_a^a=Fe_{-b}^b=0\), only the Cartan factor of
\(\mathcal R^{-1}\) contributes on \(u\), giving
\(\mathcal R^{-1}u=q^{2ab}u\). Thus~\eqref{defw} yields
\[
 \Delta(w)u'=\varepsilon\eta(-1)^{-\delta}
 q^{-c_a-c_b+2ab}u.
\]
Let \(\sigma\) be the Weyl sign on the quotient. Substituting
\eqref{eq:polarized-mixed-extremes} and~\eqref{fdw} into
\(\pi_k\Delta(w)u'=w\pi_k(u')\) gives
\(\sigma(-1)^k=\varepsilon\eta\). Hence the \(k\)-th eigenspace
is isomorphic to \(\wt{V}_{a+b-k,\eta_k}\), where
\(\eta_k=\varepsilon\eta(-1)^k\).

\subsubsection{Passage to the completed polarized modules}
For fixed \(k\), the image of \(\Pi_k^{N,M}\) has one summand
\(\wt{V}_{a+b-k,\eta_k}\) for each pair \((a,b)\in J_N\times J_M\)
with \(2a,2b\geq k\). Its support idempotent is therefore the image
of \(e_k=p_k^x p_k^y\) in \(A_{N,M}\). A coefficient
\(f\in\widehat B_z\) acts on this summand by \(f(a+b-k)\).
By~\eqref{eq:polarized-completed-pullback}, collecting the normalized
quotient maps for each \(k\) gives an \(A_{N,M}\)-linear isomorphism
of \(\wUq\)-modules
\[
 T_{N,M}\simeq
 \bigoplus_{0\leq k<\min(N,M)}
 e_{N,M}\mathsf P_{\eta_k}(xyq^{-2k}).
\]
On \(W_{a,b}\), the inverse sends \((v_k)_{k=0}^L\) to
\(\sum_{k=0}^L\iota_k(v_k)\), where \(\iota_k\) inverts \(\pi_k\)
on the eigenspace of \(\tau_{s_k}\).

The normalization \(d_0=1\) is the same in every quotient containing
\(W_{a,b}\). Hence the isomorphisms and their inverses commute with
the projections. Passing to the inverse limit gives
\[
 \mathsf P_\varepsilon(x)\widehat\otimes_{\mathbb C}\mathsf P_\eta(y)
 \simeq\prod_{k\geq0}\mathsf P_{\varepsilon\eta(-1)^k}(xyq^{-2k}).
\]
Each \(T_{N,M}\) involves finitely many triples \((a,b,k)\), and
every finite set of admissible triples occurs in some \(T_{N,M}\).
Thus the topology on the right is the product topology.
On the support of the \(k\)-th factor, \(\Delta(C)\) acts by
\([t_x+t_y-k+\tfrac12]_q^2\).

\subsubsection*{Restriction to the diagonal}
Take \(\eta=\varepsilon\) and \(M=N\). Balancing over \(B/I_N\)
identifies the two actions of each \(\delta_a\). Since
\(\delta_a\delta_b=0\) for \(a\ne b\), we obtain
\[
 \mathsf P_{\varepsilon,N}(x)\otimes_{B/I_N}
 \mathsf P_{\varepsilon,N}(x)
 \simeq\bigoplus_{a\in J_N}W_{a,a}.
\]
On \(W_{a,a}\), the projectors~\eqref{eq:polarized-finite-projector}
give spin \(2a-k\) and Weyl sign \(\varepsilon^2(-1)^k=(-1)^k\).
The diagonal coefficient map \(d^*f(a)=f(a,a)\) sends \(e_k\) to
\(p_k^2=p_k\) and \(t_x+t_y-k\) to \(2t_x-k\).
Only \(k<N\) occur. Passing to the inverse limit
in~\eqref{eq:polarized-rectangle-limit} gives
\[
 \mathsf P_\varepsilon(x)\widehat\otimes_{\widehat B}
 \mathsf P_\varepsilon(x)
 \simeq\prod_{k\geq0}\mathsf P_{(-1)^k}(x^2q^{-2k})
\]
with the product topology.
\end{proof}

\subsubsection*{Injectivity of the completion map}
We prove the assertion of Section~\ref{thecompp} that
\(\ker(T\to\widehat T)=\bigcap_{\boldsymbol N}K_{\boldsymbol N}=0\).

Suppose first that all factors have argument \(x\) and are balanced
over \(B_x\). Write
\(v\in\bigcap_N K_N\) as a \(B_x\)-linear combination of distinct
tensor monomials in the endpoint generators of depths at most \(h\).
For \(2j>2h\) these monomials are independent by~\eqref{pends}.
Since every spin component of \(v\) vanishes, its coefficients are
supported on \(2j\leq2h\). Thus \(v=(1-p_{2h+1}^x)v=0\), the last
equality following from \(v\in K_{2h+1}\).

In general, group the factors with argument \(x_a\) into a balanced
tensor product \(T_a\). Every \(v\in T\) lies in \(\bigotimes_a U_a\)
for finite-dimensional \(\mathbb C\)-subspaces \(U_a\subseteq T_a\).
By the preceding case, \(U_a\cap p_N^{x_a}T_a\) decreases to zero,
hence vanishes for some \(N_a\). Tensoring the resulting injections
\(U_a\hookrightarrow T_a/p_{N_a}^{x_a}T_a\) over \(\mathbb C\)
embeds \(\bigotimes_a U_a\) in \(T_{\boldsymbol N}\), as required.

\section{Proofs of properties of the link invariant $Z_{\mathcal P}$}
\label{app:pol_proofs}

\begin{proof}[Proof of Proposition~\ref{prop:pol_finite}]
At each tuple of spins the crossings, extrema and twists
specialize to the corresponding finite-dimensional maps,
independently of the Weyl signs. The spin evaluations separate
$\widehat B^{(d)}$, proving the first two assertions.

Put
\[
    T_k(x)=\prod_{r=0}^{k-1}(x-q^r).
\]
The matrix $(T_k(q^m))_{0\leq m,k<n}$ is lower triangular
with nonzero diagonal. In the quotient retaining $2j_i<n_i$
for every $i$, only the terms with $k_i<n_i$
in~\eqref{eq:pol_newton} contribute.
The evaluation matrix is the tensor product of the
corresponding triangular matrices. Increasing the $n_i$
preserves the coefficients already determined. Passing to
the inverse limit gives existence and uniqueness.

Set all arguments except $x_i$ equal to $1$. The corresponding
components carry the trivial representation and may be removed.
If the expansion on this axis terminated, a polynomial
$P(x)\in\mathbb C[x]$ would represent the remaining knot of
framing $w$.

Put $t=q^{1/2}$. By Habiro's expansion
\cite[(6.5)]{Habiro08} and the framing correction,
\[
    P(q^{N-1})=t^{w(N^2-1)}[N]_q
    \sum_{k=0}^{N-1}a_k(Q)
    \prod_{r=1}^k(Q^N+Q^{-N}-Q^r-Q^{-r}),
\]
where $a_k\in\mathbb Z[Q^{\pm1}]$ are independent of $N$.

Adjoin the coefficients of $P$ to
$\mathbb Z[t^{\pm1},(q-q^{-1})^{-1}]$.
The resulting domain is of finite type over $\mathbb Z$.
Its maximal ideals have finite residue fields and intersect
in zero~\cite[Tags 00GB and 00GC]{StacksJac}.

Fix $N\geq1$. Modulo each maximal ideal choose $M>N$ such
that $t^{M+N}=1$. Then the framing factors agree,
$[M]_q=-[N]_q$ and $Q^M=Q^{-N}$. Every additional summand
for $M$ vanishes at the factor $r=N$. Hence
\[
    P(q^{-N-1})=-P(q^{N-1})
\]
modulo every maximal ideal and therefore over $\mathbb C$.
Since $q$ has infinite order,
\[
    P(q^{-1}z)+P(q^{-1}z^{-1})=0
\]
as a Laurent polynomial in $z$. Comparing coefficients gives
$P=0$, whereas $P(1)=1$.
\end{proof}

\begin{proof}[Proof of Proposition~\ref{prop:pol_mmr}]
Apply the Melvin--Morton--Rozansky theorem and Rozansky's
rationality theorem~\cite{BNG96,Roz98} to $J_{K,N}$.
The square of the Alexander--Conway variable in~\cite{Roz98}
is
\[
    (U-U^{-1})^2=X+X^{-1}-2.
\]
After replacing $Q-1$ by $e^\hbar-1$, the coefficient of
$\hbar^j$ involves only orders $i\leq j$. Bringing these terms
to the common denominator $\Delta_K(X)^{2j+1}$ gives
\eqref{eq:pol_mmr}. Regularity at $X=1$ follows from
$\Delta_K(1)=1$.

For uniqueness put $X=e^u$ in the difference of two
solutions of~\eqref{eq:pol_interpolation}.
This gives a series in $\mathbb Q[[u,\hbar]]$.
If its first nonzero homogeneous part were $H(u,\hbar)$,
then
\[
    H(N,1)=0,\qquad N\geq1,
\]
which is impossible. Since Taylor expansion at $X=1$
is injective on rational functions regular there, the
two solutions coincide.

The same argument applies to any infinite set of positive
integers and to the substitutions $U=e^{N\hbar/2}$,
with $H(N/2,1)$ in place of $H(N,1)$.

Conversely, \eqref{eq:pol_interpolation} recovers each
$J_{K,N}(e^\hbar)$. The map $f(Q)\mapsto f(e^\hbar)$
is injective on Laurent polynomials. Thus we recover every
$J_{K,N}$ and hence $Z_{\mathcal P}(K)$ by
\eqref{eq:pol_newton}.
\end{proof}

\begin{proof}[Proof of Theorem~\ref{thm:polarized_GM_general}]
By Theorem~\ref{thm:pol_reconstruction}, the functional
$Z_{\mathcal P}(K)$ and the complete asymptotic expansion
of $F_K$ at $Q=1$ determine one another. Injectivity
of the asymptotic expansion recovers each coefficient
$f_{K,m}$ uniquely.

The injectivity assumption is automatically satisfied
for Laurent polynomials in $Q$ and, more generally,
for rational functions regular at $Q=1$.
For arbitrary $q$-series this assumption is essential.
Indeed, the series
\[
    F_K(U^2,Q),\qquad
    \bigl(1+Q(Q;Q)_\infty\bigr)F_K(U^2,Q)
\]
have identical asymptotic expansions at $Q=1$ and
satisfy the same homogeneous $q$-difference equations
in $U$, since
\[
    0<(Q;Q)_\infty
    \leq\prod_{k=1}^n(1-Q^k)
    \leq n!(1-Q)^n,
    \qquad 0<Q<1,\quad n\geq1.
\]
\end{proof}

\begin{proof}[Proof of Theorem~\ref{thm:pol_reconstruction}]
For $R\in\mathbb Q(U)$ put
\[
    \mathcal E(R)=\frac12(\iota_0R+\iota_\infty R).
\]
This map is injective. Indeed, if $\iota_0R=-\iota_\infty R$,
then the support of $\iota_0R$ is bounded on both sides.
Hence $R$ is a Laurent polynomial, so
$\iota_0R=\iota_\infty R$ and $R=0$.

Apply $\mathcal E$ coefficientwise in $\hbar$.
From $\mathcal E(Y_K)$ we recover $Y_K$ and then
$J_K^{\mathrm{MMR}}(U^2,\hbar)$ by division by $U-U^{-1}$.
The first assertion follows from Proposition~\ref{prop:pol_mmr}.

The injectivity of $f(Q)\mapsto f(e^\hbar)$ on Laurent
polynomials gives uniqueness of the lift coefficientwise
in $U$. Moreover, since
\[
    Y_K(U^{-1},\hbar)=-Y_K(U,\hbar),
\]
we have
\[
    (\iota_\infty Y_K)(U,\hbar)
    =-(\iota_0Y_K)(U^{-1},\hbar).
\]
Consequently, whenever the lift exists,
\[
        \mathcal E(Y_K)
        =\frac{(\iota_0Y_K)(U,\hbar)
                -(\iota_0Y_K)(U^{-1},\hbar)}{2}=\frac{\widetilde Y_K(U,e^\hbar)
                -\widetilde Y_K(U^{-1},e^\hbar)}{2}.
\]
This proves the second assertion.
\end{proof}

\begin{proof}[Proof of Proposition~\ref{prop:pol_ann}]
For all sufficiently large $N$ we have
\[
    (P Y_K)(e^{N\hbar/2},\hbar)
    =\left.(PY)_N\right|_{q=e^{\hbar/2}}.
\]
Indeed, $L^s$ replaces $N$ by $N+s$.
The coefficients of $P Y_K$ remain regular at $U=1$.
The uniqueness argument in Proposition~\ref{prop:pol_mmr}
and injectivity of $f(q)\mapsto f(e^{\hbar/2})$ on Laurent
polynomials give the equivalence of eventual vanishing
of $PY$ and $P Y_K=0$.

Both Laurent expansions commute with multiplication by $U$
and with $U\mapsto e^{\hbar/2}U$. Under the latter substitution
each monomial $U^m$ acquires the factor $e^{m\hbar/2}$.
Thus
\[
    \iota_0(P Y_K)=P(\iota_0Y_K),\qquad
    \mathcal E(P Y_K)=P\bigl(\mathcal E(Y_K)\bigr).
\]
Both $\iota_0$ and $\mathcal E$ are injective.

If a lift exists, applying $P$ to the lift or to its
antisymmetrization gives Laurent polynomials in $q$ at
each power of $U$. Substitution of $q=e^{\hbar/2}$
therefore gives the remaining equivalences.
\end{proof}

\subsection{Comparison with the Gukov--Manolescu series}
\label{app:GM}

We prove Proposition~\ref{prop:pol_GM}. In both examples
we derive the lift from the functional of
Section~\ref{sec:polarized_functional} and then compare its
coefficients with~\cite{GM}. We retain
$U=qx$, $X=U^2$, $Q=q^2$.

\subsubsection{The right-handed trefoil}

Put $Y_0=0$. Separating the zeroth summand in
\eqref{eq:polarized_trefoil} at $x=q^N$ and shifting the
summation index by one gives
\[
    Y_{N+1}
    =q^{-3N}(q^{2N+1}-q^{-2N-1})-q^{-6N-3}Y_N.
\]
Equivalently,
\[
    Y_N=-Qq^N+Q^2q^{5N}-q^{6N+3}Y_{N+1},
    \qquad N\geq0.
\]
By the uniqueness argument in
Proposition~\ref{prop:pol_mmr}, with $q=e^{\hbar/2}$,
\[
    Y_{3_1}(U,\hbar)
    =-QU+Q^2U^5-q^3U^6 Y_{3_1}(qU,\hbar).
\]
Expand at $U=0$ and iterate. After $\ell$ steps the
remainder is
\[
    (-1)^\ell q^{3\ell^2}U^{6\ell}
    (\iota_0Y_{3_1})(q^\ell U,\hbar).
\]
It tends to zero $U$-adically in each degree of $\hbar$,
since only finitely many coefficients of $\iota_0Y_{3_1}$
in $\hbar$ contribute to a given degree, each with a lower
bound on the powers of $U$. Thus the lift is
\[
    \widetilde Y_{3_1}(U,Q)=
    \sum_{\ell\geq0}(-1)^\ell U^{6\ell}
    \left(
        -Q^{(3\ell^2+\ell+2)/2}U+
        Q^{(3\ell^2+5\ell+4)/2}U^5
    \right).
\]
Separating even and odd $\ell$ gives
\[
    \frac{\widetilde Y_{3_1}(U,Q)
          -\widetilde Y_{3_1}(U^{-1},Q)}2
    =\frac Q2\sum_{\substack{m>0\\(m,6)=1}}
    \varepsilon_m Q^{(m^2-1)/24}(U^m-U^{-m}),
\]
where
\[
    \varepsilon_m=
    \begin{cases}
        -1,&m\equiv\pm1\pmod{12},\\
         1,&m\equiv\pm5\pmod{12}.
    \end{cases}
\]
This is $F_{3_1}(U^2,Q)$ by~\cite[(122)--(123)]{GM}.

The quadratic exponents allow the substitutions
$U=q^{\pm N}$ in $\mathbb Q((q))$.
Put $T_N=\widetilde Y_{3_1}(q^N,Q)$ for $N\in\mathbb Z$.
Reindexing the sum shows that $T_N$ satisfies the recurrence
for $Y_N$ at every integer $N$. Replacing $N$ by $-N-1$
shows that $-T_{-N}$ satisfies the same recurrence.
Their average vanishes at $N=0$, so
\[
    F_{3_1}(Q^N,Q)
    =\frac{T_N-T_{-N}}2
    =Y_N
    =(q^N-q^{-N})J_{3_1,N}(Q),
    \qquad N\geq1.
\]

\subsubsection{The figure-eight knot}

Define rational functions $s_k(X)$, $k\in\mathbb Z$, by
\[
    s_0(X)=\frac1{1-X},\qquad
    \frac{s_{k+1}(X)}{s_k(X)}
    =\frac{X}{(1-Q^{k+1}X)(1-Q^{-k-1}X)}.
\]
For $k\geq0$ we have
\[
    \begin{aligned}
        s_k(X)
        &=\frac{X^k}
        {\displaystyle\prod_{j=-k}^k(1-Q^jX)},\\
        -s_{-k-1}(X)
        &=(1-X^{-1})
        \prod_{j=1}^k(X+X^{-1}-Q^j-Q^{-j}).
    \end{aligned}
\]
By~\eqref{eq:polarized_figeight},
\[
    q^{-N}Y_N=-\sum_{k<0}s_k(Q^N).
\]
The sum terminates because the product vanishes at $j=N$.
We shall show that the terms with $k\geq0$ give the lift.

\subsubsection{The difference equation}

Put
\[
    S(X,Q)=\sum_{k\geq0}s_k(X),
\]
expanding at $X=0$. This sum is well defined since $s_k$
has order $k$.

Consider the operator
\[
    \begin{aligned}
        (\mathcal Lg)(X)
        &=X^2(1-QX^2)g(X/Q)+b(X)g(X)
          +QX^2(Q-X^2)g(QX),\\
        b(X)
        &=(1-X^2)\big((1+Q^2)X^2-QX^4+QX^3+QX-Q\big),
    \end{aligned}
\]
and put
\[
    W(X)=(Q-X^2)(X^2-1)(QX^2-1),\qquad
    H(X)=\frac{W(X)}{1-X}.
\]
For $t=Q^k$ we have
\[
    \frac{s_k(X/Q)}{s_k(X)}
    =\frac{1-Xt}{t-X/Q},
    \qquad
    \frac{s_k(QX)}{s_k(X)}
    =\frac{t-X}{1-QXt}.
\]
Substitution gives
\[
    \mathcal L s_k=W(X)(s_{k+1}-s_k),
    \qquad k\in\mathbb Z.
\]
Summing over $k\geq0$, we obtain
\[
    \mathcal L S
    =W(X)\sum_{k\geq0}(s_{k+1}-s_k)
    =-W(X)s_0(X)
    =-H(X).
\]
Summing over $k<0$ with the opposite sign gives the
same equation for $q^{-N}Y_N$ at $X=Q^N$, $N\geq2$,
since all three sums terminate.

By~\eqref{eq:pol_mmr},
\[
    \frac{Y_{4_1}(U,\hbar)}{U}
    =(1-X^{-1})J_{4_1}^{\mathrm{MMR}}(X,\hbar)
\]
has rational coefficients in $X$, regular at $X=1$.
The uniqueness argument in
Proposition~\ref{prop:pol_mmr} gives
\[
    \mathcal L(Y_{4_1}/U)=-H,\qquad Q=e^\hbar.
\]
Modulo $\hbar$, $\mathcal L$ is multiplication by a
polynomial with constant term $-1$. Hence its kernel on
$\mathbb Q((X))[[\hbar]]$ is zero, as is seen by
considering the lowest nonzero degree of $\hbar$.

Expanding $Y_{4_1}/U$ at $X=0$ and using uniqueness
now gives
\[
    (\iota_0Y_{4_1})(U,\hbar)=U S(U^2,e^\hbar).
\]

\subsubsection{Comparison of coefficients}

By the $q$-binomial theorem, for $0\leq k\leq r$,
\[
    \begin{aligned}
        [X^r]s_k(X)
        &=[X^{r-k}]
        \prod_{j=-k}^k(1-Q^jX)^{-1}\\
        &=Q^{-k(r-k)}
        \frac{(Q;Q)_{r+k}}{(Q;Q)_{2k}(Q;Q)_{r-k}}\\
        &=\begin{bmatrix}r+k\\2k\end{bmatrix}_q.
    \end{aligned}
\]
In particular, these coefficients belong to
$\mathbb Z[Q^{\pm1}]$. We have obtained the lift
\begin{equation}\label{eq:pol_fig_lift}
    \widetilde Y_{4_1}(U,Q)
    =U S(X,Q)
    =U\sum_{r\geq0}b_r(Q)X^r,
    \qquad
    b_r(Q)=\sum_{k=0}^r
    \begin{bmatrix}r+k\\2k\end{bmatrix}_q.
\end{equation}

For example,
\[
        \widetilde Y_{4_1}(U,Q)
        =U+2U^3+(Q^{-1}+3+Q)U^5+
        (2Q^{-2}+2Q^{-1}+5+2Q+2Q^2)U^7
        +O(U^9).
\]
For the inverted series and the coefficient formula see
also~\cite[Section~2]{Park21} and~\cite[(5.18)]{Svo25}.

To compare with~\cite[(173)]{GM}, eliminate the
inhomogeneous term in $\mathcal L S=-H$ at $QX$
and $Q^2X$. Write
\[
        \frac{
        H(Q^2X)(\mathcal L S)(QX)
        -H(QX)(\mathcal L S)(Q^2X)}
        {Q^3(Q^3X^2-1)^2}
        =\sum_{i=0}^3 C_i(X)S(Q^iX,Q)=0.
\]
After cancellation the $C_i$ are polynomials in $X$
of degree at most seven. Taking the coefficient of
$X^{r+7}$ gives
\[
    \sum_{j=0}^7
    \left(
        \sum_{i=0}^3 Q^{i(r+j)}[X^{7-j}]C_i(X)
    \right)b_{r+j}=0.
\]
Substituting the coefficients of $\mathcal L$ gives
\cite[(173)]{GM} with denominators cleared,
$m=2r+1$ and $f_{m+2j}=b_{r+j}$.
In particular, the coefficients of $b_r$ and $b_{r+7}$
are respectively
\[
    Q^{r+9}(1-Q^{r+1}),\qquad
    Q^{r+6}(Q^{r+7}-1).
\]
The latter is nonzero.
Evaluating~\eqref{eq:pol_fig_lift} for $0\leq r\leq6$
gives the seven initial values of~\cite[p.~71]{GM}.
Thus $b_r=f_{2r+1}$ for every $r\geq0$ and
\[
        F_{4_1}(U^2,Q)
        =\frac12\sum_{r\geq0}b_r(Q)
        (U^{2r+1}-U^{-2r-1})=\frac{\widetilde Y_{4_1}(U,Q)
                -\widetilde Y_{4_1}(U^{-1},Q)}2.
\]

This proves the first equality of~\eqref{eq:pol_GM}
in both cases. For the second substitute $Q=e^\hbar$
coefficientwise and apply the identity for
$\mathcal E(Y_K)$ in the proof of
Theorem~\ref{thm:pol_reconstruction}.
That theorem and Proposition~\ref{prop:pol_ann} give
the remaining assertions.

\subsubsection{Convergence for the figure-eight knot}

The least $Q$-degree of the $k$-th summand of $b_r$
is $-k(r-k)$, with coefficient $1$. Hence
\[
    \operatorname{ord}_Q b_r
    =-\max_{0\leq k\leq r}k(r-k)
    =-\left\lfloor\frac{r^2}{4}\right\rfloor.
\]
At $U=q^N$ the $q$-order of
$b_r(q^2)(U^{2r+1}-U^{-2r-1})$ is
\[
    -2\left\lfloor\frac{r^2}{4}\right\rfloor
    -N(2r+1)
\]
for $N\geq1$. Thus the summands do not tend to zero
in $\mathbb Q((q))$.

Nevertheless, Theorem~\ref{thm:pol_reconstruction}
allows us to recover every finite color by passing
through the rational MMR expansion.

For $0<|Q|<1$ and $\epsilon=0,1$ we have
\[
    \lim_{n\to\infty}Q^{n(n+\epsilon)}b_{2n+\epsilon}(Q)
    =\frac{\displaystyle
    \sum_{\ell\in\mathbb Z}Q^{\ell(\ell-\epsilon)}}
    {(Q;Q)_\infty}\ne0.
\]
Indeed, put $r=2n+\epsilon$, $k=n+\ell$ in the product
formula for $[X^r]s_k$. Then
\[
        Q^{n(n+\epsilon)}b_{2n+\epsilon}(Q)=
        \sum_{\ell=-n}^{n+\epsilon}
        Q^{\ell(\ell-\epsilon)}
        \frac{(Q;Q)_{3n+\epsilon+\ell}}
        {(Q;Q)_{2n+2\ell}(Q;Q)_{n+\epsilon-\ell}}.
\]
The quotient of products is uniformly bounded and tends
to $1/(Q;Q)_\infty$ for each fixed $\ell$.
Apply dominated convergence and Jacobi's triple product.

Since $b_r(Q^{-1})=b_r(Q)$, the radius of convergence
of $S(X,Q)$ in $X$ is zero for every $Q\ne0$
with $|Q|\ne1$.

For $t=|Q|\in(0,1)$, summing the rational functions
$s_k$ before expanding gives
\[
    S_{\rm an}(X,Q)
    =\frac1{1-X}\sum_{k\geq0}
    \frac{(-1)^kQ^{k(k+1)/2}}
    {(QX;Q)_k(Q/X;Q)_k}.
\]
The denominator products converge locally uniformly
to nonzero limits off $Q^{\mathbb Z}$ in
$\mathbb C^\times$. Cancelling the single possible
pole factor near each point of $Q^{\mathbb Z}$ gives
a locally normally convergent series. Thus $S_{\rm an}$
is meromorphic on $\mathbb C^\times$.

For $R\geq1$, $0<|X|\leq\rho<1$ and
$|1-Q^{-j}X|\geq\delta>0$ for all $j\geq1$, we have
\[
    \left|
    S_{\rm an}(X,Q)-\sum_{r=0}^{R-1}b_r(Q)X^r
    \right|
    \leq C_{t,\rho,\delta}\,
    t^{-\lfloor R^2/4\rfloor}|X|^R.
\]
Indeed, products of consecutive factors $(1-Q^jX)^{-1}$
are uniformly bounded. Factors with $|Q^jX|\geq2$ have
modulus at most one, those with $|Q^jX|\leq1/2$ are
controlled by a geometric series, and only boundedly
many remain. Thus the tail $k\geq R$ is $O(|X|^R)$.

For $k<R$ put $m=R-k$. Grouping the geometric expansions
by their first $m$ indices gives the rational identity
\[
    \frac{s_k(X)-\displaystyle\sum_{r=k}^{R-1}
    ([X^r]s_k)X^r}{X^R}
    =
    \sum_{-k\leq j_1\leq\cdots\leq j_m\leq k}
    Q^{j_1+\cdots+j_m}
    \prod_{j=j_m}^k(1-Q^jX)^{-1}.
\]
By the $q$-binomial theorem with base $t$ its modulus
is at most
\[
    C_{t,\rho,\delta}\,
    \frac{t^{-km}}{(t;t)_\infty}.
\]
Finally,
\[
    \sum_{k=0}^{R-1}t^{-k(R-k)}
    =t^{-R^2/4}\sum_{k=0}^{R-1}t^{(k-R/2)^2}
    \leq C_t\,t^{-\lfloor R^2/4\rfloor},
\]
which proves the estimate.

\subsubsection{The Hopf link}

\begin{proposition}\label{prop:pol_hopf}
Let $H$ be the zero-framed Hopf link of linking number $+1$.
Put $U=qx$, $V=qy$. For $s=1,2$ the functional
$(q-q^{-1})^s Z_{\mathcal P}(H)$ admits no expansion
\[
    \sum_{j\geq j_0}\hbar^j R_j(U,V),
    \qquad j_0\in\mathbb Z,\quad R_j\in\mathbb Q(U,V),
\]
whose termwise specialization at $U=e^{M\hbar/2}$,
$V=e^{N\hbar/2}$ is defined and converges $\hbar$-adically
to the prescribed finite colors at $q=e^{\hbar/2}$,
even on a single ray $(M,N)=(an,bn)$, $n\geq1$, with
$a,b$ fixed positive integers.
\end{proposition}

\begin{proof}
Suppose that the indicated specialization exists on the
ray $(an,bn)$. Write
\[
    R_j(e^{az/2},e^{bz/2})=\sum_i c_{j,i}z^i.
\]
For each $r$, convergence at $n=1$ implies that only
finitely many $c_{j,r-j}$ are nonzero. Hence
\[
    [\hbar^r]\sum_{j\geq j_0}\hbar^j
    R_j(e^{an\hbar/2},e^{bn\hbar/2})
    =\sum_{j\geq j_0}c_{j,r-j}n^{r-j}
\]
is a Laurent polynomial in $n$ of degree at most $r-j_0$.

By~\eqref{eq:polarized_hopf} the two required values are
\[
    2\sinh(abn^2\hbar/2),\qquad
    4\sinh(\hbar/2)\sinh(abn^2\hbar/2).
\]
The coefficient of $\hbar^r$ has degree $2r$ for odd $r$
in the first expression and $2r-2$ for even $r\geq2$ in
the second. Both contradict the bound for arbitrarily
large $r$.
\end{proof}

The obstruction in Proposition~\ref{prop:pol_hopf} comes
from the linking of the two components. Indeed, by
\eqref{eq:polarized_hopf}, at $x=q^{M-1}$ and $y=q^{N-1}$
we have
\[
    (q-q^{-1})Z_{\mathcal P}(H)=q^{MN}-q^{-MN},
    \qquad
    q^{MN}=qxy\mathcal K_{0,0}(x,y)^2.
\]
Such linking factors occur explicitly in Rozansky's
generalization of the MMR expansion to links
\cite[Definition~1.7 and Corollary~1.8]{RozLinks}. Thus, this proposition does not forbid
the existence of multivariable Gukov--Manolescu series.
It indicates that extending the reconstruction procedure
to links requires accounting for the linking matrix.

\subsubsection{An obstruction to resummation}\label{ex:pol_whitehead}\label{app:mmr_obstruction}
Suppose that $\Delta_K(X)=1$. By~\eqref{eq:pol_mmr},
every coefficient of $\hbar$ in $Y_K(U,\hbar)$ is an
antisymmetric Laurent polynomial in $U$. Consequently,
a common lower bound on the powers of $U$ implies a common
upper bound. Thus, for some $D\geq0$, we would have
\[
    Y_K(U,\hbar)=\sum_{m=-D}^{D}c_m(\hbar)U^m,
    \qquad c_m(\hbar)\in\mbb{Q}[[\hbar]].
\]
By~\eqref{eq:pol_interpolation}, specializing $U=q^N$
and $q=e^{\hbar/2}$ gives
\[
    Y_N=\sum_{m=-D}^{D}c_m(\hbar)q^{mN}.
\]
Consequently, with $L$ as in Proposition~\ref{prop:pol_ann},
\[
    \prod_{m=-D}^{D}(L-q^m)Y=0.
\]
Indeed, this identity holds after substituting
$q=e^{\hbar/2}$, and the substitution is injective on
Laurent polynomials in $q$.
Since the recurrence is monic in $L$ with Laurent
polynomial coefficients independent of $N$, the difference
between the maximal and minimal degrees of $Y_N$, and hence
of $J_{K,N}(Q)$, grows at most linearly in $N$.

Consider now the untwisted negative Whitehead double
$K=W_-(T_{2,-5})$. Its Alexander polynomial is trivial,
whereas by~\cite[(7.1), arXiv version]{BMT} the difference
between the maximal and minimal degrees of its colored
Jones polynomial grows quadratically in $N$. Dividing by
the quantum dimension changes this difference by only
$O(N)$. Hence the powers of $U$ occurring in $\iota_0Y_K$ admit
no common lower bound. In particular, enlarging the
coefficient ring in~\eqref{eq:pol_lift} cannot remove
this problem.

In particular, $W_-(T_{2,-5})$ admits no nice inversion
datum in the sense of~\cite[Section~2.1]{ParkSkeins}.
Indeed, applying~\cite[Theorem~B]{ParkSkeins} with the
empty link as defect would give a Laurent series in $U$
with a common lower bound.

\section{Proof of invariance of $\tau_{\mc{P}}$ under Kirby moves}
\label{app:polarized_kirby}
Here we prove Theorem~\ref{thm:polarized_surgery}. We use the notation of Section~\ref{sec:polarized_surgery}.

\subsection{The two closures}

Let $\check K\sqcup\check L$ be obtained from $K\sqcup L$
by sliding a component of $K\sqcup L$ over a different
component $K_i$ of $K$. Denote the colors of the sliding
component and of $K_i$, respectively, by
\[
    A=\msf{P}_\eps(x),\qquad B=\msf{P}_\eta(y),
\]
where $y=y_i$ and $x$ is one of the remaining arguments.
Put
\[
    f(x,y)=Z_{\mc{P}}(K\sqcup L),\qquad
    \check f(x,y)=Z_{\mc{P}}(\check K\sqcup\check L).
\]
We shall show that $[1]_{q,y}(f-\check f)$ is a finite
difference in $y$. By Definition~\ref{def:surgery_kirby}
this gives $\Omega_y f=\Omega_y\check f$, leaving all the
other arguments free.

By~\eqref{eq:ribbon_dual}, reversing the orientation of a
surgery component changes only the Weyl sign at each spin.
By Proposition~\ref{prop:pol_finite} this preserves the
functional. Orient $K_i$ so that the parallel added to
the sliding component runs oppositely to $K_i$.

Cut the two ribbons at the ends of the band along which
the slide is performed. Denote by
\[
    T_C\colon A\otimes C\longrightarrow A\otimes C
\]
the morphism assigned to the complementary tangle when
the cut ribbon of $K_i$ is colored by $C$. Observe that
$T_C$ is natural in $C$. Indeed, for any morphism
$a\colon C\longrightarrow D$ of polarized modules we have
\[
    T_D(1_A\otimes a)=(1_A\otimes a)T_C
\]
by sliding the coupon $a$ along the cut ribbon, using
naturality of the braiding at the crossings
and~\eqref{eq:polarized_slide} at the turns.

Before the slide we close the two ribbons separately.
After the slide the new parallel follows the framing of
$K_i$ and, read in the direction of $K_i$, contributes
$A^\vee$. A cup and a cap join it to the sliding ribbon.
Thus, by~\eqref{eq:polarized_join} and
Section~\ref{sec:polarized_functional}, we obtain
\begin{gather}
    \begin{aligned}
        f(x,y)&=\operatorname{tr}_q(T_B),\\
        \check f(x,y)&=\operatorname{tr}_q\bigl(
        (\rev_A\otimes1_B)T_{A^\vee\otimes B}
        (\lcoev_A\otimes1_B)\bigr).
    \end{aligned}
    \label{eq:surgery_closures}\\[3pt]
    \includegraphics[width=.76\linewidth]
    {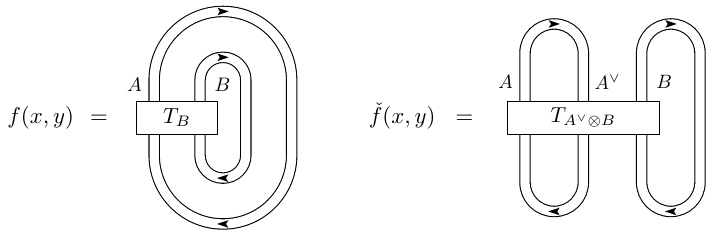}\notag
\end{gather}

To compare the two closures we use two presentations
of Section~\ref{fourpres}. Denote by $F_n$ the $n$-th
factor of $A\otimes B$ in
\eqref{eq:polarized-completed-decomposition} and by
$G_{2,n}$ the $n$-th factor of $A^\vee\otimes B$ in
the second mixed decomposition. We have
\[
\begin{aligned}
    z_n&=xyq^{-2n},&
    \dim_q F_n&=p_n^xp_n^y[1]_{q,z_n},\\
    \check z_n&=x^{-1}yq^{2n},&
    \dim_q G_{2,n}&=\mathbf{1}_{S_{2,n}}[1]_{q,\check z_n}.
\end{aligned}
\]

We use the second mixed decomposition because the $n$-th
factor of $A\otimes G_{2,n}$ is isomorphic to
$\mathbf{1}_{S_{2,n}}B$. Indeed, at spins $a,b$ of $A,B$
the factor $G_{2,n}$ has index $2a-n$ in the ordinary
decomposition of $A^\vee\otimes B$. By~\eqref{spinsign}
and~\eqref{eq:ribbon_dual} its spin and Weyl sign are
\[
    b-a+n,\qquad
    (-1)^{2a}\eps\eta(-1)^{2a-n}=\eps\eta(-1)^n.
\]
The condition $n\leq2\min(a,b-a+n)$ is equivalent to
$2(a-b)\leq n\leq2a$, defining $S_{2,n}$. On this support
the $n$-th factor of $A\otimes G_{2,n}$ has argument
$x\check z_n q^{-2n}=y$ and Weyl sign $\eta$.

We use~\eqref{eq:ribbon_products} over $\mbb{C}(q^{1/4})$.
By Theorem~\ref{thm:polarized-completed-product} the
decomposition of $A\otimes B$ is multiplicity free at
each pair of spins. Hence, by Schur's lemma,
\[
    T_B\psi_n=t_n(x,y)\psi_n,\qquad
    \pi_nT_B\psi_n=t_n(x,y)1_{F_n}.
\]
We extend $t_n$ by zero outside the support of $F_n$.
In the upper bases and their duals the crossings, turns
and twists are independent of the Weyl signs. Since the
simple $\Uq$-summands are also independent of these signs,
so is $t_n$.

Observe that $t_n$ is regular. Indeed, at each tuple of
spins the matrix of $T_B$ in the upper bases has entries
in $\mc{A}$ by~\eqref{eq:ribbon_crossing_entries}--%
\eqref{eq:ribbon_R_presentations} and~\eqref{eq:ribbon_weyl}.
For reversed ribbons we use the dual bases and bend the
ends as in Section~\ref{sec:ribbon_duality}. On its support
$t_n$ belongs to $\mbb{C}(q^{1/4})$ and satisfies the monic
characteristic polynomial of this matrix. Since $\mc{A}$
is a localization of a Laurent polynomial ring, it is
integrally closed. Thus $t_n\in\mc{R}_{d+m}$.

\begin{lemma}\label{lem:surgery_closures}
The two closures in~\eqref{eq:surgery_closures} are given by
\begin{equation}\label{eq:surgery_two_sums}
\begin{aligned}
    f(x,y)&=\sum_{n\geq0}(\dim_q F_n)t_n(x,y),\\
    \check f(x,y)&=\sum_{n\geq0}(\dim_q G_{2,n})
        t_n(x,\check z_n).
\end{aligned}
\end{equation}
In the second sum the substitution $y\mapsto\check z_n$
is made on $S_{2,n}$ and the term is extended by zero.
\end{lemma}

\begin{proof}
Both $F_n$ and $G_{2,n}$ are supported on $p_n^x$.
Thus only $n<N$ contribute modulo $I_N^x$.

For the first equality insert $\sum_{n\geq0}\psi_n\pi_n$
in the trace and use cyclicity and~\eqref{eq:polarized_orthogonality}.
\[
    f(x,y)=\sum_{n\geq0}\operatorname{tr}_q(\pi_nT_B\psi_n)
    =\sum_{n\geq0}t_n(x,y)\dim_q F_n.
\]
\[
    \includegraphics[width=.96\linewidth]
    {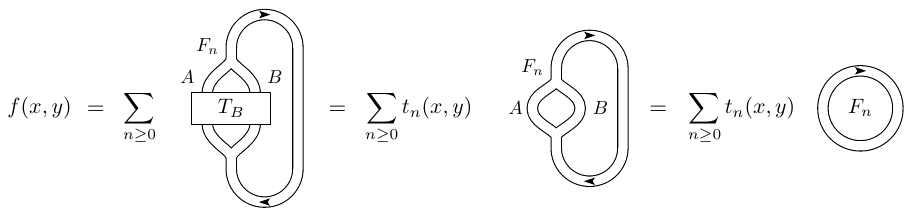}
\]
For the second equality apply~\eqref{eq:polarized_orthogonality}
to $A^\vee\otimes B$ and use naturality in the second color.
We obtain
\begin{gather*}
    T_{A^\vee\otimes B}
    =\sum_{n\geq0}(1_A\otimes\psi_{2,n})
    T_{G_{2,n}}(1_A\otimes\pi_{2,n}).\\[3pt]
    \includegraphics[width=.81\linewidth]
    {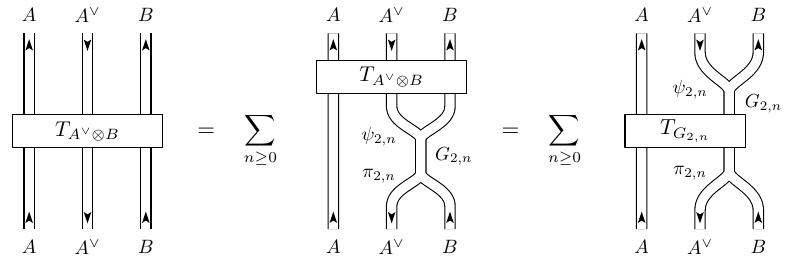}
\end{gather*}
By duality the projection $\pi_{2,n}$ corresponds to
the morphism
\[
    (1_A\otimes\pi_{2,n})(\lcoev_A\otimes1_B)
    \colon B\longrightarrow A\otimes G_{2,n}.
\]
It is nonzero at each point of $S_{2,n}$, since bending
the ribbon back recovers $\pi_{2,n}$. By multiplicity one
its image is the $n$-th factor of $A\otimes G_{2,n}$
identified above. Since $G_{2,n}$ has argument $\check z_n$,
we obtain
\begin{gather*}
    T_{G_{2,n}}(1_A\otimes\pi_{2,n})(\lcoev_A\otimes1_B)
    =t_n(x,\check z_n)(1_A\otimes\pi_{2,n})
    (\lcoev_A\otimes1_B).\\[3pt]
    \includegraphics[width=.47\linewidth]
    {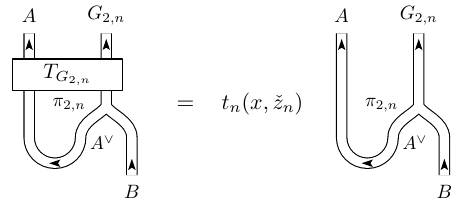}
\end{gather*}
The cup and the cap give the left partial trace over
$A^\vee$. By Section~\ref{sec:polarized_functional},
the right closure of $B$ drawn below has the same value
as its left closure. Taking the latter, we obtain
\[
\begin{aligned}
    &\operatorname{tr}_q\bigl(
    (\rev_A\otimes1_B)(1_A\otimes\psi_{2,n}\pi_{2,n})
    (\lcoev_A\otimes1_B)\bigr)\\
    &\qquad=\operatorname{tr}_q(\psi_{2,n}\pi_{2,n})
    =\operatorname{tr}_q(\pi_{2,n}\psi_{2,n})
    =\dim_q G_{2,n}.
\end{aligned}
\]
This proves the second equality.
\[
    \includegraphics[width=.96\linewidth]
    {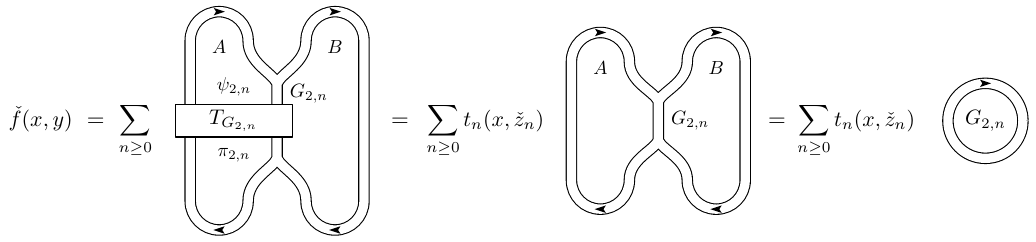}\qedhere
\]
\end{proof}

\subsection{The second Kirby move}

For $x=q$ the substitution $y\mapsto\check z_n$ in
\eqref{eq:surgery_two_sums} gives precisely the two shifts
$y\mapsto q^{-1}y$ and $y\mapsto qy$ occurring in
\eqref{eq:surgery_difference}. To pass to arbitrary $x$
we shall use the tensor product rule for parallel ribbons.

\begin{proposition}\label{prop:surgery_slide}
For a slide over $K_i$ there exists $h\in\mc{R}_{d+m}$
such that
\[
    [1]_{q,y}\bigl(f(x,y)-\check f(x,y)\bigr)
    =(\partial_y h)(x,y).
\]
In particular, $\Omega_y f=\Omega_y\check f$
in $\mc{C}_{d+m-1,1}$.
\end{proposition}

\begin{proof}
Apply $\operatorname{ev}_{\frac12}$ in the argument $x$
to~\eqref{eq:surgery_two_sums}. Only $n=0,1$ contribute,
giving
\[
\begin{aligned}
    f(q,y)&=[2]_{q,y}t_0(q,y)+[0]_{q,y}t_1(q,y),\\
    \check f(q,y)&=[0]_{q,y}t_0(q,q^{-1}y)
        +[2]_{q,y}t_1(q,qy).
\end{aligned}
\]
At $y=1$ the terms with coefficient $[0]_{q,y}$ are omitted.
Denote the coefficient of $[2]_{q,y}$ in the difference by
\[
    h_*(y)=t_0(q,y)-t_1(q,qy).
\]
For $y\ne1$ the coefficient of $[0]_{q,y}$ is then
$-h_*(q^{-1}y)$.
Since $t_0$ and $t_1$ are regular, so is $h_*$. Thus
\[
    {}[1]_{q,y}\bigl(f(q,y)-\check f(q,y)\bigr)
    =[1]_{q,y}\bigl([2]_{q,y}h_*(y)
        -[0]_{q,y}h_*(q^{-1}y)\bigr)=(\partial_y h_*)(y).
\]

Now let $x$ be arbitrary. Denote by $u(x)$ the functional
of a framed link with a distinguished component colored
by $A$, and by $u_r$ its value upon replacing this component
by $r$ parallels along its framing, each of argument $q$.
For $r=0$ we delete the component. We claim that
\[
    u(x)=\sum_{r\geq0}\alpha_r(x)u_r,\qquad
    \alpha_r(x)=\sum_{\nu\geq0}(-1)^\nu
        \binom{r+\nu}{\nu}\delta^x_{\frac r2+\nu}.
\]

Indeed, denote by $u^{(r)}(x)$ the value with $r$ such
parallels added to the distinguished component. Then
$u^{(0)}(x)=u(x)$ and $u^{(r)}(1)=u_r$.
Taking one argument equal to $q$ in
\eqref{eq:polarized-completed-decomposition}, we obtain
two factors of arguments $qx$ and $q^{-1}x$, the latter
on the support $p_1^x$. Hence, by additivity of the trace,
\[
    u^{(r+1)}(x)=u^{(r)}(qx)+p_1^xu^{(r)}(q^{-1}x),
\]
where the second term is omitted at $x=1$.
Starting with $u^{(r)}(1)=u_r$ and $u^{(r)}(q)=u_{r+1}$,
induction on $N$ using Pascal's identity gives
\[
    u^{(r)}(q^N)=\sum_{\nu=0}^{\lfloor N/2\rfloor}
    (-1)^\nu\binom{N-\nu}{\nu}u_{N+r-2\nu}.
\]
Putting $r=0$, multiplying by $\delta^x_{N/2}$ and summing
over $N\geq0$ gives the claim.

Apply this expansion to the sliding component. The $r$
parallels of the band sum are obtained by sliding the $r$
ribbons one at a time over $K_i$ along disjoint parallel
copies of the band. Denote by $f_{r,b}(y)$ the functional
after $b$ of these slides. Thus
\[
    f(x,y)=\sum_{r\geq0}\alpha_r(x)f_{r,0}(y),\qquad
    \check f(x,y)=\sum_{r\geq0}\alpha_r(x)f_{r,r}(y).
\]
For $0\leq b<r$ the first part of the proof gives a
regular function $h_{r,b}$ such that
\[
    [1]_{q,y}(f_{r,b}-f_{r,b+1})=\partial_y h_{r,b}.
\]
Put
\[
    h(x,y)=\sum_{r\geq1}\alpha_r(x)
        \sum_{b=0}^{r-1}h_{r,b}(y).
\]
Since $\alpha_r(x)$ is supported on $p_r^x$, only $r<N$
contribute modulo $I_N^x$. Hence $h$ is regular.
As $\alpha_r(x)$ is independent of $y$, we obtain
\[
\begin{aligned}
    \partial_y h
    &=[1]_{q,y}\sum_{r\geq1}\alpha_r(x)
        \sum_{b=0}^{r-1}(f_{r,b}-f_{r,b+1})=[1]_{q,y}\sum_{r\geq1}\alpha_r(x)(f_{r,0}-f_{r,r})
    =[1]_{q,y}(f-\check f).
\end{aligned}
\]
Finally, by Definition~\ref{def:surgery_kirby},
\[
    \Omega_y f-\Omega_y\check f
    =\big\langle[1]_{q,y}(f-\check f)\big\rangle_1
    =\langle\partial_y h\rangle_1=0.\qedhere
\]
\end{proof}

\subsection{The first Kirby move and the proof of invariance}

\begin{proof}[Proof of Theorem~\ref{thm:polarized_surgery}]
By multiplicativity over connected components we may assume
that $M$ is connected. By the Kirby calculus for pairs
\cite[Chapter~II, Section~3.1]{Turaev}, it suffices to check
framed isotopy, slides over surgery components and addition
or deletion of a split surgery unknot of framing $\pm1$.
Indeed, a blow-down is realized by sliding the ribbons
passing through the spanning disk over its boundary and
then deleting the resulting split unknot.

Invariance under framed isotopy follows from
Section~\ref{sec:polarized_RT}. Reordering or reorienting
the surgery components preserves the numerator
of~\eqref{eq:polarized_surgery} by commutativity of the
Kirby functionals and independence of the Weyl signs.
The linking matrix changes by an integral congruence.

For the second Kirby move apply the remaining Kirby
functionals to Proposition~\ref{prop:surgery_slide}. We obtain
\[
    \Omega_{y_1}\ldots\Omega_{y_m}Z_{\mc{P}}(K\sqcup L)
    =\Omega_{y_1}\ldots\Omega_{y_m}
    Z_{\mc{P}}(\check K\sqcup\check L).
\]
A slide of a surgery component changes the linking matrix
by an integral congruence. A slide of a component of $L$
leaves it unchanged. Thus $b_+$, $b_-$ and $b_1(M)$
are preserved.

Finally, let $y$ be the argument of a new split surgery
unknot of framing $\pm1$. By multiplicativity under split
union,
\[
    \Omega_y Z_{\mc{P}}(K\sqcup L\sqcup\bigcirc_{\pm1})
    =Z_{\mc{P}}(K\sqcup L)\,
      \Omega_y Z_{\mc{P}}(\bigcirc_{\pm1})=\Delta_\pm Z_{\mc{P}}(K\sqcup L).
\]
The linking matrix acquires the direct summand $(\pm1)$,
so that $b_\pm$ increases by one, while $b_\mp$ and $b_1(M)$
remain unchanged. Hence the numerator and the denominator
of~\eqref{eq:polarized_surgery} acquire the same invertible
factor $\Delta_\pm$.
\end{proof}

\section{Proofs of properties of
\texorpdfstring{$\tau_{\mc{P}}$}{the surgery invariant}}
\label{app:tau}

\subsection{Partial sums in several arguments}

Put $w_N=[N]_q[N+1]_q$. For a regular function $f$ of
$s$ summation arguments put
\[
    S_{\boldsymbol N}(f)=
    \sum_{1\leq n_i\leq N_i}
    f(q^{n_1-1},\ldots,q^{n_s-1}).
\]
Any remaining arguments are fixed. Before imposing the
permutation relations we have
\begin{equation}\label{eq:tau_rectangles}
    f\in\sum_{i=1}^s\partial_{y_i}\mc{R}_{d+s}
    \quad\Longleftrightarrow\quad
    S_{\boldsymbol N}(f)\in
    (w_{N_1},\ldots,w_{N_s})\mc{R}_d
    \quad\text{for every }\boldsymbol N.
\end{equation}
Indeed, the map $f\mapsto(S_{\boldsymbol N}(f))_{\boldsymbol N}$
is invertible by consecutive differences in each index,
where a sum with some $N_i=0$ is zero. By~\eqref{eq:surgery_boundary}
the image of $\partial_{y_i}h$ is $w_{N_i}$ times the partial
sum of $h$ in all other arguments, with $y_i=q^{N_i-1}$.
The latter sums form an arbitrary array, by the same
inversion in the other $s-1$ indices. This proves
\eqref{eq:tau_rectangles}.

Since $q-q^{-1}$ is invertible in $\mc{A}$, the zeros of
$w_N$ are given by
\[
    Q^N=1\quad\text{or}\quad Q^{N+1}=1,\qquad Q\ne1.
\]
They are simple as zeros in $q^{1/4}$. The ideal generated
by the $w_{N_i}$ in $\mc{A}$ is generated by their greatest
common divisor. Hence it suffices to check a congruence
in~\eqref{eq:tau_rectangles} at every common zero, for
each choice of the remaining spins. We shall use only
this sufficient condition after imposing the permutation
relations.

\subsection{Summation over one surgery component}

\begin{proof}[Proof of Lemma~\ref{lem:tau_moment}]
At $y=q^{n-1}$ put $\theta_n=r_y^{-1}=q^{(n^2-1)/2}$.
For $p=\pm1$ put $\mc{L}_p(X^a)=Q^{-pa^2}$ and extend
by linearity. Let $P(X)$ be a symmetric Laurent polynomial
over $\mc{A}$ with $P(1)=0$. At a zero of $w_N$ choose
$T=N$ or $N+1$ so that $Q^T=1$. Then
\begin{equation}\label{eq:tau_square}
    \sum_{n=1}^N\theta_n^p P(Q^n)
    =\frac12\sum_{n\bmod 2T}\theta_n^p P(Q^n)
    =\frac{\mc{L}_p(P)}2\sum_{n\bmod 2T}\theta_n^p .
\end{equation}
Indeed, the summand is even, has period $2T$ and vanishes
for $n=0,T$. The second equality follows by shifting the
summation index, since
\[
    \theta_n^p Q^{an}=Q^{-pa^2}\theta_{n+2pa}^p.
\]

Put $P_h=(X+X^{-1}-2)\Phi_h(X)$. By
\cite[Lemma~2.2]{BBLlaplace}, applied to
$-P_h=(X;Q)_{h+1}(X^{-1};Q)_{h+1}$, we have
\[
    \mc{L}_p(P_h)=2(Q^{-p}-1)B_{p,h},\qquad
    B_{-1,h}=B_h(Q),\qquad
    B_{1,h}=(-1)^hQ^{-h(h+3)/2}B_h(Q).
\]
Observe that $P_h(Q^n)=(q-q^{-1})^2[n]_q^2\Phi_h(Q^n)$.
Comparing~\eqref{eq:tau_square} for $h$ and $0$, we obtain
\begin{equation}\label{eq:tau_residue}
    \sum_{n=1}^N[n]_q^2\theta_n^p\Phi_h(Q^n)
    \equiv B_{p,h}\sum_{n=1}^N[n]_q^2\theta_n^p
    \pmod{w_N\mc{A}}.
\end{equation}
By~\eqref{eq:surgery_divisibility} the two sides define
the same class. This gives~\eqref{eq:tau_moment}.
\end{proof}

We can also compute directly the effect of blowing down
the $(-1)$-framed surgery component in
Section~\ref{sec:tau_examples}. At $x=q^{a-1}$ and
$y=q^{n-1}$ the Hopf link coefficient is $[an]_q$.
For $p=-1$ use
\[
    \theta_n^{-1}q^{bn}
    =q^{b^2/2}\theta_{n-b}^{-1}
\]
with $b=\pm(a+1),\pm(a-1)$ in the sum over $n\bmod 2T$.
Since
\[
    q^{(a+1)^2/2}-q^{(a-1)^2/2}
    =(q^2-1)q^{(a^2-1)/2}[a]_q,
\]
we obtain
\[
    \sum_{n=1}^N\theta_n^{-1}[n]_q[an]_q
    \equiv q^{(a^2-1)/2}[a]_q
        \sum_{n=1}^N\theta_n^{-1}[n]_q^2
        \pmod{w_N\mc{A}}.
\]
This is the required identity by~\eqref{eq:surgery_divisibility}.

\begin{proof}[Proof of Proposition~\ref{prop:tau_series}]
The quotient
\[
    \frac{B_h(Q)}{(Q;Q)_h}
    =\frac{1-Q^{2h+1}}{1-Q}
      \frac{(Q;Q)_{2h}}{(Q;Q)_h^2}
\]
is a polynomial by the Gaussian binomial formula. Thus
$F=\sum_{h\geq0}c_h B_{p,h}$ belongs to
$\widehat{\mbb{Z}[Q]}$, since $(Q;Q)_N$ has constant
term $1$ and hence $Q$ is a unit in each quotient.

For a fixed $N$ the partial sum on the left
of~\eqref{eq:tau_series} before division by $\Delta_p$
involves only $h<N$. At any zero of $w_N$ we also have
$B_h(Q)=0$ for $h\geq N$, since the $h+1$ consecutive
integers $h+1,\ldots,2h+1$ contain a multiple of the
order of $Q$. Hence, by~\eqref{eq:tau_residue}, the partial
sum equals
\[
    F(Q)\sum_{n=1}^N[n]_q^2\theta_n^p
\]
at that zero.

To compare the two sides of~\eqref{eq:tau_series} multiply
by $\Delta_p\mc{V}$. At any common zero of $w_N,w_R$ the
two rectangular sums, taking the $\Delta_p$ argument first,
are equal to
\[
    \left(\sum_{n=1}^N[n]_q^2\theta_n^p\right)
    \left(\sum_{a=1}^R[a]_q^2\right)F(Q),
\]
since $F_R(Q)=F(Q)$ there. Now apply~\eqref{eq:tau_rectangles}.
In particular, no Gauss sum was divided out at a zero of $w_N$.

The assertion for $S^3_p(K)$ follows upon substituting
the cyclotomic expansion of $Z_{\mc{P}}(K)$
into~\eqref{eq:tau_unit_surgery}.
\end{proof}

\subsection{Specialization and the marked meridian}

\begin{proof}[Proof of Proposition~\ref{prop:tau_wrt}]
The specialization kills every difference by
\eqref{eq:surgery_boundary}, respects permutations and
takes products to products since the summation arguments
are disjoint. At $q=q_\ell$,
\[
    \sum_{n=1}^{\ell-1}[n]_q^2
    =\frac{\ell}{2\sin^2(\pi/\ell)}=\mc{D}_\ell^2.
\]
Taking $N=\ell-1$, $T=\ell$ and $P=P_0$
in~\eqref{eq:tau_square} gives
\[
    \Delta_{p,\ell}
    =\frac{\zeta_\ell^{-p}-1}{(q_\ell-q_\ell^{-1})^2}
      \sum_{n\bmod 2\ell}\theta_n^p.
\]
The absolute square of the last sum is $2\ell$. Indeed,
writing its two indices as $n+b,n$ leaves the inner sum
\[
    \sum_{n\bmod 2\ell}q_\ell^{pbn},
\]
which is zero unless $b=0\bmod 2\ell$.
Thus $|\Delta_{p,\ell}|=\mc{D}_\ell$, so the specialization
extends to $\mc{S}_d$.

For $1\leq n<\ell$ the color of dimension $n$ is the
highest weight summand of $V_{1/2}^{\otimes(n-1)}$.
The corresponding Jones--Wenzl projector is regular at
$q_\ell$, since its recursion divides only by $[a]_q$,
$1\leq a\leq n-1$. Its image in the semisimplification
is the simple object of spin $(n-1)/2$. Closing a colored
diagram gives the same scalar before and after quotienting
by negligible morphisms, since their quantum traces vanish.
Thus Proposition~\ref{prop:pol_finite} specializes on the
alcove to the ribbon functional used in the surgery formula
of~\cite[Chapter~II]{Turaev}. Each Kirby weight becomes
$[n]_{q_\ell}$. Since
\[
    \Delta_{1,\ell}\Delta_{-1,\ell}=\mc{D}_\ell^2,
    \qquad b_++b_-+b_1(M)=m,
\]
the denominator in~\eqref{eq:polarized_surgery} becomes
\[
    \mc{D}_\ell^m
    \left(\frac{\Delta_{1,\ell}}{\mc{D}_\ell}
    \right)^{b_+-b_-}.
\]
This is the stated normalization.
\end{proof}

\begin{proof}[Proof of Proposition~\ref{prop:tau_marked}]
At $q=q_\ell$ formula~\eqref{eq:tau_marked} gives
\[
    \Delta_{p,\ell}\operatorname{sp}_{\ell,(a-1)/2}
    \tau_{\mc{P}}(S^3_p(K),C;x)
    =\sum_{n=1}^{\ell-1}[an]_{q_\ell}\theta_n^p
      \left.Z_{\mc{P}}(K)\right|_{y=q_\ell^{n-1},\,q=q_\ell}.
\]
Multiply by $[ab]_{q_\ell}$ and sum over $a$. The identity
\[
    \sum_{a=1}^{\ell-1}[an]_{q_\ell}[ab]_{q_\ell}
    =\mc{D}_\ell^2\delta_{nb}
\]
follows from sine orthogonality.
For each fixed $n$ we recover the value of a regular function
of $q^{1/4}$ at infinitely many distinct points. This determines
it uniquely. Conversely, use~\eqref{eq:tau_marked}.

For an $m$-component surgery link $L$, denote by $T_\ell$
and $Z_\ell$ the vectors of admissible specializations of
$\tau_{\mc{P}}(M_L,C;\boldsymbol x)$ and $Z_{\mc{P}}(L)$
at $q=q_\ell$, respectively. By~\eqref{eq:polarized_hopf}
and~\eqref{eq:polarized_surgery}, $T_\ell$ is proportional
to $H_\ell^{\otimes m}Z_\ell$, where
$H_\ell=([an]_{q_\ell})_{1\leq a,n<\ell}$.
Since $H_\ell^2=\mc D_\ell^2\operatorname{Id}$ and
$Z_\ell(\mathbf1)=1$, we obtain
\[
    Z_\ell(\boldsymbol n)=
    \frac{(H_\ell^{\otimes m}T_\ell)(\boldsymbol n)}
         {(H_\ell^{\otimes m}T_\ell)(\mathbf1)}.
\]
Thus even the projective classes of $T_\ell$ at infinitely
many levels determine $Z_{\mc{P}}(L)$ by the same argument.
The converse follows by applying the cutting argument
preceding~\eqref{eq:tau_marked} to each component of $L$
and using~\eqref{eq:polarized_surgery}.
\end{proof}

\subsection{Comparison with Habiro's unified invariant}

\begin{proof}[Proof of Theorem~\ref{thm:tau_habiro}]
The map $\iota$ is additive, takes $1$ to $1$ and sends
$Q$ to $q^2$. For $F,G\in\widehat{\mbb{Z}[Q]}$ we have
\[
    \langle f_F\rangle_1\langle f_G\rangle_1
    =\mc{V}\langle f_{FG}\rangle_1 .
\]
At a common zero of $w_N,w_R$, both rectangular sums
are $F(Q)G(Q)$ times the rectangular sum of $\mc{V}^2$.
Apply~\eqref{eq:tau_rectangles} and divide by $\mc{V}^2$.
Taking $N=\ell-1$ in~\eqref{eq:tau_iota} gives
\[
    \operatorname{sp}_\ell\iota(F)=F(\zeta_\ell).
\]
The evaluations at roots of distinct prime orders already
separate elements of the Habiro ring by
\cite[Proposition~1.1]{Habiro08}. This proves injectivity.

Present $M$ by an algebraically split link with framings
$p_1,\ldots,p_m\in\{1,-1\}$ as in~\cite[Section~10.1]{Habiro08}.
Let $K$ denote this link and $K^0$ the same link with
framings zero. Put $\{a\}=q^a-q^{-a}$.
In the notation of~\cite{Habiro08} the variables $v,q$
are our $q,Q$, respectively. By
\cite[Theorem~8.2 and Remark~8.4]{Habiro08},
\[
\begin{aligned}
    \left.Z_{\mc{P}}(K^0)\right|_{y_i=q^{n_i-1}}
    &=\sum_{0\leq k_i<n_i} a_{\boldsymbol k}
          \prod_{i=1}^m C(n_i,k_i),\\
    C(n,k)&=\frac{\prod_{a=-k}^k\{n+a\}}
                    {\prod_{a=k+1}^{2k+1}\{a\}},\\
    a_{\boldsymbol k}
    &=J_{K^0}(P'_{k_1},\ldots,P'_{k_m})
       \in B_{\max_i k_i}(Q)\mbb{Z}[q^{\pm1}].
\end{aligned}
\]
Here $P'_k$ are Habiro's colors. More precisely, his
integrality theorem applies to
$\widetilde P'_k=q^{-\binom{k}{2}}P'_k$, so
\[
    q^{-\sum_i\binom{k_i}{2}}a_{\boldsymbol k}
    \in B_{\max_i k_i}(Q)\mbb{Z}[Q^{\pm1}].
\]
The expression $C(n,k)$ is a Laurent polynomial, as is
seen by writing it as
\[
    C(n,k)=
    \left[\begin{matrix}n+k\\2k+1\end{matrix}\right]_q
    \prod_{a=1}^k\{a\}
\]
for $n>k$, and it is zero for $n\leq k$.
Direct multiplication gives
\begin{equation}\label{eq:tau_habiro_factor}
    B_k(Q) C(n,k)
    =[n]_q q^{k(k+3)/2}\Phi_k(Q^n).
\end{equation}

Take the partial sums of the surgery numerator with bounds
$N_1,\ldots,N_m$. Fix a common zero of the $w_{N_i}$ and let
$\rho>1$ be the order of $Q$. If $2k+1\geq\rho$, then
$B_k(Q)=0$. Indeed, $[k+1,2k+1]$ contains $\rho$ if
$k<\rho$, and contains a multiple of $\rho$ otherwise.
Thus only the terms with $2\max_i k_i+1<\rho$ can
contribute, and $B_{k_i}(Q)\ne0$ for all such terms.
Also $N_i\geq\rho-1$, so all these indices occur in
the partial sums. By~\eqref{eq:tau_habiro_factor}
and~\eqref{eq:tau_residue},
\[
    \sum_{n=1}^{N_i}[n]_q\theta_n^{p_i}C(n,k_i)
    =(-p_i)^{k_i}q^{-p_i k_i(k_i+3)/2}
       \sum_{n=1}^{N_i}[n]_q^2\theta_n^{p_i}.
\]
Consequently the partial sum of the numerator equals
\[
    \left(\sum_{\boldsymbol k}a_{\boldsymbol k}
       \prod_{i=1}^m(-p_i)^{k_i}q^{-p_i k_i(k_i+3)/2}\right)
    \prod_{i=1}^m\left(\sum_{n=1}^{N_i}[n]_q^2\theta_n^{p_i}\right).
\]
The first factor is a finite sum at this root and equals
$J_M(Q)$ by~\cite[Section~9.1 and (10.1)]{Habiro08}.
Multiplying the numerator by $\mc{V}$ and taking one more
partial sum as in the proof of~\eqref{eq:tau_series},
we obtain by~\eqref{eq:tau_rectangles}
\[
    \mc{V}\,\Omega_{y_1}\ldots\Omega_{y_m} Z_{\mc{P}}(K)
    =\langle f_{J_M}\rangle_1\prod_{i=1}^m\Delta_{p_i}.
\]
Division in $\mc{S}_0$ proves~\eqref{eq:tau_habiro}.
\end{proof}

\begin{proof}[Proof of Proposition~\ref{prop:tau_RP3}]
Present $\mbb{RP}^3$ by surgery on the $2$-framed unknot.
By~\eqref{eq:polarized_surgery},
\[
    \tau_{\mc{P}}(\mbb{RP}^3)
    =\frac{\big\langle[1]_{q,y}^2r_y^{-2}\big\rangle_1}
    {\Delta_+},
\]
and hence
\[
    \operatorname{sp}_\ell\tau_{\mc{P}}(\mbb{RP}^3)
    =\frac{\displaystyle\sum_{n=1}^{\ell-1}
        [n]_{q_\ell}^2q_\ell^{n^2-1}}
    {\displaystyle\sum_{n=1}^{\ell-1}
        [n]_{q_\ell}^2q_\ell^{(n^2-1)/2}}.
\]
Since
\[
    [\ell-n]_{q_\ell}=[n]_{q_\ell},\qquad
    q_\ell^{(\ell-n)^2-1}=(-1)^\ell q_\ell^{n^2-1},
\]
the summands in the numerator cancel pairwise for
every odd $\ell$. On the other hand,
\[
    \operatorname{sp}_4\tau_{\mc{P}}(\mbb{RP}^3)
    =\frac{2+2e^{3\pi\mathrm{i}/4}}
    {2e^{3\pi\mathrm{i}/8}}
    =\sqrt{2-\sqrt{2}}\ne0.
\]

Suppose that $a\,\tau_{\mc{P}}(\mbb{RP}^3)=\iota(F)$
for some $a\in\mc{S}_0$ and $F\in\widehat{\mbb{Z}[Q]}$.
By Theorem~\ref{thm:tau_habiro}, we have
$F(\zeta_\ell)=0$ for every odd $\ell$.
Thus $F=0$ by~\cite[Proposition~1.1]{Habiro08}.
\end{proof}

\subsection{Comparison with the Gukov--Pei--Putrov--Vafa series}
\label{app:GPPV}

\subsubsection{Radial limits and the surgery invariant}

\begin{proof}[Proof of Corollary~\ref{cor:tau_gppv}]
Let $W$ be the plumbing matrix and $V$ the set of vertices.
Put $\delta=(\deg(v))_{v\in V}$. Since $|\det W|=1$, both
sets
\[
    \mbb{Z}^V/W\mbb{Z}^V,\qquad
    (2\mbb{Z}^V+\delta)/2W\mbb{Z}^V
\]
consist of a single element. Thus the sum under the radial
limit in~\cite[Theorem~1.2]{MurakamiGPPV} reduces to
$\widehat Z_0(M;Q)$, with phase $1$. Now~\eqref{eq:tau_radial}
follows from Proposition~\ref{prop:tau_wrt}.

By Theorem~\ref{thm:tau_habiro} these limits determine
$J_M(\zeta_\ell)$ for every $\ell\geq3$. Already the values
at roots of distinct prime orders determine $J_M$ by
\cite[Proposition~1.1]{Habiro08}, and hence determine
$\tau_{\mc{P}}(M)=\iota(J_M)$.
\end{proof}

\subsubsection{The homological blocks of the two Brieskorn spheres}

Let us now compute the series themselves for the two
Brieskorn spheres of Section~\ref{sec:tau_examples}.
Put $s=\pm1$ and $r=6+s$. Recall that
\[
    M_r=\Sigma(2,3,r)=S^3_{-1}(K_s),
\]
where $K_+$ is the right-handed trefoil and $K_-$ its
mirror image. Thus the framing is $p=-1$ in both cases.
By Appendix~\ref{app:GM},
\[
    F_{3_1}(U^2,Q^s)=\frac12
    \sum_{\substack{m>0\\(m,6)=1}}
    \eps_m Q^{s(m^2+23)/24}(U^m-U^{-m}),
    \qquad
    \eps_m=
    \begin{cases}
        -1,&m\equiv\pm1\pmod{12},\\
         1,&m\equiv\pm5\pmod{12}.
    \end{cases}
\]
For $s=-1$ the substitution $Q\mapsto Q^{-1}$ is made
coefficientwise in $U$. We take the Laplace transform
of each summand before summing over $m$.

\begin{proposition}\label{prop:tau_gppv}
For $r=5,7$ the map $\mc{L}_{-1}$ of~\eqref{eq:tau_moment},
with $X=U^2$, gives
\begin{equation}\label{eq:tau_blocks}
\begin{aligned}
    \widehat Z_0(M_r;Q)
    &=Q^{-1/2}\mc{L}_{-1}\bigl(
        (U-U^{-1})F_{3_1}(U^2,Q^s)\bigr)\\
    &=Q^{s-1/2}\sum_{\substack{m>0\\(m,6)=1}}\eps_m
        \left(Q^{((rm+6)^2-1)/(24r)}
        -Q^{((rm-6)^2-1)/(24r)}\right).
\end{aligned}
\end{equation}
The resulting series converges absolutely for $0<|Q|<1$.
\end{proposition}

\begin{proof}
Since $m$ is odd, $(U-U^{-1})(U^m-U^{-m})$ is a Laurent
polynomial in $X$. Thus
\[
    \mc{L}_{-1}\bigl((U-U^{-1})(U^m-U^{-m})\bigr)
    =2\left(Q^{(m+1)^2/4}-Q^{(m-1)^2/4}\right).
\]
Using $r=6+s$ and $s^2=1$, we obtain
\[
    \frac{s(m^2-1)}{24}+\frac{(m\pm1)^2}{4}
    =\frac{(rm\pm6)^2-1}{24r}.
\]
This gives the second equality in~\eqref{eq:tau_blocks}.
Both exponents grow quadratically in $m$, proving absolute
convergence.

To identify the resulting series with the homological block,
let us compute the latter independently from the plumbing
formula of~\cite[arXiv version, (3.145)]{GPPVblocks},
in the normalization of~\cite[Definition~2.2]{MurakamiGPPV}.
For the two trees of Section~\ref{sec:tau_examples} we have
\[
\begin{aligned}
    \widehat Z_0(M_r;Q)
    &=Q^{-\sum_{v\in V}(W_{vv}+3)/4}
    \operatorname{CT}_{\boldsymbol z}\left(
    \prod_{v\in V}(z_v-z_v^{-1})^{2-\deg(v)}
    \sum_{\boldsymbol l\in 2\mbb{Z}^V+\delta}
    Q^{-\boldsymbol l^t W^{-1}\boldsymbol l/4}
    \boldsymbol z^{\boldsymbol l}\right).
\end{aligned}
\]
Here $\operatorname{CT}_{\boldsymbol z}$ denotes the
constant term in all variables. At the central vertex
we take the mean of the expansions at zero and infinity.

The vertices of degree two force $l_v=0$. At the $i$-th
leaf we have $l_v=\epsilon_i=\pm1$ with coefficient
$-\epsilon_i$. At the central vertex $l_v=j$ is odd
with coefficient $\operatorname{sgn}(j)/2$. Changing all
signs simultaneously preserves the summand, so we may
take $j>0$ and omit the factor $1/2$.

For $r=5$ the central weight is $-2$ and the three arms
consist of $1,2,4$ vertices of weight $-2$. For $r=7$
the central weight is $-1$ and the arms are single vertices
of weights $-2,-3,-7$. Put $(b_1,b_2,b_3)=(2,3,r)$.
In the inverse of the $i$-th arm matrix of $-W$ the entry
joining the two ends is $1/b_i$ and the diagonal entries
at the ends are
\[
    a_i=\begin{cases}
        (b_i-1)/b_i,&r=5,\\
        1/b_i,&r=7.
    \end{cases}
\]
The Schur complement of the arms in $-W$ is $1/(6r)$.
It follows that
\[
    -\boldsymbol l^t W^{-1}\boldsymbol l
    =6r\left(j+\frac{\epsilon_1}{2}
        +\frac{\epsilon_2}{3}+\frac{\epsilon_3}{r}\right)^2
        +\sum_{i=1}^3 a_i.
\]
Combining the constant term in this expression with the
prefactor in the plumbing formula, we obtain
\[
    \frac14\left(\sum_{i=1}^3 a_i
      -\sum_{v\in V}(W_{vv}+3)\right)
    =\begin{cases}
        -181/120,&r=5,\\
        83/168,&r=7
    \end{cases}
    =s-\frac12-\frac{1}{24r}.
\]
Consequently,
\[
    \widehat Z_0(M_r;Q)
    =-Q^{s-1/2}\sum_{\substack{j>0\\j\ \mathrm{odd}}}
        \sum_{\epsilon_1,\epsilon_2,\epsilon_3=\pm1}
        \epsilon_1\epsilon_2\epsilon_3
        Q^{((6rj+3r\epsilon_1+2r\epsilon_2+6\epsilon_3)^2-1)/(24r)}.
\]
For each positive odd $j$ the four integers
$m=6j+3\epsilon_1+2\epsilon_2$ are
$6j-5,6j-1,6j+1,6j+5$. As $j$ varies, they exhaust the
positive integers relatively prime to $6$ exactly once,
and $\eps_m=-\epsilon_1\epsilon_2$. Summing over
$\epsilon_3$ gives~\eqref{eq:tau_blocks}.
\end{proof}

\subsubsection{Comparison with the cyclotomic expansions}

We now compare the two series of~\eqref{eq:tau_blocks}
with the expressions for $\tau_{\mc{P}}(M_r)$ obtained
in~\eqref{eq:tau_235} and~\eqref{eq:tau_237}.

\begin{corollary}\label{cor:tau_products}
For $r=6+s$, $s=\pm1$ and $0<|Q|<1$ we have
\[
    Q^{1/2-s}\widehat Z_0(M_r;Q)
    =\sum_{h\geq0}\frac{(-1)^hQ^{h^2-s\binom h2}}
       {(Q^{h+1};Q)_h}.
\]
For the Poincar\'e sphere the product sum
in~\eqref{eq:tau_235} also gives
\begin{equation}\label{eq:tau_disk}
    Q^{3/2}\widehat Z_0(M_5;Q)
    =1-Q(1-Q)\sum_{h\geq0} Q^h B_h(Q).
\end{equation}
\end{corollary}

\begin{proof}
In~\eqref{eq:tau_blocks} group the positive indices
$|rm\pm6|$ by their residues modulo $12r$. In the notation
of~\cite{HikamiFalse} we obtain
\[
    Q^{3/2}\widehat Z_0(M_5;Q)=2-\chi_0^*(Q),
    \qquad
    Q^{-1/2}\widehat Z_0(M_7;Q)=\mc{F}_0^*(Q).
\]
Indeed, for $\chi_0^*$ the coefficients at $1,11,19,29$
modulo $60$ are all $1$. For $\mc{F}_0^*$ the coefficients
at $1,13,29,41$ modulo $84$ are $1,-1,-1,1$, respectively.
In both cases the coefficients at the opposite residues
have opposite signs, with all others zero.

For $r=5$ and $m=1$ we have $rm-6=-1$. This gives the
coefficient $1$ at index $1$ in~\eqref{eq:tau_blocks},
whereas the corresponding coefficient of $-\chi_0^*(Q)$
is $-1$. This accounts for the constant $2$, or equivalently
for the correction $2Q^{1/120}$ in~\cite[Proposition~4.8]{GM}.

The first assertion now follows from
\cite[(3.3), (3.5), (5.4) and (5.7)]{HikamiFalse}.
Finally, by~\cite[Proposition~3]{HikamiFalse},
\[
    \chi_0^*(Q)=\sum_{n\geq0}Q^n(Q^n;Q)_n
    =1+Q(1-Q)\sum_{h\geq0} Q^h B_h(Q),
\]
which proves~\eqref{eq:tau_disk},
cf.~\cite[Section~16.1]{Habiro08}.
\end{proof}

Observe that the particular series in~\eqref{eq:tau_235}
converges both in the Habiro ring and in $\mbb{Z}[[Q]]$.
For~\eqref{eq:tau_237} the lowest power of $Q$ in the
$h$-th summand is $-h(h+2)$, so the series does not
converge $Q$-adically.

Even when the expansion at $Q=0$ exists, it may depend on
the series representing the Habiro element. Indeed,
\[
    \sum_{h=0}^{N-1}Q^{h+1}(Q;Q)_h=1-(Q;Q)_N.
\]
The right hand side tends to $1$ in the Habiro ring and
to $1-(Q;Q)_\infty$ in $\mbb{Z}[[Q]]$. In contrast,
the constant series $1$ represents the same Habiro element
and has expansion $1$ at $Q=0$. The computation
in~\eqref{eq:tau_blocks} uses the trefoil series before
surgery and applies to both spheres.

\subsubsection{A direct computation of the two radial limits}

Let us verify~\eqref{eq:tau_radial} for $M_r=S^3_{-1}(K_s)$
directly from the trefoil recurrence of Appendix~\ref{app:GM}.
Fix $\ell\geq3$, put $q=q_\ell$, $\zeta=\zeta_\ell$,
$P=6\ell$ and extend $\eps_m$ by zero for $(m,6)>1$. Put
\[
    c_m=\eps_m\zeta^{s(m^2+23)/24},\qquad
    T(U)=\frac12\sum_{m=1}^P c_m U^m.
\]
On the support of $\eps_m$ the exponent of $\zeta$ is
integral. Direct substitution gives
\[
    c_{m+6}=-q^{s(m+3)}c_m,\qquad
    c_{m+P}=-c_m,\qquad c_{P-m}=-c_m.
\]
For $U=q^n$ we have $U^P=1$, so $T(U^{-1})=-T(U)$.
Shifting the summation index by $6$, we obtain
\[
    T(U)+q^{3s}U^6T(q^sU)=\frac12\left(\sum_{m=1}^6 c_m U^m
        -\sum_{m=P+1}^{P+6}c_m U^m\right)=-\zeta^s U+\zeta^{2s}U^5.
\]
Taking $U=q^{sn}$ gives the trefoil recurrence at $q^s$
with initial value $T(1)=0$. For $s=-1$ use the mirror
identity and $T(q^{-n})=-T(q^n)$ to compensate for the
change of sign of $q-q^{-1}$. In both cases we obtain
\[
    T(q^n)=(q-q^{-1})
      \left.Z_{\mc{P}}(K_s)\right|_{y=q^{n-1}},
      \qquad n\geq1.
\]
The Laurent polynomial
\[
    (U-U^{-1})\frac{T(U)-T(U^{-1})}{2}
\]
is symmetric in $X=U^2$ and vanishes at $X=1$.
Applying~\eqref{eq:tau_square} to this polynomial and
to $P_0(X)=X+X^{-1}-2$ in the denominator
of~\eqref{eq:tau_unit_surgery} yields
\begin{equation}\label{eq:tau_finite_radial}
    \operatorname{sp}_\ell\tau_{\mc{P}}(M_r)
    =\frac{1}{4(\zeta-1)}
    \sum_{\substack{1\leq m\leq P\\(m,6)=1}} c_m\left(
        \zeta^{(m+1)^2/4}-\zeta^{(m-1)^2/4}\right).
\end{equation}

Let us now take the radial limit of~\eqref{eq:tau_blocks}.
For either sign the phase $c_m\zeta^{(m\pm1)^2/4}$ changes
sign under $m\mapsto m+P$, since
\[
    \frac{(m+P\pm1)^2-(m\pm1)^2}{4}
    =3\ell(m\pm1)+9\ell^2.
\]
Thus on each progression $m+P\mbb{Z}_{\geq0}$ the phase
alternates, while the exponent in the real exponential
is a quadratic polynomial with positive leading coefficient.

For $A>0$ and fixed real $b,c$ we have
\[
    \lim_{t\downarrow0}\sum_{k\geq0}(-1)^k
       e^{-t(A(k+b)^2+c)}=\frac12.
\]
Indeed, put $g(u)=e^{-t(A(u+b)^2+c)}$. Twice the sum
minus $g(0)$ is the alternating sum of $g(k)-g(k+1)$.
Pairing consecutive terms bounds its absolute value by
\[
    \sum_{j\geq0}|g(2j)-2g(2j+1)+g(2j+2)|
    \leq\int_0^\infty |g''(u)|\,du=O(\sqrt t).
\]
Consequently, each progression contributes half its initial
phase. Including the factor $Q^{-1/2}$, we obtain
\[
    \lim_{t\downarrow0}\widehat Z_0(M_r;\zeta e^{-t})
    =\frac{q^{-1}}2
    \sum_{\substack{1\leq m\leq P\\(m,6)=1}}c_m
    \left(\zeta^{(m+1)^2/4}-\zeta^{(m-1)^2/4}\right).
\]
Since $q^{-1}/(q-q^{-1})=1/(\zeta-1)$, comparison with
\eqref{eq:tau_finite_radial} proves~\eqref{eq:tau_radial}
for both Brieskorn spheres.

\subsubsection{Skein modules and the detection of flat connections}
\label{sec:trefoil_meridian}
We consider the trefoil with a marked meridian.
Let $s=\pm1$, $r=6+s$ and $M_r=S^3_{-1}(K_s)$ as
in~\eqref{eq:tau_blocks}. Denote by $C_a$ the $0$-framed
meridian in the surgery diagram colored by $V_{(a-1)/2}$,
$a\geq1$.

By~\eqref{eq:tau_marked} its insertion multiplies the
$n$-th summand by $\chi_a(q^n)$, since
\[
    [an]_q=[n]_q\chi_a(q^n),
    \qquad
    \chi_a(U)=\frac{U^a-U^{-a}}{U-U^{-1}}.
\]
Extend $\mc{L}_{-1}$ by $\mc{L}_{-1}(U^k)=Q^{k^2/4}$
for $k\in\mbb{Z}$ and put
\begin{equation}\label{eq:marked_blocks}
\begin{aligned}
    B_{r,a}(Q)
    &=Q^{-1/2}\mc{L}_{-1}\bigl((U^a-U^{-a})
        F_{3_1}(U^2,Q^s)\bigr)\\
    &=Q^{-1/2}\sum_{\substack{m>0\\(m,6)=1}}
        \eps_m Q^{s(m^2+23)/24}
        \left(Q^{(m+a)^2/4}-Q^{(m-a)^2/4}\right).
\end{aligned}
\end{equation}
In particular, $B_{r,1}=\widehat Z_0(M_r;Q)$.

\begin{proposition}\label{prop:marked_blocks}
The series~\eqref{eq:marked_blocks} converges absolutely for
$0<|Q|<1$. For $1\leq a<\ell$ we have
\[
    \operatorname{sp}_{\ell,(a-1)/2}
    \tau_{\mc{P}}(M_r,C;x)
    =\frac{\displaystyle\lim_{t\downarrow0}
        B_{r,a}(\zeta_\ell e^{-t})}
        {2(q_\ell-q_\ell^{-1})}.
\]
Moreover,
\[
    B_{r,r}(Q)=2Q^{5s/2}(Q^r-1).
\]
\end{proposition}

\begin{proof}
The exponents in the two summands are
\[
    E^\pm_{m,a}=c_a+\frac{(rm\pm6a)^2}{24r},
    \qquad
    c_a=\frac{23s}{24}-\frac12+\frac{sa^2}{4r}.
\]
This proves convergence. For $a=r$ shift $m$ by $\pm6$
in the two sums. Since $\eps_{m+6}=-\eps_m$, only the
indices $\pm1,\pm5$ remain, giving the stated polynomial.

In the proof of~\eqref{eq:tau_finite_radial} replace
$U-U^{-1}$ in the numerator by $U^a-U^{-a}$. The product
with $(T(U)-T(U^{-1}))/2$ is invariant under inversion
and vanishes at $U=\pm1$. Thus the sum still extends to a
full period. For $q=q_\ell$ the required shift is
\[
    \theta_n^{-1}q^{kn}
    =q^{k^2/2}\theta_{n-k}^{-1},
    \qquad k\in\mbb{Z},
\]
which also covers odd $k$.

Hence~\eqref{eq:tau_finite_radial} holds for the
marked invariant with $m\pm1$ replaced by $m\pm a$.
The change in the exponent under $m\mapsto m+6\ell$
differs from that for $a=1$ by $\pm3\ell(a-1)$.
Thus the phases including $\eps_m$ still alternate and
each progression contributes half its initial phase.
The result follows since
$q_\ell^{-1}/(q_\ell-q_\ell^{-1})=1/(\zeta_\ell-1)$.
\end{proof}

\begin{proposition}\label{prop:meridian_basis}
Put $d=(r-1)/2$ and $I_r=\{1,\ldots,d\}\cup\{r\}$.
The trace of $C$ distinguishes the
$\mathrm{SL}_2(\mbb{C})$-characters of $M_r$.
The skeins $C_a$, $a\in I_r$, form a basis of the generic
$\mathrm{SL}_2$ skein module of $M_r$. The corresponding
series $B_{r,a}$ are linearly independent over
$\mbb{Q}(Q^{1/4})$. The map of~\cite[Theorem~C]{ParkSkeins}
is injective over this field.
\end{proposition}

\begin{proof}
Ignoring orientation, use surgery with coefficient $-s$ on
the right-handed trefoil. Since its preferred longitude is
$u^2C^{-6}$, we have, up to conjugacy and inversion of $C$,
\[
    \pi_1(M_r)=\langle u,v\mid u^2=v^3=C^r\rangle,
    \qquad C=uv^{-1},
\]
see~\cite[Section~5.1]{Cornwell}.

In an irreducible representation the common power is
central and equals $-I$, since neither $u$ nor $v$ can
be scalar. Thus
\[
    \operatorname{tr}u=0,\qquad
    \operatorname{tr}v=1,\qquad
    \operatorname{tr}(uv)=-\operatorname{tr}C.
\]
These three traces determine the character by
Cayley--Hamilton. Since $C^r=-I$ and $C$ is nonscalar,
$\chi_r(C)=0$ on every irreducible character.
On the trivial character $\chi_r(I)=r$.

By~\cite[Theorem~1.5 and Corollary~1.6]{DKS} the character
scheme is reduced and has $d$ irreducible characters and one
abelian character. The functions $\chi_1,\ldots,\chi_d$
are monic polynomials of degrees $0,\ldots,d-1$ in
$\operatorname{tr}C$. Hence their restrictions form a
basis of functions on the irreducible characters, and
$\chi_r/r$ is the characteristic function of the trivial
character. The basis lifts to the generic skein module
by~\cite[Section~5.4]{DKS}, up to the signs $(-1)^{a-1}$
in the bracket convention.

Clear denominators in a relation among the $B_{r,a}$.
For $1\leq a\leq d$ the residues $\pm6a$ modulo $r$ are
pairwise distinct. Two shifted sequences of exponents can
meet infinitely often only if the corresponding squares
coincide, since $u^2-v^2=N$ has finitely many integral
solutions for $N\ne0$. For large $m$ the indices $rm\pm6a$
are positive. Equality then forces the same color, sign,
index and shift. Hence no infinite tail cancels.
The remaining series $B_{r,r}$ is a nonzero Laurent
polynomial.

The same proof works for $a=1,3,\ldots,r$, since the odd
integers below $r$ also represent the nonzero residues up
to sign. For these colors $m\pm a$ is even. By
\cite[Example~2.3 and (3.1)]{ParkSkeins}, with $x=U^2$
and $q=Q$ in that paper, the images of $C_a$ are $B_{r,a}$
up to a common nonzero monomial factor.

Indeed, the meridian acts by $\chi_a$, and replacing the
one-sided trefoil series by its antisymmetrization leaves
the transform unchanged, since $U^a-U^{-a}$ is odd under
inversion and
$\mc{L}_{-1}(U^k)=\mc{L}_{-1}(U^{-k})$.
Thus the image has dimension $d+1$, proving injectivity, see~\cite[Examples~3.7--3.8]{ParkSkeins}.
\end{proof}

\bibliographystyle{unsrt}
\bibliography{text/refs}
\end{document}